\documentclass{amsart}
\usepackage[T1]{fontenc}
\usepackage{lmodern,mathtools,amssymb,booktabs,array,microtype}

\ifdefined\UseAMSLayout\else
  \usepackage[textwidth=6in,textheight=9.08in,centering,headheight=13pt]{geometry}
\fi

\usepackage[hidelinks]{hyperref}
\hypersetup{pdftitle={On a conjecture of Guralnick, Mar\'oti, Mart\'inez Madrid, Moret\'o and Rizo on Sylow numbers},
 pdfauthor={Rulin Shen and Zhengxiu Lin},pdfkeywords={Sylow numbers,almost simple groups,maximal subgroups}}
\newtheorem{theorem}{Theorem}[section]
\newtheorem{proposition}[theorem]{Proposition}
\newtheorem{lemma}[theorem]{Lemma}

\theoremstyle{definition}

\newcommand{\Syl}{\operatorname{Syl}}
\newcommand{\Aut}{\operatorname{Aut}}
\newcommand{\GL}{\operatorname{GL}}
\newcommand{\GU}{\operatorname{GU}}
\newcommand{\SL}{\operatorname{SL}}
\newcommand{\SU}{\operatorname{SU}}
\newcommand{\PGL}{\operatorname{PGL}}
\newcommand{\PSL}{\operatorname{PSL}}
\newcommand{\PSU}{\operatorname{PSU}}
\newcommand{\PSp}{\operatorname{PSp}}
\newcommand{\Sp}{\operatorname{Sp}}

\newcommand{\ord}{\operatorname{ord}}
\newcommand{\fpr}{\operatorname{fpr}}
\newcommand{\ratio}[2]{\rho_p(#1,#2)}

\numberwithin{equation}{section}
\title[A conjecture on Sylow numbers]
{On a conjecture of Guralnick, Mar\'oti, Mart\'inez Madrid, Moret\'o and Rizo on Sylow numbers}
\author{Rulin Shen}
\address[Rulin Shen]{Department of Mathematics, Hubei Minzu University, Enshi, Hubei, P.R. China, 445000}
\email{shenrulin@hotmail.com}
\author{Zhengxiu Lin}
\address[Zhengxiu Lin]{Department of Mathematics, Hubei Minzu University, Enshi, Hubei, P.R. China, 445000}
\email{linzhengxiu@outlook.com}
\date{}
\begin{document}
\raggedbottom

\begin{abstract}
Let $\nu_p(G)$ denote the number of Sylow $p$-subgroups of a finite
group $G$. For each odd prime $p$, we determine the largest value
of $\nu_p(H)/\nu_p(G)$ among all pairs $H\le G$ with
$\nu_p(H)<\nu_p(G)$. This value is $4/7$ for $p=3$, $6/11$ for
$p=5$, and $(p-1)/(2p-1)$ for $p\ge7$. In each case a maximal
subgroup of a nonabelian simple group attains the bound.
This settles Conjecture D of Guralnick, Mar\'oti, Mart\'inez Madrid,
Moret\'o and Rizo. We reduce the problem to almost simple groups
and use the arithmetic of subgroup indices and Sylow normalizer
orders to bound the ratio.
\end{abstract}
\maketitle

\section{Introduction}
Let $G$ be a finite group and let $p$ be a prime. We write
$\nu_p(G)$ for the number of Sylow $p$-subgroups of $G$. By
Sylow's theorem, $\nu_p(G)=[G:N_G(P)]$ for $P\in\Syl_p(G)$
and $\nu_p(G)\equiv1\pmod p$. A classical question asks which
integers satisfying this congruence can occur as Sylow numbers.
In 1967, Marshall Hall, Jr.~\cite[Theorems 2.1 and 2.2]{Hall}
obtained a factorization of $\nu_p(G)$ relative to a normal
subgroup of $G$. He showed that every Sylow $p$-number is a
product of Sylow $p$-numbers of simple groups and prime powers
congruent to one modulo $p$.

In this paper we consider how much the Sylow number can change
on passing from $G$ to a subgroup $H$. We always have
$\nu_p(H)\le\nu_p(G)$. Indeed, each Sylow $p$-subgroup of $H$
lies in a Sylow $p$-subgroup of $G$, and each such extension meets $H$ in the original subgroup. For $p$-solvable groups,
Navarro~\cite[Theorem A]{Navarro} proved the stronger assertion
that $\nu_p(H)$ divides $\nu_p(G)$ for every $H\le G$.
Guo and Vdovin~\cite{GV} subsequently reduced the study of
this divisibility property to almost simple groups.

Divisibility has an immediate quantitative consequence. If
$\nu_p(H)$ is a proper divisor of $\nu_p(G)$, then the quotient
$\nu_p(G)/\nu_p(H)$ is an integer greater than one and congruent
to one modulo $p$. Thus
\[
 \rho_p(H,G):=\frac{\nu_p(H)}{\nu_p(G)}\le\frac1{p+1}.
\]
For $A_4<A_5$, however, we have $\nu_3(A_4)=4$ and
$\nu_3(A_5)=10$. Here divisibility fails and the ratio $2/5$
exceeds $1/4$. How close to one can $\rho_p(H,G)$ be when the
two Sylow numbers are distinct?

A connection with fixed point ratios gives a sharp answer under
an additional hypothesis. Suppose that $H$ is maximal in $G$
and contains $P\in\Syl_p(G)$. In the action of $G$ on the
conjugates of $H$, the proportion of points fixed by $P$ is
precisely $\rho_p(H,G)$ \cite[Lemma 5.3]{GMMMR}. Using this
observation, Guralnick, Mar\'oti, Mart\'inez Madrid, Moret\'o
and Rizo~\cite[Theorem C]{GMMMR} proved that if $G$ is generated
by $p$-elements and $H<G$ contains a Sylow $p$-subgroup of $G$, then
\[
             \rho_p(H,G)\le\frac{p-1}{2p-1}.
\]
For odd $p$ the point stabilizer $A_{2p-2}$ in $A_{2p-1}$
attains this bound.

If $p\mid[G:H]$, no conjugate of $H$ contains a Sylow
$p$-subgroup of $G$. In particular, such a Sylow subgroup fixes
no point in the action on the cosets of $H$, although
$\rho_p(H,G)$ is positive. Guralnick et al.~\cite[Conjecture D]{GMMMR}
conjectured that for each odd prime $p$ there is a constant
$f(p)<1$ such that $\rho_p(H,G)\le f(p)$ whenever
$\nu_p(H)<\nu_p(G)$. The restriction to odd primes is necessary.
For $G=\SL_2(q)$ with $q=2^a\ge4$ and $H$ the normalizer of a
split torus, the ratio is $(q-1)/(q+1)$, which tends to one
as $a$ tends to infinity \cite[Section 1]{GMMMR}.

We prove the conjecture and determine the optimal constant for
each odd prime.

\begin{theorem}\label{main}
Let $p$ be an odd prime and $H\le G$. If $\nu_p(H)<\nu_p(G)$, then
\[
 \nu_p(H)\le f(p)\nu_p(G),\qquad
 f(p)=
 \begin{cases}
 4/7 & p=3,\\
 6/11 & p=5,\\
 (p-1)/(2p-1) & p\ge7.
 \end{cases}
\]
For each odd prime $p$, equality holds for some nonabelian
simple group $G$ and some maximal subgroup $H$ of $G$.
\end{theorem}

For $p\ge7$ the optimal bound is therefore unchanged when we
drop both hypotheses of \cite[Theorem C]{GMMMR}. At $p=3$ our
result confirms the prediction in \cite[Sections 1 and 6]{GMMMR}.
At $p=5$ the inclusion $\PSU_4(3)<\mathrm{McL}$ gives
\[
 \rho_5(\PSU_4(3),\mathrm{McL})=\frac{163296}{299376}
 =\frac6{11}>\frac12.
\]
Thus the bound $1/2$ suggested in \cite[Section 1]{GMMMR} for
$p>3$ fails at five.

We outline two features of the proof. First, the reduction in
\cite[Theorem 5.5]{GMMMR} assumes a proposed bound of at least
$1/2$. For $p\ge7$ our bound is smaller. We therefore compare
the Sylow numbers of $G$ and $H$ simultaneously along a minimal
normal subgroup of $G$. When this subgroup is a direct product
of simple groups, we count the contributions of the factors
permuted by a Sylow subgroup of $H$. This allows us to reduce
the problem to an almost simple group for every odd prime.

Second, the Sylow congruence continues to constrain the ratio
even when divisibility fails.
Put $c_p=p+1$ for $p=3,5$ and $c_p=p-1$ for $p\ge7$.
Then $f(p)=c_p/(c_p+p)$. Write a strict ratio as $a/b$ in lowest terms. Since both Sylow numbers are congruent to one modulo $p$,
we have $b-a=jp$ for a positive integer $j$. Cross-multiplication
shows that $a/b\le f(p)$ is equivalent to
\begin{equation}\label{target}
                  a\le j c_p .
\end{equation}
The stronger condition $a\le c_p$ is often easy to check, but
it can fail even for ratios well below the bound. For example,
taking the direct product of two copies of a pair with ratio
$4/7$ at three gives $16/49$, with $a=16$ and $j=11$.
We therefore keep track of the denominator through a subgroup index.

In Section~\ref{red} we carry out the reduction to almost simple
groups. In Section~\ref{as} we derive two tests from
\eqref{target} and the normalizer formula for $\nu_p(G)$, and
apply them to alternating and sporadic socles.
Section~\ref{app:tools} collects the estimates for classical
groups that we use in Sections~\ref{app:def}--\ref{sec:small}.
We treat the exceptional groups in Section~\ref{app:exceptional}.
Finally, in Section~\ref{finish} we assemble the cases and prove
that each bound is sharp.

\section{Reduction to almost simple groups}\label{red}
All groups are finite unless otherwise specified, and $p$ is odd
throughout the proof. Write $m_p$ for
the $p$-part of $m$ and $m_{p'}=m/m_p$. A ratio is called
\emph{strict} if it is less than one.
\begin{lemma}\label{lem:incidence}
Let $Q\in\Syl_p(H)$, where $H\le G$, and let $t_G(Q)$ count the
Sylow $p$-subgroups of $G$ containing $Q$. For $D\le N_G(Q)$,
\[
 \nu_p(D)\le t_G(Q)\le 1/\rho_p(H,G),\qquad t_G(Q)\equiv1\pmod p.
\]
If $\rho_p(H,G)>1/(p+1)$, there is a unique $P\in\Syl_p(G)$
containing $Q$, and $N_G(Q)\le N_G(P)$.
\end{lemma}
\begin{proof}
We count the fixed points of $Q$ on $\Syl_p(G)$. These are precisely the extensions
of $Q$, since $Q\le N_G(P)$ implies that $QP$ is a $p$-group
and hence $Q\le P$ for $P\in\Syl_p(G)$. Counting orbits gives
$t_G(Q)\equiv\nu_p(G)\equiv1\pmod p$ \cite[3.1.7]{KS}. Each extension meets $H$ in
$Q$, so the $\nu_p(H)$ conjugates of $Q$ in $H$ have disjoint sets
of extensions. For $T\in\Syl_p(D)$, the $p$-group $QT$ extends
to a Sylow subgroup of $G$ meeting $D$ in $T$. Distinct $T$
therefore give distinct extensions of $Q$. This proves both bounds. If $t_G(Q)<p+1$, then $N_G(Q)$ fixes the unique extension.
\end{proof}

Central quotients and normal subgroups of $p'$-index preserve Sylow
numbers. In the first case the inverse image of a Sylow subgroup
has a unique Sylow $p$-subgroup, and in the second all Sylow
$p$-subgroups lie in the normal subgroup. We apply these facts
to $G$ and $H$ simultaneously.

\begin{lemma}\label{lem:core}
Let $N\trianglelefteq G$, and choose $Q\in\Syl_p(H)$ inside
$P\in\Syl_p(G)$. Then
\begin{equation}\label{eq:factor-ratio}
 \rho_p(H,G)=\rho_p(HN/N,G/N)\,\rho_p((H\cap N)Q,NP).
\end{equation}
If $N\le H$, the second factor is $1/d$, where $d$ is a positive
integer congruent to one modulo $p$. Thus a ratio greater than
$1/(p+1)$ is unchanged on factoring out $N\le H$.
\end{lemma}
\begin{proof}
We recall the counting argument behind the formulas of Hall
\cite[Theorem 2.1 and (2.4)]{Hall}. Projection maps $\Syl_p(G)$
onto $\Syl_p(G/N)$ with equal fibres by conjugacy. The fibre
over $NP/N$ is $\Syl_p(NP)$, since $P$ already has full Sylow
order. Thus $\nu_p(G)=\nu_p(G/N)\nu_p(NP)$. Applying the same
argument in $H$ to $H\cap N$ proves \eqref{eq:factor-ratio}.

Put $R=P\cap N$. Intersecting the Sylow subgroups of $NP$
with $N$ maps them onto $\Syl_p(N)$, again with equal fibres.
The fibre over $R$ is precisely $\Syl_p(N_{NP}(R))$,
since $P\le N_{NP}(R)$ and $R$ is normal there. Thus
\begin{equation}\label{eq:hall}
 \nu_p(NP)=[N:N_N(P)]=\nu_p(N)\nu_p(N_{NP}(R)/R).
\end{equation}
Combining the two fibre counts gives, without assuming $N\le H$,
\begin{equation}\label{normal-div}
 \nu_p(N)\nu_p(G/N)\mid \nu_p(G).
\end{equation}
If $N\le H$, then $R=Q\cap N$ since $Q\cap N\in\Syl_p(N)$.
Write $B=N_N(R)/R$, a $p'$-group. For $T=P,Q$ we have
$N_{NT}(R)/R=B\rtimes (T/R)$, so its Sylow number is
$[B:C_B(T/R)]$. Indeed an element of $B$ normalizing $T/R$
centralizes it, as the commutators lie in the intersection.
Cancelling $\nu_p(N)$ in \eqref{eq:hall} for $NP$ and $NQ$ gives
\[
 d=\nu_p(NP)/\nu_p(NQ)=[C_B(Q/R):C_B(P/R)].
\]
This integer is congruent to one modulo $p$ by Sylow's theorem.
If $d>1$, the first factor in \eqref{eq:factor-ratio} is at
most one by Lemma~\ref{lem:incidence}, giving the claim.
\end{proof}

When $H$ contains a Sylow $p$-subgroup of $G$, we will use the
following result of Guralnick et al.~\cite[Theorem C]{GMMMR}.

\begin{theorem}\label{thm:full}
Suppose $G$ is generated by $p$-elements and $H<G$ contains a Sylow
$p$-subgroup of $G$. Then $\ratio HG\le\frac{p-1}{2p-1}$. If $G$ has no factor group isomorphic to an alternating group $A_m$
with $p+1<m<p^2-p$, or to $\SL_2(p+1)$ for a Mersenne prime $p$,
then $\ratio HG\le1/(p+1)$.
\end{theorem}
The reduction in \cite[Theorem 5.5]{GMMMR} assumes a bound
at least $1/2$, whereas $f(p)<1/2$ for $p\ge7$. We give the
reduction directly. To treat the direct products left open
in \cite[Remark 5.6]{GMMMR}, we use the following count both
in the ambient group and in its subgroup.

\begin{lemma}\label{product}
Let $B=B_1\times\cdots\times B_t$ be normal in $Y=BU$, where
$U\in\Syl_p(Y)$ acts transitively on the index set, carrying
each factor to the indicated factor by conjugation. We allow
trivial factors with this specified action on the indices.
Let $U_1$ be the stabilizer of the first index in $U$. Then
\[
 \nu_p(Y)=|B_1|_{p'}^{\,t-1}\nu_p(B_1U_1).
\]
\end{lemma}
\begin{proof}
Put $R=U\cap B=\prod R_i$, where $R_i=U\cap B_i\in\Syl_p(B_i)$.
In $N_Y(R)/R$ the normal $p'$-subgroup $N_B(R)/R$ intersects
$U/R$ trivially. Consequently
\[
 N_B(U)/R=C_{N_B(R)/R}(U)
 =C_{\prod_i(N_{B_i}(R_i)/R_i)}(U).
\]
Here the first equality follows by taking the normalizer of
$U/R$ in $N_B(R)/R$, which centralizes $U/R$ by the trivial
intersection. Projection onto the first coordinate identifies the
fixed subgroup with $C_{N_{B_1}(R_1)/R_1}(U_1)$. Indeed, transport
a fixed first coordinate to any index by an element of $U$.
Two choices differ at the source by an element of $U_1$, so this
defines a unique $U$-fixed tuple. Also $R_1=B_1\cap U_1$ and
$U_1\in\Syl_p(B_1U_1)$, since $[B_1U_1:U_1]=[B_1:R_1]$
is prime to $p$. The same argument in $B_1U_1$ gives
$C_{N_{B_1}(R_1)/R_1}(U_1)=N_{B_1}(U_1)/R_1$.
Now $\nu_p(Y)=[B:N_B(U)]$ and $\nu_p(B_1U_1)=[B_1:N_{B_1}(U_1)]$,
which gives the formula.
\end{proof}

\begin{proposition}\label{reduce}
Suppose $f(p)<\rho_p(H,G)<1$ and choose such a pair minimizing
first $|G|$ and then $[G:H]$. Then $G$ is almost simple with
socle $S$ of order divisible by $p$, and $H$ is core-free and
maximal. For $Q\in\Syl_p(H)$ we have $G=SQ$ and $p\mid[G:H]$.
\end{proposition}
\begin{proof}
We first prove that $H$ is maximal. If $H<M<G$, every strict factor of
$\rho_p(H,G)=\rho_p(H,M)\rho_p(M,G)$ is at least $\rho_p(H,G)$.
At least one factor is strict. The first would
contradict minimality of $|G|$ if strict, and the second would
contradict minimality of $[G:H]$ if strict. This proves maximality. Factoring out the core
preserves the ratio by Lemma~\ref{lem:core}, so the core is trivial.

Let $A$ be minimal normal in $G$ and choose $P\in\Syl_p(G)$
containing $Q$. Since $H$ is core-free, $A\nleq H$, whence
$AH=G$ by maximality. Now \eqref{eq:factor-ratio} gives
$\rho_p(H,G)=\rho_p((H\cap A)Q,AP)$. If $AP<G$, this is the same counterexample ratio in a smaller
ambient group. Thus $AP=G$ and $G/A$ is a $p$-group. Since $H$ maps onto $G/A$, its Sylow subgroup
$Q$ also maps onto $G/A$, giving $G=AQ$. Navarro's theorem excludes $p$-solvable
groups, since a strict ratio for such a group is the reciprocal
of an integer congruent to one modulo $p$. In particular $A$
is neither a $p$-group nor a $p'$-group. Being characteristically
simple, it is $S_1\times\cdots\times S_t$ with
nonabelian simple factors of order divisible by $p$, permuted
transitively by $Q$. Indeed the $G$-orbits give normal
subproducts and $A$ fixes each factor. A distinct minimal normal
subgroup would intersect $A$ trivially and embed in $G/A$,
contradicting the same argument for that subgroup.

We now show that $t=1$. Suppose otherwise and let $P_1$ and $Q_1$ be the stabilizers of the
first factor in $P$ and $Q$. By Lemma~\ref{product},
$\nu_p(G)=|S_1|_{p'}^{t-1}\nu_p(S_1P_1)$. Put $C=H\cap A$,
so $H=CQ$, and write $M_i$ for the projection of $C$ onto $S_i$.
These projections are conjugate under $Q$. We distinguish two cases. If all the projections are surjective,
Goursat's lemma expresses $C<A$ as a product of $b<t$ diagonal
copies of $S_1$. Indeed, in adjoining the last factor to a
subdirect product, the kernel of projection to the preceding
factors is normal in $S_t$, so is either $S_t$ or trivial. In the
latter case the map from the preceding product onto $S_t$ factors
through one simple direct factor, since the factor images are
commuting normal subgroups of $S_t$. Thus
$\nu_p(H)=[C:N_C(Q)]$ divides $|C|_{p'}=|S_1|_{p'}^b$
since $C\cap Q\in\Syl_p(C)$. As $b\le t-1$, this divides
$\nu_p(G)$. The strict ratio is therefore at most $1/(p+1)$
by the Sylow congruence.

We may now assume that every $M_i$ is proper. Maximality in
$H\le(\prod_i M_i)Q<G$ gives $C=\prod_i M_i$. Here the product
is normalized by $Q$, and contains $Q\cap A$, so the intersection
of the middle group with $A$ is exactly the product. Applying
Lemma~\ref{product} to $H$ with the same index set gives
\[
 \rho_p(H,G)=\frac{\rho_p(M_1Q_1,S_1P_1)}
 {[S_1:M_1]_{p'}^{\,t-1}}.
\]

The numerator on the right is at least $\rho_p(H,G)>f(p)$.
If it were strict, $M_1Q_1\le S_1P_1\le N_G(S_1)<G$ would
contradict minimality. Hence it equals one. In particular
$[S_1:M_1]_{p'}^{\,t-1}=\nu_p(G)/\nu_p(H)$ is an integer
greater than one and congruent to one modulo $p$. It is at
least $p+1$, again a contradiction.
Thus $t=1$. The normal subgroup $C_G(A)$ meets $A$ trivially
and so must be trivial by uniqueness of $A$. Conjugation embeds
$G$ in $\Aut(A)$ with $A$ identified with its inner automorphism
group. We take $S=A$. Finally $S$ is generated
by its $p$-elements, since they generate a nontrivial normal
subgroup of $S$. Hence $G=SQ$ is also generated by $p$-elements. If $p\nmid[G:H]$, then
$Q\in\Syl_p(G)$, and Theorem~\ref{thm:full} gives
$\rho_p(H,G)\le(p-1)/(2p-1)\le f(p)$, a contradiction.
\end{proof}

\section{Almost simple groups}\label{as}
We use the notation of Proposition~\ref{reduce}. Thus $K=H\cap S$,
$X=SQ=G$ and $L=KQ=H$. Write $U\in\Syl_p(X)$ with $Q\le U$ and
$R=U\cap S$. A \emph{cover} of $K$ is a maximal subgroup of $S$
containing $K$. Let $\mu(S)$ be the minimum proper subgroup index of $S$.

\begin{proposition}\label{prop:transfer}
Let $K\le M<S$. Put $D=|N_S(R)|_{p'}$, $J=[S:M]_{p'}$ and
$g=(D,J)$. For $\rho_p(H,G)=a/b$ in lowest terms we have
\begin{align}
 \frac ab&=\frac{|N_S(U)|_{p'}}{[S:K]_{p'}\,|N_K(Q)|_{p'}}
           =\frac{D}{Je}\quad(e\in\mathbb N),&
 a&\mid D/g,\qquad J/g\mid b,\label{num}\\
 \rho_p(H,G)&\le\min\left\{\frac{|M|_{p'}}{\nu_p(S)},
       \frac{|N_S(U)|}{\mu(S)|K|_p}\right\},&
 \frac{|M|_{p'}}{\nu_p(S)}&=\frac DJ\le\frac{|N_S(R)|}{[S:M]} .
 \label{eq:transfer}
\end{align}
Thus $D/g\le c_p$ or $D/J\le f(p)$ suffices to exclude $M$.
\end{proposition}
\begin{proof}
Since $H=KQ$ and $G=SU$, the two Sylow numbers are $[K:N_K(Q)]$
and $[S:N_S(U)]$. Taking $p'$-parts, we obtain the first expression in \eqref{num}.
Now $N_S(U)\le N_S(R)$, and
$e=[N_S(R):N_S(U)]_{p'}[M:K]_{p'}|N_K(Q)|_{p'}$.
Cancel $g$ and observe that the numerator left is coprime to $J/g$.
As $R\le N_S(U)$ we have $|N_S(U)|_p=|S|_p$, and thus
\[
 \frac{|N_S(U)|_{p'}}{[S:K]_{p'}}
 =\frac{|N_S(U)|}{[S:K]|K|_p}
 \le\frac{|N_S(U)|}{\mu(S)|K|_p}.
\]
Similarly $D/J=|N_S(R)|/([S:M]|M|_p)$.
For the last assertion, the first test gives $a\le D/g\le c_p\le jc_p$
in \eqref{target}, while the second bounds the ratio directly.
\end{proof}

The identities and bounds in Proposition~\ref{prop:transfer}
hold whenever $S\trianglelefteq G$ is nonabelian simple,
$G=SQ$, $H=KQ$, $K=H\cap S<S$ and $Q\in\Syl_p(H)$.
For these identities and upper bounds we may choose any
$U\in\Syl_p(G)$, taking $R=U\cap S$. Indeed $G=SU$ since
$G/S$ is a $p$-group, and conjugacy preserves the normalizer
orders. The exclusion by $D/g$ requires a strict ratio.

For the next test return to the pair in Proposition~\ref{reduce}
and choose $U$ containing $Q$. Put $I=[S:K]_{p'}$.
Since $\rho_p(H,G)>f(p)>1/(p+1)$, Lemma~\ref{lem:incidence}
gives $N_K(Q)\le N_S(U)$. Hence
\begin{equation}\label{divisor}
 \rho_p(H,G)=A/I,\quad
 A=[N_S(U):N_K(Q)]_{p'}\mid D,\quad
 A\equiv I\pmod p,\quad f(p)I<A<I.
\end{equation}
In particular, at three, if $D\mid8$, a counterexample has
$a/b=8/11$. Indeed $a\mid8$ and $a>4$ force $a=8$, and
$8<b<14$ with $b\equiv8\pmod3$ forces $b=11$.
Thus $11$ must divide $|S|$, since $b\mid[S:N_S(U)]$.

No $Q$-invariance of $M$ is required in \eqref{eq:transfer}.
If $Q$ does normalize $M$, then $H\le MQ<G$ forces $K=M$.
This distinction matters in the presence of field automorphisms.
We use $P$ locally for a Sylow subgroup of the group under discussion.
\begin{lemma}\label{lem:fixed-normalizer}
Let $S\trianglelefteq X=SU$, where $U\in\Syl_p(X)$,
and put $R=U\cap S$ and $D=N_S(R)/R$. Then
$N_S(U)/R=C_D(U/R)$ and
$\nu_p(X)=|S|_{p'}/|C_D(U/R)|$.
If $U=R\rtimes A$, then $C_D(U/R)=C_D(A)$.
\end{lemma}
\begin{proof}
In $N_X(R)/R$ the normal $p'$-subgroup $D$ meets $U/R$ trivially.
Hence $N_S(U)/R=N_D(U/R)=C_D(U/R)$, since the commutators lie
in the intersection. Now apply \eqref{eq:hall}.
\end{proof}

\subsection{Cyclic Sylow subgroups of the socle}
We first relate the Sylow number ratio to the fixed point ratio of a single element. For a conjugacy class $C=x^X$ of $p$-elements meeting $Q$, we have
\begin{equation}\label{eq:class}
 \rho_p(L,X)\le \fpr(x,X/L)\frac{|C\cap U|}{|C\cap Q|},
 \qquad \fpr(x,X/L)=\frac{|C\cap L|}{|C|}.
\end{equation}
Every $y\in C$ lies in the same number $c$ of Sylow subgroups
of $X$. For $y\in C\cap L$, distinct Sylow subgroups of $L$
containing $y$ extend to distinct Sylow subgroups of $X$, as is
seen by intersecting with $L$. Thus
$\nu_p(X)|C\cap U|=c|C|$ and $\nu_p(L)|C\cap Q|\le c|C\cap L|$.

If $R$ is cyclic and $p\mid |K|$, choose $x\in Q\cap S$ of order
$p$. Since $S\trianglelefteq G$, we have
$x^G\cap U\subseteq\langle x\rangle\le Q$ by uniqueness of the
order-$p$ subgroup of $R$. Thus $x^G\cap U=x^G\cap Q$,
so \eqref{eq:class} gives $\rho_p(H,G)\le\fpr(x,G/H)$.
The action on $G/H$ is faithful and primitive by
Proposition~\ref{reduce}. By \cite[Corollary 3 and Table 1]{BG}, this is at most $1/p$ outside alternating
socles, the projective line action of $\PSL_2(q)$ and the
$\Sp_6(2)$ exception at three, where $R$ is noncyclic.
Indeed these are the only odd-prime rows in that table, and
$\Sp_6(2)$ contains $C_3^3$ on three orthogonal planes.
In a projective line action a nonidentity element in the socle
fixes at most two points, giving $2/(q+1)\le2/5<f(p)$ for $q\ge4$.
If $G=S$ and $p\nmid|K|$, then $\nu_p(H)=1$ and
$\nu_p(S)\ge p+1$ by simplicity and the Sylow congruence.

\begin{lemma}\label{lem:finite-lang-descent}
Let $\sigma$ be a Steinberg endomorphism of a connected algebraic
group $\mathbf G$, $F=\sigma^a$ and $g\in\mathbf G^F$.
If $\prod_{i=0}^{a-1}\sigma^i(g)=1$, then $g\sigma$ is conjugate
to $\sigma$ by an element of $\mathbf G^F$.
\end{lemma}
\begin{proof}
By the Lang--Steinberg theorem \cite{Lang,MT}, we may choose $h\in\mathbf G$ with
$g=h^{-1}\sigma(h)$. Since
$1=\prod_{i=0}^{a-1}\sigma^i(g)=h^{-1}\sigma^a(h)=h^{-1}F(h)$,
we have $h\in\mathbf G^F$ and $h(g\sigma)h^{-1}=\sigma$.
\end{proof}

\begin{lemma}\label{thm:cyclic-AS}
A classical socle other than $\PSL_2(q)$ or an alternating group
has noncyclic Sylow $p$-subgroups in a minimal counterexample.
\end{lemma}
\begin{proof}
Suppose that $R$ is cyclic. By the preceding estimate, we need only consider the case
$p\nmid|K|$ and $X>S$. Write $\eta=1$ for linear and $\eta=-1$
for unitary groups.
In defining characteristic the unipotent radical of a Borel
subgroup is noncyclic in these dimensions. Indeed, for relative
rank at least two, distinct simple root groups contribute
nontrivial factors to the quotient by the nonsimple positive
root groups. In the remaining rank-one case $\PSU_3(q)$ the
unipotent radical has an additive quotient of order $q^2$
given by the first superdiagonal parameter.
Cyclicity also excludes triality and diagonal outer $p$-factors.
Indeed, if $p\mid(n,q-\eta)$ in type $\PSL$ or $\PSU$,
the projective diagonal torus has elementary abelian $p$-rank
at least $n-2$. At $n=p=3$, adjoining a cyclic permutation
matrix gives projective Sylow order $3^{2v_3(q-\eta)}$ and a
subgroup $C_3^2$. For triality $p=3$ and $P\Omega_8^+(q)$ in cross characteristic
contains $C_3^2$ from two commuting $\SL_2(q)$ factors in a
split four-space, since the central kernels are $2$-groups.
By the description of outer automorphisms \cite{KL,Wilson},
$X/S$ is conjugate to a subgroup of the standard field group.
Indeed the diagonal subgroup has $p'$-order, and the projection of
$X/S$ modulo that subgroup has no graph part. In the inverse image
of this projection the two complements to the diagonal subgroup
are conjugate by Schur--Zassenhaus. After inner-diagonal
conjugation, write
$X=S\rtimes\langle\sigma\rangle$, $|\sigma|=p^a$ and
$q=q_0^{p^a}$. Realize $S\lhd\mathbf G^F$ in the connected
adjoint group with $F=\sigma^{p^a}$. For a twisted type take for $\sigma$ the defining Steinberg
map over $q_0$ with the same twist, which works since $p^a$ is odd.
Its restriction generates the field subgroup in question. For
a twist of order two its square generates the usual subgroup
of odd order, since $p^a$ is odd.
Since $Q\cap S=Q\cap K=1$ and $X=SQ$, the projection
$Q\to X/S$ is an isomorphism. The unique lift $g\sigma\in Q$
of $\sigma S$ has order $p^a$, so $Q=\langle g\sigma\rangle$
and $\prod_{i=0}^{p^a-1}\sigma^i(g)=1$. Lemma~\ref{lem:finite-lang-descent} conjugates $Q$
to $\langle\sigma\rangle$ inside $\mathbf G^F$, which normalizes $S$.
The fixed group contains the same-type derived group over $q_0$,
whose order is divisible by $p$, since $q\equiv q_0\pmod p$
and the diagonal indices are $p'$ at both field sizes. This
derived group lies in $S$ as $\mathbf G^F/S$ is abelian. Its simple central quotient
has nonnormal Sylow $p$-subgroups, so the same holds for the
derived group itself. At $\Sp_4(2)$ use $A_6$.
The nonsimple $\PSU_3(2)$ endpoint would force $p=3$ and
noncyclic socle Sylows, already excluded. Consequently
$\rho_p(L,X)\le1/(p+1)$ by Lemma~\ref{lem:incidence}.

\end{proof}
\subsection{Alternating socles}
\begin{theorem}\label{alt:summary}
The socle in Proposition~\ref{reduce} cannot be alternating.
\end{theorem}
\begin{proof}
If $S=A_n$, then $G=S$, since $\operatorname{Out}(A_n)$ is a
$2$-group even for $n=6$. We have $p\mid |H|$, since otherwise
$\nu_p(H)=1$. Thus $p^2\mid n!$ and $n\ge2p$.
As every $p$-subgroup of $S_n$ is even, the Sylow sets in
$S_n$ and $A_n$ coincide, and likewise for a subgroup of $S_n$
and its intersection with $A_n$. In particular we may construct
extensions in $S_n$. For $n=\sum a_i p^i$ put $s(n)=\sum a_i$. The standard Sylow
subgroup has $a_i$ orbits of size $p^i$, with the iterated
wreath product $T_i$ of $i$ copies of $C_p$ on each ($T_0=1$).
Since $p$ is odd, \cite[Section 2.2]{Branch} gives
\begin{equation}\label{alt:nuformula}
 F(n)=\nu_p(A_n)=\nu_p(S_n)=
 \frac{n!}{p^{(n-s(n))/(p-1)}\prod_i (p-1)^{ia_i} a_i!}.
\end{equation}

We give a direct verification of \eqref{alt:nuformula}. Write $n=pt+r$, $0\le r<p$.
In the usual action of $C_p^t\rtimes W$, $W\in\Syl_p(S_t)$,
the individual $p$-cycles generate the base, since an element
moving blocks moves at least $p^2$ letters. Thus the normalizer
preserves the $t$ blocks and the $r$ fixed points. It induces
$N_{S_t}(W)$ on the blocks, using the natural permutation lifts.
Its kernel on the blocks has order
$r!\,p^t(p-1)^{s(t)}$: in each block the multiplier in
$N_{S_p}(C_p)/C_p$ must be constant on its $W$-orbit, and this
condition suffices by conjugating the lifts of $W$. Recursion
from $n<p$ gives \eqref{alt:nuformula}.

Suppose $Q$ has at least $p$ orbits of length $p^i$. Extend $Q$
first to a product of Sylow subgroups on its orbits, choosing
on each orbit a Sylow subgroup containing the induced group. On $p$ of
these orbits we can extend $T_i^p$ further in
$N_{S_{p^i}}(T_i)\wr S_p$. Modulo $T_i^p$ the base has order
$h^p$, where $h=(p-1)^i$, and the fixed subgroup of a top
$p$-cycle in this base is exactly the diagonal of order $h$.
This constructs at least $(p-2)!h^{p-1}$ distinct Sylow
subgroups on the union, each of order $p|T_i|^p$.
Here the top contributes $(p-2)!$ Sylow subgroups and,
for each of them, conjugation by the base contributes
$h^p/h$ complements in the quotient, since the normalizer
in the base equals the centralizer and all complements are
conjugate there by Sylow conjugacy. As the order
$p|T_i|^p$ is the full $p$-part of $(p^{i+1})!$, the choices
remain distinct on extending to all $n$ points by intersection
with the symmetric group on the union.
By Lemma~\ref{lem:incidence} the only possible repetition of
this kind is $p=3$, $i=0$, with exactly three fixed points.
Otherwise $(p-2)!h^{p-1}>1$, or there are at least four fixed
points
(on four fixed points the four possible triples give distinct
Sylow subgroups of $S_4$). The argument holds for every $p$-group
$Q^*$ containing $Q$, since $1\le t_G(Q^*)\le t_G(Q)=1$.

\emph{Intransitive case.}
By maximality $H=(S_u\times S_v)\cap A_n$, $u+v=n$.
The Sylow subgroup $Q$ has the combined orbit lists of the
two factors. Since $p\mid\binom nu$, Legendre's formula gives
$s(u)+s(v)>s(n)$. At the first carry the two digits give
at least $p$ orbits of that size. Thus $p=3$ and the units
digits sum to exactly three. Interchanging
the parts if necessary, $u=3a+1$, $v=3b+2$. Put $t=a+b+1=n/3$.
Adjoin the three-cycle on the fixed points. This adds a single
orbit of length three and leaves no fixed points. The orbit
bound applied again shows that for the ternary digits $\alpha_i,\beta_i$ of $a,b$ we have
$h=1+\alpha_0+\beta_0\le2$ and $\alpha_i+\beta_i\le2$ for
$i>0$. Thus $t\equiv h\not\equiv0\pmod3$. In
\eqref{alt:nuformula} the extra factor of three comes from
the carry. The extra multiplier two cancels the $2!$ from
the two fixed points of the second factor, giving
\[
 \frac{F(u)F(v)}{F(n)}=
 \frac{3h\prod_i\binom{\alpha_i+\beta_i}{\alpha_i}}
      {\binom{3t}{3a+1}}\le \frac ht .
\]
Indeed, the product is at most $\binom{t-1}a$ by choosing whole
blocks of sizes $3^i$, while choosing one point and $a$ whole
triples outside its triple gives at least $3t\binom{t-1}a$
distinct choices, since the partially used triple identifies
the chosen point. For $t\ge4$ we get $h/t\le1/2$. Since
$3\nmid t$ and $n\ge6$, only $t=2$ remains. The splits
$1+5$ and $4+2$ give respectively $10/10=1$ and $4/10=2/5$.

\emph{Imprimitive case.}
Now $H=(S_m\wr S_k)\cap A_n$ with $m,k\ge2$, $mk=n$.
Write $m=\sum a_i p^i$ and $k=\sum b_jp^j$. A standard Sylow
subgroup has $c_l=\sum_{i+j=l}a_i b_j$ orbits of length $p^l$.
Indeed each orbit of $p^j$ blocks joins corresponding
$p^i$-orbits in the blocks. All $c_l<p$ by the orbit argument,
since $a_0,b_0\le2$ at three and their product cannot be three.
Thus $s(mk)=s(m)s(k)$. If $k<p$, then $s(k)=k$ and
$v_p((mk)!)=k v_p(m!)+v_p(k!)$, contrary to $p\mid[G:H]$. Thus $k\ge p$.

Write $R(k)=\nu_p(S_m\wr S_k)/F(mk)$, and take $t=p^j$ with
$j\ge1$ and $b_j>0$. For $t$ blocks, the top Sylow subgroup
is transitive, so
$\nu_p(S_m\wr S_t)=F(t)|S_m|_{p'}^{t-1}F(m)$.
Indeed, for a fixed top Sylow group $V$ all Sylow groups
above it lie in $S_m^t\rtimes V$ and are Sylow there. Apply
Lemma~\ref{product} with $U=T^t\rtimes V$, $T\in\Syl_p(S_m)$.
In $S_m U_1$ the remaining base factors of $U$ and the point
stabilizer $V_1$ generate a $p$-group commuting with the first
$S_m$, so $\nu_p(S_m U_1)=F(m)$. Multiplication by $F(t)$
counts the choices of $V$. Shifting digits in \eqref{alt:nuformula} gives
\[
 R(t)=\frac{t!(m!)^t}{(mt)!}
 \left[p^{(t-1)/(p-1)}(p-1)^j\right]^{s(m)-1}
 \le\frac{(t!)^m(m!)^t}{(mt)!}\le\frac{2^t}{\binom{2t}t}\le\frac25 .
\]
The bracket is a normalizer order in $S_t$ and $s(m)\le m$.
The first upper bound decreases with $m$ since its consecutive
ratio is $\prod_{i=1}^t (m+1)i/(mt+i)\le1$. Setting $m=2$
gives the next bound, whose consecutive ratio in $t$ is
$(t+1)/(2t+1)<1$. Its value at $t=3$ is $2/5$.

If $k>t$, the image of a Sylow subgroup on the blocks is
Sylow in $S_k$, so it has an orbit of size $t$ since $b_j>0$. For a fixed choice the entire Sylow subgroup
of $S_m\wr S_k$ lies in the product of the wreath products on
these blocks and the remaining blocks. It is Sylow there.
Summing over the choices of the $t$-set and using
\eqref{alt:nuformula} without borrowing in $mk-mt$ gives
\[
 R(k)\le \frac{B\prod_i\binom{c_{i+j}}{a_i}}{\binom{mk}{mt}}
          R(t)R(k-t),\qquad B=\binom kt .
\]
The denominator is at least $B^m$ by choosing $t$ points in each
of $m$ disjoint $k$-sets. If $m\ge p$, use
$\binom{c_{i+j}}{a_i}\le(p-1)^{a_i}$, $s(m)\le m-1$ and
$B\ge k>t\ge p$. Thus the product is at most $B^{m-1}$.
Otherwise it equals
$\binom{mb_j}m$ with $mb_j<p$. This is one for $b_j=1$ and
at most $2^{mb_j}\le b_j^t\le B$ otherwise, since $mb_j<p\le t$
and one can choose one block from each of $t$ disjoint sets
of $b_j$ blocks. Consequently the coefficient is at most one.
Now $R(k-t)\le1$ by Lemma~\ref{lem:incidence}, so
$R(k)\le R(t)\le2/5<f(p)$, a contradiction.

\emph{Primitive case.}
Here $\nu_p(H)\le |H|/p<3^n/p$ by \cite[Corollary 1.2]{Maroti}.
For $n=pt+r$, $0\le r<p$, put
\[
 C(n,p)=\frac{n!}{r![p(p-1)]^t t!}\le F(n).
\]
Indeed the normalizer preserves the bottom $C_p^t$ as shown
above, and its order is at most $r![p(p-1)]^t t!$.
For $t\ge2$, $C(pt+r,p)/C(pt,p)=\binom{pt+r}r\ge3^r$ and
\[
 \frac{C((t+1)p,p)}{C(tp,p)}=
 \frac{\prod_{i=1}^{p-1}(tp+i)}{p-1}>3^p
 \qquad (p\ge5\ \text{or}\ t\ge3).
\]
In the binomial coefficient each factor $(pt+i)/i$ is at
least three for $1\le i\le r$. For the last inequality one can use $(2p+1)^{p-1}/(p-1)$
when $p\ge5$, and $10\cdot11/2$ when $p=3$.
Now $C(2p,p)>3^{2p}$ for $p\ge7$. Indeed the inequality holds at
seven, and replacing the integer $p$ by $p+1$ multiplies $C(2p,p)$
by $(2p+2)(2p+1)(p-1)^2/(p+1)^2>9$. Also $C(15,5)>3^{15}$ and
$C(21,3)>3^{21}$. Whenever $F(n)>3^n$, the ratio is less than $1/p$.
For $p=5$, \cite[Corollary 1.4]{Maroti}
gives $|H|\le7920$ for $10\le n\le11$ and $|H|\le95040$ for
$12\le n\le14$. Here $F(n)$ is at least $F(10)=4536$ and
$F(12)=299376$, respectively. Indeed orders outside that list
are at most $2^{n-1}$, and within it the two ranges are bounded
by $|M_{11}|$ and $|M_{12}|$, respectively. The resulting
ratios are at most $7920/(5\cdot4536)$ and
$95040/(5\cdot299376)$, both below $6/11$.
For $p=3$ and $13\le n\le20$, substitution in
\eqref{alt:nuformula} gives $F(n)>3^n$. At $n=6,\ldots,12$
the values of $|N_{A_n}(U)|_{3'}$ are $4,4,8,2,2,4,4$.
By \eqref{num} only $n=8$ remains, when a strict ratio greater
than $4/7$ would have reduced fraction $8/11$, contrary to
$11\nmid F(8)=280$.
\end{proof}

\subsection{Sporadic socles}
\begin{theorem}\label{a:sporadic}
The socle in Proposition~\ref{reduce} cannot be sporadic.
Moreover $\rho_5(\PSU_4(3),\mathrm{McL})=6/11$.
\end{theorem}
\begin{proof}
As in the alternating case, we have $G=S$, since $|\operatorname{Out}(S)|\le2$.
Only $p\mid |H|$ and $p\mid[S:H]$ need be considered.
We take $M=H$ in \eqref{num}. The table lists all cases with
$D/J>f(p)$ and $D/(D,J)>c_p$. We give both normalizer orders,
so that the last column can be obtained directly as
$|N_S(U)|/([S:H]|N_H(Q)|)$.
\begin{center}\small
\begin{tabular}{@{}lclrrrrr@{}}\toprule
$S$&$p$&$H$&$D$&$J$&$|N_S(U)|$&$|N_H(Q)|$&$\rho_p(H,S)$\\\midrule
$M_{11}$&3&$S_5$&16&22&144&12&$2/11$\\
$\mathrm{Suz}$&3&$G_2(4)$&16&22&34992&432&$1/22$\\
$\mathrm{Co}_3$&3&$\mathrm{HS}$&32&46&69984&288&$1/46$\\
$\mathrm{Co}_2$&5&$\PSU_6(2).2$&96&92&12000&240&$1/46$\\
$\mathrm{McL}$&5&$\PSU_4(3)$&24&11&3000&20&$6/11$\\\bottomrule
\end{tabular}
\end{center}
We explain how we obtained the table. We use the maximal subgroup records
in \cite{Atlas,CTbl,DLPMonster,DLPPMonster}, with classes
numbered as in \cite{CTbl}. For $T\in\Syl_3(Y)$ write
$d(Y)=|N_Y(T)|_{3'}$. The stored normalizers
\cite{CTbl,Ostermann} suffice except at three for
$\mathrm{Fi}_{24}'$ and the Monster. For either simple group
we have
\[
 d(S)=\max\{d(M): M\text{ maximal in }S,\ 3\nmid[S:M]\}.
\]
Indeed each such $M$ can be conjugated to contain $U$, so
$N_M(U)\le N_S(U)$. Conversely $N_S(U)$ is proper by simplicity
and a maximal subgroup containing it gives equality.

For these two groups the following table gives all such classes.
The fourth column gives the quotient by a normal
$3$-subgroup of the order in the third column, using the structures in \cite[records
\texttt{F3+} and \texttt{M}]{CTbl}. Write $M$ for a maximal
subgroup and $\mathbb M$ for the Monster.
\begin{center}\small
\begin{tabular}{@{}lrrlr@{}}\toprule
$S$ & Class & Kernel order & Quotient & $d(M)$\\\midrule
$\mathrm{Fi}_{24}'$ &5&$3^7$&$\Omega_7(3)$&4\\
 &6&$3^{11}$&$\PSU_5(2).2$&8\\
 &10&$3^{13}$&$\GL_3(3)$&8\\
 &11&$3^{14}$&$(A_5\times 2A_4).2$&8\\\midrule
$\mathbb M$&7&$3^{13}$&$2.\mathrm{Suz}.2$&64\\
 &11&$3^8$&$P\Omega_8^-(3).2_3$&32\\
 &14&$3^{17}$&$M_{11}\times 2S_4$&64\\
 &15&$3^{17}$&$\PSL_3(3)\times SD_{16}$&64\\\bottomrule
\end{tabular}
\end{center}
A normal $3$-subgroup lies in every Sylow $3$-subgroup, so
passing to the quotient preserves $d$. A central cover of degree
two doubles $d$ by central projection, and an extension of index
two doubles it by the Frattini argument. It is multiplicative
on direct products. The Borel tori in $\Omega_7(3),\GL_3(3)$,
$P\Omega_8^-(3),\PSL_3(3)$ give respectively
$2^3/2,2^3,2^3\cdot4/2,2^2$ \cite{CarterLT,MT}. Also
$d(A_5)=d(2A_4)=2$, $d(2S_4)=4$ by counting the subgroups of
order three, and $d(M_{11})=d(\mathrm{Suz})=16$ by \cite{CTbl}.

In $\PSU_5(2)=\SU_5(2)$ a Sylow three-subgroup is
$E\rtimes\langle w\rangle$, where $E$ is the determinant-one
diagonal group of order $3^4$ and $w=(123)$. An abelian subgroup
not contained in $E$ has order at most $3|C_E(w)|=27$, so $E$ is
characteristic. Its five distinct weights force the normalizer
to be monomial. All permutation matrices have determinant one
in characteristic two. Thus the normalizer is
$E\rtimes N_{S_5}(\langle w\rangle)$ and $d(\PSU_5(2))=4$.
This proves the table and gives $d(\mathrm{Fi}_{24}')=8$ and
$d(\mathbb M)=64$.

For reproducibility, the $26$ socles have $373$ maximal classes
in all. For each of the $52$ pairs $(S,p)$ with $p$ odd and
$p^2\mid |S|$, retain each class of order $h$ satisfying
$1<h_p<|S|_p$. This gives $571$ entries, counting classes of
the same order separately. Put $J=(|S|/h)_{p'}$ and
$D=|N_S(U)|_{p'}$. Exactly $561$ entries have $D/J\le f(p)$.
Of the other ten, five have $D/(D,J)\le c_p$. They are
$(M_{11},\PSL_2(11))$, $(M_{12},M_{11})$ (two classes),
$(M_{24},M_{23})$ at three and $(\mathrm{HS},M_{22})$ at five,
with $(D,J)=(16,4),(4,4),(8,8),(16,4)$, respectively.
The remaining five entries are those of the first table, in
classes $4,1,2,1,1$, respectively. The supplementary scripts
\texttt{sporadic\_check.py} and \texttt{audit\_checks.py}
reproduce the tests and the five ratios.

There is also a short check of the upper bound independent of
the five subgroup normalizer orders. Put $w=|N_H(Q)|_{p'}$.
Since $G=S$ and $H=M$, a strict counterexample would require
\[
 D<Jw<D(c_p+p)/c_p,\qquad Jw\equiv D\pmod p.
\]
Indeed the ratio is $D/(Jw)$ and both Sylow numbers are one
modulo $p$. In the five rows above the open interval allows,
respectively, $w=1,1,1$, no integer, and $w=3$.
The congruence eliminates the third and fifth rows.
In the first two rows $H$ has a subgroup $B$ of index prime
to three with a normal subgroup of index two. Take $B=S_5$
or $B=3.\PSL_3(4).2_3$ of index $2080$ in $G_2(4)$
\cite[record \texttt{G2(4)}, class 5]{CTbl}. After conjugation
$Q\le B$, so $Q$ is Sylow in the normal subgroup as well.
The Frattini argument gives $2\mid |N_B(Q)|$, contradicting
$w=1$. The script \texttt{divisor\_check.py} applies the same
interval and congruence directly to all $571$ entries.

We now verify the exact ratios. In $S_5$ the normalizer is $S_3\times S_2$. The normalizer
orders in $G_2(4),\mathrm{HS},\PSU_6(2)$ are $432,288,120$,
respectively \cite{CTbl}. In the fourth row of the first table the Frattini
argument doubles $120$ since the simple subgroup has index two.
For $\mathrm{McL}$ and $\PSU_4(3)$ the Sylow normalizers
have orders $3000$ in $S$ and $20$ in $H$
\cite{CTMcL,CTU43,Ostermann}, whence
\[
 \frac{\nu_5(H)}{\nu_5(S)}=
 \frac{3265920/20}{898128000/3000}=\frac{6}{11}.\qedhere
\]
\end{proof}

\section{Common estimates for classical groups}\label{app:tools}
We retain $G=X$, $H=L$ and $K=H\cap S$. When giving a bound
for a subgroup $Y$ containing $H$, we use
$\nu_p(H)\le\nu_p(Y)$ by Lemma~\ref{lem:incidence}. We call
$M<S$ large if $|M|^3\ge|S|$, following \cite{AB}.
We need the classification in \cite{AB} only for maximal subgroups
of the simple group $S$. Indeed, for any $K<S$ we can apply
\eqref{eq:transfer} to a maximal overgroup in $S$, even when
$K$ itself is not maximal there.
For $\eta\in\{+1,\allowbreak -1\}$ write
$\mathcal L_n^{+1}(q)=\GL_n(q)$, $\mathcal L_n^{-1}(q)=\GU_n(q)$,
$S_n^{+1}(q)=\PSL_n(q)$, and $S_n^{-1}(q)=\PSU_n(q)$.
Here $\GU_n(q)$ is the full unitary isometry group over
$\mathbb F_{q^2}$. Then
\begin{equation}\label{eq:linear-order}
 |\mathcal L_n^\eta(q)|=
 q^{n(n-1)/2}\prod_{i=1}^n(q^i-\eta^i).
\end{equation}
\subsection{Irreducible maximal subgroups}

\begin{lemma}\label{lem:linear-orders}
Let $M$ be an irreducible maximal subgroup of the simple group $S$.
We use the following bounds.
\[
\begin{array}{c|c|c}
 S&\text{range}&|M|\text{ is less than}\\ \hline
 \PSL_n(q)&n\ge5&4nq^{n(n+1)/2}\\
 \PSL_4(q)&q\ge4&2q^{10}\\
 \PSU_n(q)&n\ge6,\ (n,q)\ne(6,2)&2q^{n(n+1)/2}.
\end{array}
\]
\end{lemma}
\begin{proof}
If $|M|^3\le|S|$, the estimate $|M|<q^{(n^2-1)/3}$ gives the desired bounds.
We therefore use the large-subgroup lists
\cite[Propositions 4.7, 4.17, 4.28 and Table 6]{AB} and orders
\cite{KL}, which give
\begin{center}\small
\begin{tabular}{@{}lll@{}}\toprule
Type&Linear&Unitary\\\midrule
Two equal blocks&$2q^{n^2/2}$&$(9/2)q^{n^2/2}$\\
Three equal blocks&$6q^{n^2/3}$&$(81/4)q^{n^2/3}$\\
Extension field&$3q^{n^2/2}/(q-1)$&$(28/9)q^{n^2/3}$ for $q=3$\\
Subfield&$q^{(n^2-1)/2}$&$(9/2)q^{n^2/3}$\\
Symplectic form&$2q^{n(n+1)/2}$&$2q^{n(n+1)/2}$\\
Orthogonal form&$2q^{n(n+1)/2}$&$16q^{n(n-1)/2}$\\
Unitary form or isotropic pair&$2q^{(n^2-1)/2}$&$2q^{n^2/2}$\\\bottomrule
\end{tabular}
\end{center}
The subspace family is reducible. In the two block rows
use
$(q-1)^{t-1}|\SL_{n/t}(q)|^tt!/(n,q-1)$ or
$t!|\GU_{n/t}(q)|^t$.
Linear extensions have degree $b=2,3$ and order
$b|\GL_{n/b}(q^b)|/((q-1)(n,q-1))$.
A large unitary extension-field group requires $q=b=3$
and $n$ odd, and has order at most $3|\GU_{n/3}(27)|$.
For subfields the projective image lies in $\PGL_n(q_0)$,
$q=q_0^2,q_0^3$, or $\operatorname{PGU}_n(q_0)$, $q=q_0^3$,
respectively. The displayed bounds also allow an extra factor
of three in the unitary case.
For form stabilizers, factoring out scalars leaves at most
the projective similitude group. In symplectic and orthogonal
type the quotient by the projective isometry group has order
at most two, since scalar multipliers contain all squares.
In the unitary ambient group the defining bilinear forms are
over $\mathbb F_q$ and the projective images are contained in
the corresponding projective similitudes over $\mathbb F_q$
\cite[Sections 4.5 and 4.8]{KL}.
Each row implies the asserted full-order bound.

The other large irreducible geometric types in these dimensions
are unitary monomial groups ($q=2$, $7\le n\le11$, or
$(n,q)=(6,3)$) and
$2^4.A_6<\PSL_4(5)$. The monomial order satisfies
$(q+1)^nn!<2q^{n(n+1)/2}$ at $n=6$ and thereafter, since
$(q+1)(n+1)/q^{n+1}<1$. The large almost simple entries in
these ranges are $M_{11}<\PSL_5(3)$ and $\PSU_4(2)<\PSL_4(7)$.
Here we used \cite[Table 6]{AB} with $(n,q)=(6,2)$ excluded
in the unitary row. The orders
of $2^4.A_6$, $M_{11}$ and $\PSU_4(2)$ are respectively
$5760,7920,25920$, all within the claimed bounds.

In dimension four the two-block and extension-field orders
are below $2q^8$, the subfield and unitary orders are below
$2q^{15/2}$, and the orthogonal orders are below $2q^6$.
The symplectic normalizer has order
$(2,q-1)|\Sp_4(q)|/(4,q-1)<2q^{10}$.
\end{proof}

\subsection{Sylow subgroups in cross characteristic}
Suppose $p\nmid q$ and set $e=\ord_p(\eta q),\quad n=be+c,\quad0\le c<e$. The $p$-part in \eqref{eq:linear-order} comes from the factors whose
indices are multiples of $e$. The outer actions will be treated separately.
\begin{lemma}\label{lem:block-centralizer}
Let $[B,C]=1$ for $B,C\le J$, and $W\le S_k$. In $J\wr S_k$
a diagonal copy of $C$ on a $W$-orbit centralizes $B^k\rtimes W$.
If $\sigma$ acts componentwise and fixes $W$, the corresponding
copy of $C_C(\sigma)$ also centralizes $\sigma$.
\end{lemma}
\begin{proof}
The entries commute with $B$ and are constant on each $W$-orbit.
In the second assertion they are also fixed by $\sigma$.
\end{proof}

\begin{lemma}\label{lem:wreath-normalizer}
Let $p$ be odd, $r$ a positive power of $p$, $W\in\Syl_p(S_k)$,
$B=C_r^k$ and $P=B\rtimes W$, with the natural action on the
coordinates. Then $B$ is the unique abelian subgroup of $P$ of
largest order. Suppose $C_r\trianglelefteq J$ is Sylow in $J$.
For $k=\sum b_ip^i$ put $h=\sum b_i$ and
$\Gamma_p(k)=\prod_i(p-1)^{ib_i}b_i!$. Then
\[
 |N_{J\wr S_k}(P)|=r^k[J:C_r]^h(k!)_p\Gamma_p(k).
\]
If $\sigma$ induces the same automorphism of $J$ in every
coordinate and fixes the permutation factor pointwise, then
\[
 |C_{N_{J\wr S_k}(P)/P}(\sigma)|
   =|C_{J/C_r}(\sigma)|^h\Gamma_p(k).
\]
\end{lemma}
\begin{proof}
Let $D\le P$ be abelian and let its image $Y$ in $W$ have $c$
orbits. Then $D\cap B\le C_B(Y)$ has order at most $r^c$.
Applying Legendre's formula to the symmetric groups on the
orbits gives $|Y|\le p^{(k-c)/(p-1)}$. If $Y\ne1$, then $c<k$
and $|D|\le r^cp^{(k-c)/(p-1)}<r^k$.

If $Y=1$ then $D\le B$, which proves uniqueness.
The $W$-orbits have sizes $p^i$ with multiplicities $b_i$.
A base tuple normalizes $P$ precisely when its entries modulo
$C_r$ are constant on each orbit. Every element of $N_{S_k}(W)$
normalizes $P$ by permuting the factors. Consequently
\[
 N_{J\wr S_k}(P)/P\cong
 (J/C_r)^h\rtimes (N_{S_k}(W)/W)
\]
via the natural permutation section. The second factor has
order $\Gamma_p(k)$ by \cite[Section 2.2]{Branch}.
The section is fixed pointwise by $\sigma$, giving both formulas.
\end{proof}

\begin{lemma}\label{lem:uniform-block-normalizer}
Let $p\nmid q$ be odd and let $I=\mathcal I(V)$ be a full
classical group as below. Put $r=t_p$. Use $b$ isometric
active blocks and an inactive summand $V_0$, allowing $b=0$
and assigning order one to a group on the zero space.
Here $O$ denotes the full isometry group and $\eta=1,-1$
in the linear and unitary rows, respectively.
\begin{center}\small
\begin{tabular}{@{}lllll@{}}\toprule
$I$ & Block dimension & $t$ & $w$ & $\mathcal I(V_0)$\\\midrule
$\GL_n(q)$ & $e=\ord_p(q)$ & $q^e-1$ & $e$ & $\GL_c(q)$\\
$\GU_n(q)$ & $e=\ord_p(-q)$ & $q^e-(-1)^e$ & $e$ & $\GU_c(q)$\\
$\Sp_{2m}(q)$ & $2\ell$ & $q^\ell-\delta$ & $2\ell$ & $\Sp_{2s}(q)$\\
$O_{2m+1}(q)$, $q$ odd & $2\ell$ & $q^\ell-\delta$ & $2\ell$ & $O_{2s+1}(q)$\\
$O_{2m}^{\epsilon}(q)$ & $2\ell$ & $q^\ell-\delta$ & $2\ell$ & $O_{2s}^{\epsilon\delta^b}(q)$\\\bottomrule
\end{tabular}
\end{center}
In the first two rows take $n=be+c$, $0\le c<e$. In the
others put $e_0=\ord_p(q)$ and take $(\ell,\delta)=(e_0,1)$
for odd $e_0$ and $(e_0/2,-1)$ for even $e_0$.
Write $m=b\ell+s$ with $0\le s<\ell$, except that in even
orthogonal dimension, if $\ell\mid m$ and
$\epsilon\ne\delta^{m/\ell}$, take $b=m/\ell-1$ and $s=\ell$.
In all cases $\mathcal I(V_0)$ has $p'$-order.

For $b=\sum b_ip^i$ and $h=\sum b_i$ there is a Sylow
subgroup $P=C_r^b\rtimes W$ of $I$, with $W\in\Syl_p(S_b)$,
satisfying
\begin{equation}\label{eq:uniform-block-normalizer}
 |N_I(P)|=|\mathcal I(V_0)|\,r^b(wt_{p'})^h(b!)_p\Gamma_p(b).
\end{equation}
For the following two assertions assume $e>1$ in the first two
rows. Let $F$ be $\SL$, $\SU$, $\Sp$ or $\Omega$, respectively,
$Z=Z(F)$, and $S=F/Z$ simple. Then $P\le F$ and its image
$\bar P$ satisfies
\[
 |N_S(\bar P)|=\frac{|N_I(P)|}{[I:F]|Z|}.
\]
Suppose $q=q_0^a$ for a power $a$ of $p$, possibly one.
Let $A=\langle\sigma\rangle$ be the standard field group of
order $a$, and put $t_0=t(q_0)$. The construction can be chosen
$A$-stable, with
\begin{equation}\label{eq:uniform-field-normalizer}
 |N_S(\bar P A)|\le
 r^b(b!)_p\bigl(w(t_0)_{p'}\bigr)^h\Gamma_p(b)
 |\mathcal I(V_0)(q_0)|.
\end{equation}
\end{lemma}
\begin{proof}
Applying the lifting-the-exponent lemma to the order formulas, we obtain
$|I|_p=r^b(b!)_p$. In the first two rows the $je$-th factor
contributes $rj_p$. In the remaining rows the same holds for
$q^{2j\ell}-1$. In even orthogonal dimension the product ends
at $m-1$, and $q^m-\epsilon$ contributes $r(m/\ell)_p$ precisely
when $\ell\mid m$ and $\epsilon=\delta^{m/\ell}$. If $\ell\mid m$ and the signs disagree, the last factor is prime to $p$,
and the unused $2\ell$-space has sign
$\epsilon\delta^b=-\delta$. Its orthogonal group has
$p'$-order, since the last factor is now $q^\ell+\delta$.

We describe the single-block construction explicitly
\cite{Weir,KL,V20}. Let $T$ be the cyclic torus of order $t$
on a block and $J$ the full block normalizer of its Sylow
subgroup $C_r$. We give the torus action and representatives
inducing all $w$ multipliers on $C_r$. Each trace below is
from the indicated extension to the natural scalar field.

\emph{Linear and unitary blocks.}
For $\GL$, we use multiplication on $E=\mathbb F_{q^e}$ and the
$q$-power map. For $\GU$ the scalar field is $L=\mathbb F_{q^2}$.
If $e$ is odd, put $E=\mathbb F_{q^{2e}}$ and use the Hermitian
form $\operatorname{Tr}_{E/L}(xy^{q^e})$. Multiplication by
$z$ with $z^{q^e+1}=1$ gives $T$, and $x\mapsto x^{q^2}$
induces a multiplier of order $e$.
If $e$ is even, we take $E=\mathbb F_{q^e}$ and equip $E\oplus E$
over $L$ with the following form
\[
 \big\langle(x,y),(x',y')\big\rangle
  =\operatorname{Tr}_{E/L}\bigl(x(y')^{q^{e-1}}+y(x')^q\bigr).
\]
This is a nondegenerate Hermitian pairing of two totally
isotropic spaces. For $z\in E^\times$ the maps
\[
 m_z(x,y)=(zx,z^{-q}y),\qquad u(x,y)=(y,x^{q^2})
\]
are isometries. Indeed, $z^{q^e}=z$, and in the calculation
for $u$ the second trace term is
$\operatorname{Tr}_{E/L}(x^{q^2}(y')^q)
=\operatorname{Tr}_{E/L}(x(y')^{q^{e-1}})$.
The $m_z$ form $T$ and $u m_z u^{-1}=m_{z^{-q}}$.

\emph{Symplectic and orthogonal blocks.}
For $\delta=1$ put $E=\mathbb F_{q^\ell}$. On $E\oplus E$
use $\operatorname{Tr}_{E/\mathbb F_q}(xy)$ as quadratic form
or $\operatorname{Tr}_{E/\mathbb F_q}(xy'-x'y)$ as alternating
form. The maps $(x,y)\mapsto(zx,z^{-1}y)$ give $T$.
The simultaneous $q$-power map and the interchange
$(x,y)\mapsto(y,x)$, or $(y,-x)$ in symplectic type,
induce the multipliers $q$ and $-1$.

For $\delta=-1$ put $E=\mathbb F_{q^{2\ell}}$,
$K_1=\mathbb F_{q^\ell}$ and $\bar x=x^{q^\ell}$.
We use multiplication by $z$ with $z\bar z=1$.
The quadratic form $\operatorname{Tr}_{K_1/\mathbb F_q}(x\bar x)$
is nonsingular of minus type. Its polar form is nondegenerate
by the trace pairing, and its number of zeros, including zero, is
$1+(q^{\ell-1}-1)(q^\ell+1)$. The $q$-power map preserves it.
In symplectic type take the nondegenerate alternating form
$\operatorname{Tr}_{E/\mathbb F_q}(c_1x\bar y)$, where
$c_1\ne0$ and $\bar c_1=-c_1$. The isometry inducing the
multiplier $q$ is $x\mapsto d_1x^q$, with
$d_1\bar d_1=c_1^{q-1}$. This is possible by norm surjectivity,
since $c_1^{q-1}\in K_1^\times$. Indeed, the new value of
the form is the trace of $c_1d_1\bar d_1(x\bar y)^q
=(c_1x\bar y)^q$, which equals the old value.

\emph{Normalizer order.}
For a generator of $C_r$, the weights have exponents
$(\eta q)^j$, $0\le j<e$, in the first two rows and
$\pm q^j$, $0\le j<\ell$, in the others. They are distinct
even modulo $p$, and the displayed multipliers permute them
transitively modulo $r$, since $r\mid t$. On a single field
summand the commuting linear maps are field multiplications
by irreducibility. In each paired model the two summands
are inequivalent, as their weights are disjoint. The trace
pairings then impose exactly the relations on the multipliers
defining $T$. Thus $C_{\mathcal I(\mathrm{block})}(C_r)=T$.
A normalizing element induces a multiplier determined by
the image of one faithful weight, so $|J/T|=w$.
In particular $p\nmid w$, since $e,e_0$ divide $p-1$.

Permuting the blocks by $W$ now gives $P$ of full Sylow order.
By Lemma~\ref{lem:wreath-normalizer} its base $C_r^b$ is
characteristic. Over the algebraic closure each nontrivial weight of the base
is faithful on one coordinate and trivial on all the others.
The weights with a given kernel therefore recover a single block. Hence
a normalizing element permutes these blocks and preserves the
fixed space $V_0$. It follows that
$N_I(P)=\mathcal I(V_0)\times N_{J\wr S_b}(P)$, proving
\eqref{eq:uniform-block-normalizer}. For $b=0$ this is just $I$.

In passing to $S$, both $[I:F]$ and $|Z|$ are prime to $p$.
Their product is $(q-\eta)(n,q-\eta)$ in the first two rows
and $(2,q-1)$ in symplectic type. In orthogonal type $[I:F]$
is four in odd characteristic (determinant and spinor norm)
and two in even characteristic (Dickson invariant). The
Frattini argument gives $[N_I(P):N_F(P)]=[I:F]$.
Since $P$ is the unique Sylow $p$-subgroup of $PZ$, we have
$N_S(\bar P)=N_F(P)/Z$.

\emph{Field action.}
Since $q\equiv q_0\pmod p$, the block parameters are unchanged.
In each model write $E=\mathbb F_{q^d}$, so $p\nmid d$ and
$d$ is even for $\GU$. The $q_0^d$-power map on $E$ has order
$a$ and fixes $E_0=\mathbb F_{q_0^d}$. It restricts to a generator
of the standard field group on the scalar field, since
$(a,d)=1$ and in the unitary case $(a,d/2)=1$.
We take this generator for $\sigma$ on each copy of $E$ and
use its restriction on the inactive space in a basis over
the fixed field. Indeed a basis of $E_0$ over the fixed
scalar field remains a basis of $E$ over the scalar field.
The same assertion holds for trace maps, by scalar extension.
In the even unitary model the restrictions of $q$- and
$q^{e-1}$-power maps to $E_0$ need not have the exponents in
the model over $q_0$. Their matrices in these bases nevertheless
have entries in the fixed field, since both commute with $\sigma$. In the nonsplit
symplectic case $\bar x$ restricts on $E_0$ to $x^{q_0^\ell}$
because $a$ is odd, so $c_1,d_1$ may be chosen in $E_0$ by
the same norm argument. The inactive form may be chosen over
the fixed field as odd-degree extensions preserve orthogonal
type.

Thus $\sigma$ fixes the block permutations and the indicated
representatives of $J/T$. The torus is stable with
$|C_T(\sigma)|=t_0$. In the multiplication models the fixed
parameters are exactly $z\in E_0^\times$, with the additional
condition $z\bar z=1$ in the norm-one models. In the latter
the involution on $E$ restricts to the involution on $E_0$,
since $a$ is odd. Since $T/C_r$ identifies equivariantly
with $T_{p'}$, we have $|C_{J/C_r}(\sigma)|\le w(t_0)_{p'}$.
Finally $N_F(P)/P$ embeds equivariantly in $N_I(P)/P$, and
its quotient by $PZ/P$ is $N_S(\bar P)/\bar P$.
A fixed coset in this quotient has a fixed representative,
since $A$ acts on the coset and its size is prime to $p$. Apply Lemma~\ref{lem:fixed-normalizer} to get
\[
 |N_S(\bar P A)|=|P|\,|C_{N_S(\bar P)/\bar P}(A)|
 \le |P|\,|C_{N_I(P)/P}(A)|.
\]
Lemma~\ref{lem:wreath-normalizer} gives \eqref{eq:uniform-field-normalizer}.
\end{proof}

\begin{lemma}\label{lem:uniform-block-mixing}
We use the field construction of Lemma~\ref{lem:uniform-block-normalizer},
allowing $A=1$, and assume $w>1$. Let $X=S\rtimes A$ and
$b=a_1+\cdots+a_j$ with all $a_i>0$. For
$W_0\in\Syl_p(S_{a_1}\times\cdots\times S_{a_j})$ put
$P_0=C_r^b\rtimes W_0$. Then $Q=\bar P_0\rtimes A$ is Sylow
in $X$ or is contained in at least two Sylow $p$-subgroups of $X$.
\end{lemma}
\begin{proof}
We choose $W\in\Syl_p(S_b)$ containing $W_0$ and put
$P=C_r^b\rtimes W$. Suppose $W_0<W$. Then some $\pi\in W$
moves a point out of its part, since $W_0$ is Sylow in the
product of the symmetric groups on the parts. On every block
of that part apply the same representative of a nonidentity
element of $J/T$ fixed by $\sigma$, and act identically elsewhere.
The resulting $z\in I$ normalizes $P_0$ and commutes with $A$.
Since $F$ and $Z$ are normal in $I$, conjugation by $z$ induces
an automorphism of $X$ fixing $A$ pointwise.

The image of $P$ in $(J/T)\wr S_b$ consists of pure
permutations, whereas $\pi^z$ has a nonidentity base component.
Thus $P^z\ne P$. Their images in $S$ are still distinct, since
$PZ$ has a unique Sylow $p$-subgroup. Consequently
$Q\le\bar P A\cap(\bar P A)^z$ gives the required two extensions.
\end{proof}

\subsection{Stabilizers of subspaces}
For the symplectic and orthogonal groups in this subsection
we take $X=S$ and $p\ge5$. Section~\ref{app:formed} treats their
nontrivial outer images directly.

We first record a fact about an orthogonal space $V$ of even
dimension $2m$ in characteristic two, with quadratic form $f$.
The stabilizer of a nonsingular line $\langle v\rangle$ fixes $v$
and acts on $v^\perp/\langle v\rangle$ through $\Sp_{2m-2}(q)$.
Its kernel has order at most two. Indeed, a kernel element sends
$w\in v^\perp$ to $w+cv$, and preservation of $f$ forces $c=0$.
On a vector $z$ with polar pairing $(z,v)=1$ its action is
$z\mapsto z+dv$, where $d+d^2f(v)=0$. The kernel is therefore
central. In particular, both the $p$-part of the order and the
Sylow number of the stabilizer are bounded by those of
$\Sp_{2m-2}(q)$, by central projection and Lemma~\ref{lem:incidence}.
These bounds hold also in the socle.

\begin{lemma}\label{lem:uniform-missing-plane}
Let $S=P\Omega_{2m}^{\delta^m}(q)$, $m\ge4$, with $\delta=\pm1$
and $p\ge5$ dividing $q-\delta$. Let $Y\le S$ stabilize a decomposition
into two nondegenerate mutually orthogonal odd-dimensional summands
for odd $q$, or a nonsingular line for even $q$. Then
$\rho_p(Y,S)\le1/(p+1)$.
\end{lemma}
\begin{proof}
We may compute the ambient Sylow number in the full orthogonal
group, since the index of $\Omega$ and the order of its centre
are powers of two. Write $r=(q-\delta)_p$, $x=2(q-\delta)_{p'}$,
and, for $j=\sum_i b_ip^i$, set
\[
 h(j)=\sum_i b_i,\qquad
 B_j=r^j(j!)_p x^{h(j)}\Gamma_p(j),\qquad B_0=1.
\]
By Lemma~\ref{lem:uniform-block-normalizer}, $B_j$ is the Sylow
normalizer order in $O_{2j}^{\delta^j}(q)$ and $\Sp_{2j}(q)$.
In $O_{2j+1}(q)$ for odd $q$ it is $2B_j$. For $j>0$ put
$v=v_p(j)$. When passing from $j-1$ to $j$, the $v$ trailing
digits $p-1$ disappear and the digit in position $v$ increases
to $b_v$. Consequently
\[
 \frac{B_j}{B_{j-1}}=
 r p^v b_v x^{1-v(p-1)}
 \frac{(p-1)^{v-(p-1)v(v-1)/2}}{((p-1)!)^v}
 \le rx p^v b_v\le 2(q+1)j.
\]

For odd $q$, let the dimensions be $2a+1,2b+1$, with $a\le b$
and $a+b=m-1$. The stabilizer in the full group is the product
of the two orthogonal groups, possibly enlarged by an element
interchanging the factors. This product has index at most two,
so the Sylow number is the product of the two Sylow numbers.
The inverse image of $Y$ in $\Omega$ lies in this stabilizer.
By the order formulas \cite{KL},
\[
 \frac{|O_{2a+1}(q)|\,|O_{2b+1}(q)|}{|O_{2m}^{\delta^m}(q)|}
 <4q^{-(2a+1)(2b+1)} .
\]
Indeed $q\ge4$ and the ambient order divided by $q^{2m^2-m}$
is at least $2(1-q^{-m})(1-1/(q^2-1))>1$, while the corresponding
odd-dimensional factors are at most two. Hence
\[
 \rho_p(Y,S)\le
 \frac{B_m}{B_aB_b}q^{-(2a+1)(2b+1)}
 \le\left(\frac{2(q+1)m}{q^{m+1}}\right)^{a+1}.
\]
Here $m-b=a+1$, and $(2a+1)(2b+1)\ge(m+1)(a+1)$ by concavity
in $a$ and the endpoints $0,(m-1)/2$.
For even $q$ the preceding line-stabilizer argument gives
\[
 \rho_p(Y,S)\le
 \frac{B_m}{2B_{m-1}q^{m-1}(q^m-\delta^m)}
 \le\frac{2(q+1)m}{q^{m+1}} .
\]
Multiplying the last bound by $p+1\le q+2$ gives at most
$2(q+2)(q+1)m/q^{m+1}\le15/64$ by monotonicity from $q=m=4$.
\end{proof}

\begin{theorem}\label{thm:uniform-subspace}
Let $p$ be an odd prime dividing $|S|$ with $p\nmid q$.
Let $X=S\rtimes A$, where $S$ is simple and $A$ is a standard
field $p$-group, $q=q_0^{|A|}$. Assume one of the following
rows, with $A=1$ in the last three.
\begin{center}
\begin{tabular}{@{}ll@{}}\toprule
Socle & Parameters\\\midrule
$\PSL_n(q)$ & $n\ge5$, $e=\ord_p(q)>1$\\
$\PSU_n(q)$ & $n\ge4$, $e=\ord_p(-q)>1$\\
$\PSp_{2m}(q)$ & $m\ge3$, $p\ge5$\\
$\Omega_{2m+1}(q)$, $q$ odd & $m\ge3$, $p\ge5$\\
$P\Omega_{2m}^{\epsilon}(q)$ & $m\ge4$, $p\ge5$\\\bottomrule
\end{tabular}
\end{center}
Let $Y<X$ be the stabilizer of a nonzero proper subspace $U$
of the natural module. In the linear row exclude the case
$(e,q_0,p)=(2,2,3)$ with $\dim U$ and $n-\dim U$ both odd.
Then for every $J\le Y$,
\begin{equation}\label{eq:uniform-subspace-bound}
             \rho_p(J,X)\le\rho_p(Y,X)\le\frac1{p+1}.
\end{equation}
\end{theorem}
\begin{proof}
By Lemma~\ref{lem:incidence}, it suffices to prove the second inequality.
We may therefore replace $Y$ by a larger proper stabilizer. If $U$ is
degenerate, its nonzero radical for the underlying bilinear or
Hermitian form is invariant. In orthogonal type in characteristic
two the quadratic form on the polar radical is the square of a
linear functional. Its kernel, if nonzero, is totally singular.
Otherwise the radical is a nonsingular line. This reduces the
proof to linear, nondegenerate and totally isotropic stabilizers
(totally singular in orthogonal type), and the indicated line
stabilizers.

Put $Q\in\Syl_p(Y)$. If $Q\in\Syl_p(X)$, apply
Theorem~\ref{thm:full}. Indeed $S$ is generated by its
$p$-elements, $A$ is a $p$-group, and a nonabelian simple quotient
of $X$ would have to be isomorphic to $S$. The ranks in the table
exclude the exceptional simple quotients of that theorem
\cite{Wilson}. In all other cases it suffices to prove $t_X(Q)>1$
by Lemma~\ref{lem:incidence}. In particular it suffices to exhibit
a subgroup of $C_S(Q)$ with nonnormal Sylow $p$-subgroups.

\emph{Choice of blocks.}
We adopt the notation of Lemma~\ref{lem:uniform-block-normalizer}.
We work with matrix representatives. The indices of the special
or derived groups in the full groups and the orders of the
central kernels are prime to $p$ in the indicated rows, since
$e>1$ in the first two. Thus a Sylow subgroup of a matrix
stabilizer in the full group lies in the special or derived group
and maps injectively onto a Sylow subgroup of the corresponding
socle stabilizer.

For the linear and unitary groups, $S$ is transitive on subspaces
of the prescribed type. In the unitary case one may adjust the
determinant in a nondegenerate summand or by
$x\mapsto x^{1-q}$ on a hyperbolic pair. We choose a standard
subspace defined over the fixed field, so $A$ stabilizes it.
Write $d=|A|$. Since $q\equiv q_0\pmod p$, the integer $e$ is
unchanged over $q_0$ and $(d,e)=1$. The standard torus blocks
can therefore be chosen by scalar extension from $q_0$ as in
Lemma~\ref{lem:uniform-block-normalizer}. Their full $p$-parts
over $q$ are $A$-stable. In the unitary case the fixed coefficient
field is $\mathbb F_{q_0^2}$ and $x\mapsto x^q$ restricts to
$x\mapsto x^{q_0}$ on it. In the last three rows $A=1$ and
we may change coordinates by any full isometry. This includes
both families of maximal singular spaces in plus type.

For a linear stabilizer take the two general linear factors
on $U$ and a complement. For a nondegenerate stabilizer take
the two isometry groups on $U$ and $U^\perp$. For a totally
isotropic stabilizer use a Witt decomposition
$(U\oplus U^*)\perp V_1$, where $U^*$ denotes a paired totally
isotropic space. The factors are the general linear group on
$U$, acting dually on $U^*$ (with Hermitian duality for the
unitary group), and the isometry group on $V_1$. For these stabilizers, leaving nonsingular lines in even
characteristic to the end, the unipotent radical has $p'$-order \cite[Section 4.1]{KL}.
Thus, after conjugation, we may take $Q$ to be the image of
the product of the standard Sylow subgroups of these factors,
extended by $A$. We call $Q\cap S$ the linear part of $Q$.

\emph{Blocks occurring in pairs.}
We first consider the stabilizer of a totally isotropic subspace in the unitary case
with $e$ odd, or in types $B,C,D$ with $\delta=-1$.
Suppose the general linear factor on $U$ has an active block.
The block and its dual admit the following simultaneous model,
where $k$ is the coefficient field and the bar denotes the
involution of $E$ with fixed field of order $t$.
\[
\begin{array}{c|ccc}
 &k&E&t\\\hline
 \text{unitary},\ e\text{ odd}&\mathbb F_{q^2}&\mathbb F_{q^{2e}}&q^e\\
 B,C,D,\ \delta=-1&\mathbb F_q&\mathbb F_{q^{2\ell}}&q^\ell
\end{array}
\]
Indeed $\ord_p(q^2)=e$ in the first row and $\ord_p(q)=2\ell$
in the second. The $p$-part of $E^\times$ has order $(t+1)_p$,
so $\bar\lambda=\lambda^{-1}$ for each element $\lambda$ of this
subgroup. Take the Hermitian plane $E^2$ with
$h((x,y),(x',y'))=x\bar y'+y\bar x'$. The two coordinate
spaces are paired, and multiplication by $\lambda$ on both
coordinates realizes the block and its dual. In unitary type
take $\operatorname{Tr}_{E/k}h$, since the bar restricts to
$x\mapsto x^q$ on $k$. In symplectic type take
$\operatorname{Tr}_{E/k}(c h)$ with $c\ne0$, $\bar c=-c$.
In orthogonal type take the quadratic form
$v\mapsto\operatorname{Tr}_{\mathbb F_t/k}h(v,v)$.
Its polar form is $\operatorname{Tr}_{E/k}h$, also in
characteristic two. These pairings are nondegenerate by the
trace pairing and give the required hyperbolic spaces.

In the unitary row set $k_0=\mathbb F_{q_0^2}$ and
$E_0=\mathbb F_{q_0^{2e}}$. Since $(e,d)=1$,
$E\simeq k\otimes_{k_0}E_0$ and we may let $A$ act on $k$ and fix
$E_0$ pointwise. The involution on $E$ restricts to the
$q_0^e$-power map on $E_0$ since $d$ is odd. In bases from
$E_0$ the trace form is obtained by scalar extension from
$k_0$, so this is precisely the standard field action.
Consequently the commuting group contains $\SU_2(q_0^e)$
in the unitary row and $\SU_2(q^\ell)$ in the other row.
We use the same matrix on every such pair and the identity
elsewhere. It centralizes the block permutations as well as
the torus and $A$. In both cases the field parameter $z$ satisfies
$p\mid z+1$ and $z\ge4$ (in the first row $e\ge3$).
Thus $\SU_2(z)\cong\SL_2(z)$ is perfect and its simple central
quotient has order divisible by $p$. By perfectness it maps trivially to the abelian quotient of
the full isometry group by the special or derived group.
Its image in $S$ thus has central kernel of $p'$-order and
gives the required subgroup of $C_S(Q)$.

\emph{Counting the remaining blocks.}
Temporarily leave aside the nonsingular line in characteristic
two. Each remaining active block in the factors determines
one ambient block. For the general linear factor of an
isotropic stabilizer there are two cases. In unitary type
with $e$ even, a block on $U$ has dimension $e/2$ over
$\mathbb F_{q^2}$ and pairs with its Hermitian dual to give
the standard $e$-space with torus of order $q^e-1$.
This construction uses the degree-$e/2$ extension of
$\mathbb F_{q^2}$ and its Hermitian dual. Both arise by
extension of scalars from $\mathbb F_{q_0^2}$ since $(e/2,d)=1$.
For $\delta=1$ the block on $U$ has dimension $\ell$ and
pairs with its dual to give the hyperbolic $2\ell$-space
with torus of order $q^\ell-1$. In the cases treated in the
preceding paragraph with no general linear active block,
the whole paired space is fixed pointwise by the linear
part of $Q$.

Let $u_i$ count the resulting blocks in each factor and put
$u=\sum_i u_i$. The unused space $F$ is fixed pointwise by
the linear part of $Q$. It is nondegenerate in the isometry
cases and is defined over the fixed coefficient field when
$A\ne1$. In the first two rows $\dim F=n-ue$. In types
$B,C,D$ the remaining rank is $s_*=m-u\ell$, so $\dim F=2s_*+1$
in type $B$ and $2s_*$ in types $C,D$. In type $D$ the sign is
$\epsilon\delta^u$, with the zero space assigned plus sign.
In particular $u\le b$, since filling the entire space in
type $D$ would require $\epsilon=\delta^u$.

If $u=b$, we have the full torus $p$-part, and the permutation
part is Sylow in $\prod_{u_i>0} S_{u_i}$. The common block models
above permit identical coordinates over the fixed field,
including the hyperbolic blocks just described. Since $w>1$,
Lemma~\ref{lem:uniform-block-mixing} gives either full Sylow
order or two distinct Sylow extensions.

Suppose $u<b$. In the first two rows $\dim F\ge e$.
The special group on $F$ over $q_0$, acting trivially on the
other blocks, centralizes $Q$ and has order divisible by $p$.
Except for the small cases below, its central quotient is
nonabelian simple \cite{Wilson}, giving the desired subgroup. In the
linear row the only relevant nonsimple case is $\SL_2(2)$
at $p=3$. Then $e=2$ and the two remainders add to two,
so both Levi dimensions are odd, as excluded. For
$\SU_2(2),\SU_2(3),\SU_3(2)$ the order has no eligible
odd nondefining prime with $e>1$.

In the last three rows $s_*\ge\ell$. In type $D$ with $s_*=\ell$
we have $m=(u+1)\ell$ and $b=u+1$, so $\epsilon=\delta^{u+1}$
by the sign adjustment in Lemma~\ref{lem:uniform-block-normalizer}.
Thus the residual sign is $\delta$, and $q^\ell-\delta$
occurs in the order of the full group on $F$. In type $D$
with $s_*>\ell$, and in types $B,C$ with $s_*\ge\ell$, the
order contains $q^{2\ell}-1$. In either case $p$ divides it.
The special or derived subgroup on $F$ centralizes $Q$.
For symplectic groups $\ell=1$ implies $q\ge4$, so the only
case with nonsimple central quotient is $\Sp_4(2)\cong S_6$, with nonnormal
Sylow five-subgroups. In orthogonal type with $\dim F\ge3$
we use $\Omega(F)$, whose central quotient is simple except
for the split four-space and the small three-spaces
\cite{Wilson}. The three-space requires $q\ge4$. A split
four-space here also requires $\ell=1$, since $\ell=2$
would give $\delta=-1$ and negative residual sign. Thus
$q\ge4$ and the split four-space gives two factors of type
$\PSL_2(q)$ up to a central kernel. In every case the image
in $S$ has nonnormal Sylow $p$-subgroups.

The only remaining possibility is an orthogonal plane $F$,
so $\ell=1$ and its sign is $\delta$. For two nondegenerate
summands, an even-dimensional summand leaves either zero
space or a plane of sign $-\delta$. Thus both summands must
have odd dimension. For an isotropic stabilizer a residual
plane could only come from an unused hyperbolic pair or
from $V_1$. The former requires $\delta=-1$ and has plus sign.
The latter would have sign $-\delta$. Neither is possible.
We are left with two odd summands and ambient sign $\delta^m$,
covered by Lemma~\ref{lem:uniform-missing-plane}.

\emph{Nonsingular lines in even characteristic.}
For a line $\langle v\rangle$ put $u=\lfloor(m-1)/\ell\rfloor$.
The observation preceding Lemma~\ref{lem:uniform-missing-plane}
bounds $|Y|_p$ by $r^u(u!)_p$, where $r=(q^\ell-\delta)_p$.
If $u=b$, place $u$ active blocks perpendicular to a residual
space of dimension $2(m-u\ell)\ge2$ and sign $\epsilon\delta^u$
containing $v$. Such a decomposition exists by Witt's lemma,
since a nonsingular even-dimensional quadratic space over a
finite field of even order represents every nonzero scalar.
The standard Sylow construction on those blocks gives
$|Y|_p=|X|_p$. If $u<b$, then $m=b\ell$, $u=b-1$ and
$\epsilon=\delta^b$. The same construction leaves a $2\ell$-space
of sign $\delta$ containing $v$. It is fixed pointwise by a
Sylow subgroup of $Y$ since the above upper bound is attained.
For $\ell\ge2$ its $\Omega$-group gives the required centralizer
as before. For $\ell=1$ apply Lemma~\ref{lem:uniform-missing-plane}.
\end{proof}

\section{Exceptional groups of Lie type}\label{app:exceptional}

We retain the notation of Section~\ref{as} and choose a maximal
subgroup $M$ of $S$ containing $K$. By \eqref{eq:transfer},
it suffices to prove $|M|_{p'}/\nu_p(S)\le2/5$, or to bound
$\rho_p(H,G)$ directly by $2/5$, since $f(p)\ge6/13$.
We work with $S$ even when $G$ induces outer automorphisms.
\subsection{Suzuki and small Ree groups}
Let $q\ge8$ in the Suzuki case and $q\ge27$ in the Ree case.
The minimum indices are $q^2+1$ and $q^3+1$, respectively
\cite{Suzuki,KleidmanRee,BaarnhielmRee}. Suppose $p\nmid q$.
For $ {}^2B_2(8)$ the odd primes are $5,7,13$, each occurring
to the first power, and the outer group has order three.
Hence $G=S$ and the two conditions $p\mid|H|$ and $p\mid[S:H]$
are incompatible.

Otherwise $q\ge32$ or $q\ge27$, respectively. Put $x=\sqrt q$.
Away from the defining characteristic the two generic orders
factor respectively as
\[
 (q-1)(q+\sqrt{2q}+1)(q-\sqrt{2q}+1),\qquad
 (q-1)(q+1)(q+\sqrt{3q}+1)(q-\sqrt{3q}+1).
\]
In the convention of \cite[Section 8.1]{MalleHeight}, $x^2-1$
is one factor. Each factor has degree two in $x$ and occurs
once. The Sylow $\Phi(p)$-torus is therefore a maximal torus.
By \cite[Theorem 8.4]{MalleHeight}, $N_S(R)$ normalizes this
torus, as the small Ree exception is at two. The finite torus
has order at most $(x+1)^2$ and the rational Weyl quotient
has order at most $8$ or $12$. Hence \eqref{eq:transfer} and
$(1+1/x)^2<36/25$ give the respective upper bounds
\[
 \frac{8(x+1)^2}{q^2+1}<\frac{288}{25q}<\frac25,\qquad
 \frac{12(x+1)^2}{q^3+1}<\frac{432}{25q^2}<\frac25 .
\]

Now let $p=3$ in the small Ree family. The point stabilizer
and involution centralizer have $3'$-parts $q-1$ and $q^2-1$.
The normalizer of a four-group has order $6(q+1)$.
It and the normalizers of the two cyclic Hall subgroups have
order at most $6(q+\sqrt{3q}+1)<q^2-1$.
A subfield group has $3'$-part $(q_0^3+1)(q_0-1)\le q^2-1$,
since $q_0^3\le q$. These exhaust the maximal subgroups
\cite{KleidmanRee}, giving $(q^2-1)/(q^3+1)$ as an upper bound.

\subsection{Order and normalizer estimates}
We use \cite[Theorem 5 and Table 2]{AB}, the orders
\cite{Carter,MT} and the generic normalizer theorem
\cite[Theorems 5.14 and 8.4]{MalleHeight}.
Here $B$ bounds $|M|$ for all characteristics, $A$ bounds
$|M|_{r'}$ for odd defining characteristic $r$, and $N$ counts
positive roots. The last two columns are used only when $p=r$.
The exception to the $A$-bound for $G_2(5)$ is treated below.
\begin{center}\small
\begin{tabular}{@{}llll@{}}\toprule
Socle and range&$B$&$A$&$N$\\\midrule
$G_2(q)$, $q\ge5$&$q^6(q^2-1)(q-1)$&$2(q^3+1)(q^2-1)$&6\\
${}^3D_4(q)$, $q\ge3$&$q^{12}(q^6-1)(q-1)$&$q^{10}$&12\\
${}^2F_4(q)$, $q\ge8$&$q^{12}(q-1)^2(q^2+1)$&---&---\\
$F_4(q)$, $q\ge3$&$q^{24}(q-1)(q^2-1)(q^4-1)(q^6-1)$&$q^{20}$&24\\
$E_6^\pm(q)$, $q\ge3$&$q^{62}$&$q^{30}$&36\\
$E_7(q)$, $q\ge3$&$q^{106}$&$q^{46}$&63\\
$E_8(q)$, $q\ge2$&$q^{191}$&$q^{84}$&120\\\bottomrule
\end{tabular}
\end{center}
We verify the bounds in the table. If $|M|^3<|S|$, the full order
is bounded by $q$ to the powers $14/3,28/3,26/3,52/3,26,133/3,
248/3$, respectively. Otherwise apply \cite[Theorem 5, Table 2
and Lemmas 5.4--5.7]{AB}. The largest parabolic orders in the
first four rows are the indicated $B$'s. For the $E$-types
the largest Levi subsystems of proper parabolics have at most
$20,36,63$ positive roots, respectively, giving full degrees
$62,106,191$ and $r'$-degrees $26,43,71$. In the split cases
the factors $1-q^{-i}$ only decrease the estimates. In twisted
$E_6$ the two end nodes giving $D_5$ are interchanged, so the
Levi subsystem has at most $15$ positive roots. The factor
$(1+1/q)^6$ is absorbed by the five spare powers of $q$.

We list the large nonparabolic subgroups that arise in these
ranges, allowing some additional parameter values. Signs and finite extensions are
suppressed. A torus $T_i$ has dimension $i$, and the last column
gives possible subfield degrees, allowing twists.
\begin{center}\small
\begin{tabular}{@{}lll@{}}\toprule
Socle&Types over $q$&Degrees\\\midrule
$G_2$&$A_2^\pm,\ A_1^2,\ {}^2G_2$&2\\
$ {}^3D_4$&$G_2,\ A_1(q^3)A_1(q),\ T_2 A_2^\pm$&2\\
$ {}^2F_4$&$({}^2B_2)^2,\ C_2$&---\\
$F_4$&$B_4,\ C_4,\ D_4,\ {}^3D_4,\ A_1 C_3,\ {}^2F_4$&2\\
$E_6^\pm$&$T_1D_5^\pm,\ A_1 A_5^\pm,\ F_4,\ T_2 D_4,\ T_2\,{}^3D_4,\ C_4$&2, 3\\
$E_7$&$T_1 E_6^\pm,\ A_1 D_6,\ A_7^\pm,\ A_1 F_4$&2\\
$E_8$&$A_1 E_7,\ D_8,\ A_2^\pm E_6^\pm$&2\\\bottomrule
\end{tabular}
\end{center}
Some of the listed subgroups need not be
maximal for every $q$. In $G_2$ the $A_2^\pm$ normalizers have orders
$2q^3(q^3\mp1)(q^2-1)$ and give the $A$-bound.
The isolated entries are $J_1$ at $q=11$ and $G_2(2)$ at
$q=5,7$, of orders $175560,12096$, respectively. Only $G_2(2)$
at $q=5$ exceeds $A$, and its order is prime to five.
For $ {}^3D_4$ the four types including subfields have full
orders at most $8q^{14}$ and $r'$-parts at most $8q^8$.
For example the $T_2A_2^\pm$ row contributes at most
$6(q^2+q+1)(q^3+1)(q^2-1)$ to the $r'$-part.
For $ {}^2F_4$ both orders are below $4q^{10}$.
In $F_4$ the $B_4,C_4$ orders are at most
$q^{16}\prod_{i=1}^4(q^{2i}-1)$.
The other types have full orders below $12q^{28}$ and, in
odd characteristic, $r'$-parts below $12q^{16}$, apart
from $ {}^3D_4(2)$ at $q=3$, where even $3|{}^3D_4(2)|<3^{20}$.

For the $E$-types each connected reductive factor of rank $l$
with $u$ positive roots contributes at most $q^{2u+l}(1+1/q)^l$
to the order and $q^{u+l}(1+1/q)^l$ to its $r'$-part.
For subfields divide the degrees by the subfield degree and
use the factor over the smaller field. The largest full degrees
in the last three rows are $52,79,136$, and the largest
$r'$-degrees are $28,43,72$. For the types over $q$ the
component factors are at most six in $E_6$ (triality) and two
in $E_7,E_8$ \cite[Lemmas 5.4--5.6]{AB}. The subfield orders
are bounded by the corresponding inner-diagonal orders.
Thus a factor $64$ suffices for the order corrections in all
three rows. For the two closest $r'$-bounds, in $E_6$ only
$F_4$ has degree greater than $26$ and its $r'$-part is below
$q^{28}$. In $E_7$ only $T_1 E_6^\pm$ has degree greater
than $38$ and its factor is at most $2(4/3)^7<3^3$.

For odd defining $r$, the big Bruhat cell gives $\nu_r(S)>q^N$.
Hence the
${}^3D_4,F_4,E_6,E_7,E_8$ ratios are respectively below
$q^{-2},q^{-4},q^{-6},q^{-17},q^{-36}$, all below $2/5$.
For $G_2$ with $q\ge5$ outside the exceptional cover the Borel count gives
\[
 \nu_r(S)=\frac{(q^6-1)(q+1)}{q-1},\qquad
 \rho_r(H,G)\le\frac{2(q-1)}{q^2+q+1}\le4/13.
\] At $q=3$, the maximal orders in \cite{CTbl} have
$3'$-parts at most $448$, giving $448/1456=4/13$ as well. The exceptional $G_2(2)<G_2(5)$
has Sylow five-number one, and there is no outer five-part.

\subsection{Sylow normalizers in cross characteristic}
Suppose that $p$ is odd and $p\nmid q$. We distinguish the normalizer of $R$
from that of a Sylow torus, since in general only an inclusion
is available. We first treat the usual Frobenius endomorphisms,
including the diagram twists $ {}^2E_6$ and $ {}^3D_4$.
We treat the Ree groups $ {}^2F_4(q)$ separately below.

Let $\mathbf G$ be simple and simply connected, with Frobenius
map $F$ and $\widetilde S=\mathbf G^F$. Write $Z$ for the
central kernel of $\widetilde S\to S$. For a Sylow subgroup
$\widetilde R$ above $R$, the preimage $\widetilde R Z$ has
unique Sylow $p$-subgroup $\widetilde R$. Consequently
\[
 |N_S(R)|=|N_{\widetilde S}(\widetilde R)|/|Z|,
 \qquad \nu_p(S)=\nu_p(\widetilde S).
\]
This applies also when $p\mid |Z|$. Put $d=\ord_p(q)$ and
let $\Phi_d$ denote the $d$th cyclotomic polynomial. By
\cite[Theorem 5.14]{MalleHeight}, for $p$ odd dividing
$|\widetilde S|$ but not $q$, there exists a Sylow $\Phi_d$-torus
$\mathbf T_d$ such that
\begin{equation}\label{eq:exc-containment}
 N_{\widetilde S}(\widetilde R)
 \le N_{\mathbf G}(\mathbf T_d)^F .
\end{equation}
Here and below we exclude from this assertion the case
$G_2(q)$ with $p=3$ and $q\equiv2,4,5,7\pmod9$.
The other exceptions in that theorem have type $A_2$ or $ {}^2A_2$.
Set $\mathbf C=C_{\mathbf G}(\mathbf T_d)$,
$W_d=N_{\mathbf G}(\mathbf T_d)^F/\mathbf C^F$ and let
$\ell$ be the absolute rank. We obtain
\begin{equation}\label{eq:exc-centralizer}
 \rho_p(H,G)\le
 \frac{|M|_{p'}|\mathbf C^F||W_d|}{|\widetilde S|},
 \qquad
 |\mathbf C^F|\le q^{\dim\mathbf C-\ell}(q+1)^\ell .
\end{equation}
Indeed, $\mathbf C$ is connected reductive of rank $\ell$,
and the normalized factors of its order are bounded by
$1+q^{-1}$, one for each degree including central tori.

\emph{Relative Weyl groups.}
For split groups put $m=d$. For $ {}^2E_6$ keep the actual
torus index $d$ and put $m=\ord_p(-q)$ for the computation
in the ordinary Weyl group. If $\zeta$ is a primitive $d$th
root, the order of $-\zeta$ is $2d$, $d/2$ or $d$ according
as $d$ is odd, $d\equiv2\pmod4$ or $4\mid d$. This is $m$,
since $p$ is odd. The change of index follows from the fact
that the diagram involution of $E_6$ equals the negative of
the longest Weyl element. Thus the relevant coset is $-W(E_6)$.

For these types write $d_i$ for the ordinary Weyl degrees and
$a_m=\#\{i:m\mid d_i\}$. The order formula gives multiplicity
$a_m$ for $\Phi_d$, using $q^{d_i}-(-1)^{d_i}$ for $ {}^2E_6$.
In particular
\begin{equation}\label{eq:exc-degrees}
 \dim\mathbf T_d=a_m\varphi(d),\qquad
 |W_d|=\prod_{m\mid d_i} d_i,
\end{equation}
where $\varphi$ is Euler's function. We recall the argument
for the second equality. Choose an $F$-stable maximal torus
containing $\mathbf T_d$. On its rational cocharacter space
write $F=q\gamma$. On complexification the $\zeta$-eigenspace
$E$ of $\gamma$ is maximal among those for the coset, since
its dimension is $a_m$, the multiplicity in the group order
\cite{BMGeneric}, \cite[Theorem 3.2]{MalleHeight}.
The cocharacter space of $\mathbf T_d$ is spanned over
$\mathbb C$ by $E$ and its Galois conjugates.

The quotient $N_{\mathbf G}(\mathbf T_d)/\mathbf C$ acts
as the setwise stabilizer of this cocharacter space in $W$
modulo its pointwise stabilizer. Indeed, maximal tori of
$\mathbf C$ are conjugate in $\mathbf C$. Its $F$-fixed
classes are exactly those inducing maps commuting with
$\gamma$ there. Such maps preserve $E$. Conversely any
element of $W$ preserving $E$ preserves all its conjugates
and commutes with $\gamma$ on their sum. The same reasoning
applies to pointwise stabilizers. Lang's theorem for
$\mathbf C$ therefore gives $W_d\cong N_W(E)/C_W(E)$.
In the twisted case $E$ is the $(-\zeta)$-eigenspace of
$-\gamma\in W$. Now \cite[Theorem 1.1]{LSReflect} gives
the degrees in \eqref{eq:exc-degrees}.

The centralizer $\mathbf C$ is a torus when $E$ contains a
regular vector, since then no root vanishes on $\mathbf T_d$.
By \cite{LMEigen} and \cite[Theorem C]{LSReflect} this happens
precisely when $m$ divides
equally many degrees and codegrees. For Weyl groups the
codegrees are $d_i-2$, including zero. The table lists all
nonregular $m$ with $a_m>0$.
\begin{center}\small
\begin{tabular}{@{}lll@{}}\toprule
Type&Degrees&Nonregular pairs $(m,|W_d|)$\\\midrule
$G_2$&$2,6$&---\\
$F_4$&$2,6,8,12$&---\\
$E_6^\pm$&$2,5,6,8,9,12$&$(5,5)$\\
$E_7$&$2,6,8,10,12,14,18$&$(4,96),(5,10),(8,8),(10,10),(12,12)$\\
$E_8$&$2,8,12,14,18,20,24,30$&$(7,14),(9,18),(14,14),(18,18)$\\\bottomrule
\end{tabular}
\end{center}
In the nonregular cases the Sylow torus has dimension at
least $4,4,6$ in types $E_6,E_7,E_8$, respectively.
The derived group of its centralizer thus has rank at
most $2,3,2$. Its root system is simply laced and has at most
$6,12,6$ roots. Hence $\dim\mathbf C\le12,19,14$ respectively.
For $E_8$ the last bound also covers all regular cases.

\emph{Types $G_2$ and $F_4$.}
The bounds are $12(q+1)^2$ and $1152(q+1)^4$, respectively,
by the preceding calculation. In the excluded $G_2$ case
$(q^2-1)_3=3$, $|R|=27$, and the quotient $N_S(R)/R$ has
order $2|Q_8|=16$ by \cite[Proposition 4.32 and proof
of Proposition 4.34]{Schulte}. Hence $|N_S(R)|=432$,
which is at most $12(q+1)^2$ for $q\ge5$.

\emph{Triality.}
In $ {}^3D_4$ the part of the generic order away from
the defining characteristic is
$\Phi_1^2\Phi_2^2\Phi_3^2\Phi_6^2\Phi_{12}$.
For $d=1,2$ the Sylow torus has dimension two. Representatives of the two torus types may be chosen
with $\gamma$ equal to the diagram triality and its negative,
respectively. Indeed $-1\in W(D_4)$, and these two
operators have the required eigenspaces of dimension two.
The Sylow tori are conjugate for each $d$ by
\cite[Theorem 3.2]{MalleHeight}. The triality-fixed space
contains a regular vector, obtained by averaging any interior
point of the fundamental chamber. Hence $\mathbf C$ is a
maximal torus. For $d=3,6,12$ the Sylow torus itself has
dimension four. For all five indices \cite[Table 4]{Schulte} gives
\[
\begin{array}{c|ccccc}
 d&1&2&3&6&12\\\hline
 |\mathbf C^F|&(q-1)(q^3-1)&(q+1)(q^3+1)&
 (q^2+q+1)^2&(q^2-q+1)^2&q^4-q^2+1\\
 |W_d|&12&12&24&24&4
\end{array}
\]
Indeed the centralizer torus is unique, and its rational
normalizer preserves the unique $\Phi_d$-part. Thus
$|N_S(R)|\le24(q^2+q+1)^2$. At $p=3$ with $3\nmid q$
one uses $d=1$ or $2$ even though other evaluated cyclotomic
factors can also be divisible by three.

\emph{Large Ree groups.}
For $S={}^2F_4(q)$ put $q=2^{2f+1}\ge8$ and $x=\sqrt q$.
We apply \cite[Section 8.1 and Theorem 8.4]{MalleHeight}
with parameter $x$. At $p=3$, $q\equiv2,5\pmod9$, the proof
of that theorem gives $N_S(R)\cong\SU_3(2).2$, of order
$432$. In every other case the theorem puts $N_S(R)$ in
the normalizer of the Sylow $\Phi(p)$-torus. To see its
dimension, factor the odd part of the generic order as
\[
 (q-1)^2(q+1)^2(q^2+1)^2(q^2-q+1)(q^4-q^2+1).
\]
As before, we count $x^2-1$ as a single factor.
Over $\mathbb Q(\sqrt2)$, $x^4+1$ has the two factors
$x^2\pm\sqrt2x+1$, $x^4-x^2+1$ is irreducible, and
$x^8-x^4+1$ has the two factors
$x^4\pm\sqrt2x^3+x^2\pm\sqrt2x+1$ with matching signs.
Each possible factor thus has degree times multiplicity
four. At $p=3$ one selects $x^2+1$, even when $3$ also
divides $x^4-x^2+1$. The torus is maximal, of order at most
$(x+1)^4$, and its Weyl quotient has order at most $1152$.
Consequently $1152(q+1)^4$ suffices in all cases.

\emph{Comparison with the subgroup orders.}
For the $E$-types the simply connected orders exceed
$q^{78}/2,q^{133}/2,q^{248}/2$, respectively, by their
order products. Combining \eqref{eq:exc-centralizer} and the
bounds for the first four families with the preceding
subgroup estimates gives $\rho_p(H,G)\le R(q)$ as follows.
\begin{center}\small
\begin{tabular}{@{}llc@{}}\toprule
Type&$R(q)$&$q\ge$\\\midrule
$G_2$&$24(1+q^{-1})^2q^{-3}$&5\\
${}^3D_4$&$24(1+q^{-1}+q^{-2})^2q^{-5}$&3\\
${}^2F_4$&$1152(1+q^{-1})^4q^{-6}$&8\\
$F_4$&$1152(1+q^{-1})^4q^{-11}$&3\\
$E_6^\pm$, regular&$103680(1+q^{-1})^6q^{-10}$&4\\
$E_6^\pm$, nonregular&$10(1+q^{-1})^6q^{-4}$&4\\
$E_7$, regular&$5806080(1+q^{-1})^7q^{-20}$&3\\
$E_7$, nonregular&$192(1+q^{-1})^7q^{-8}$&3\\
$E_8$&$1393459200(1+q^{-1})^8q^{-43}$&2\\\bottomrule
\end{tabular}
\end{center}
For the first four rows divide their normalizer bounds by
$|S|/B$, using respectively $(q^6-1)/(q-1)>q^5/2$,
$(q^8+q^4+1)(q+1)>q^9$, $|{}^2F_4(q)|/B>q^{10}$ and
$|F_4(q)|/B>q^{15}$.
For $E_6,E_7$ use the regular Weyl orders $51840,2903040$,
or the nonregular maxima $5,96$. For $E_8$ use $696729600$.
Since every factor in $R(q)$ decreases with $q$, it suffices
to check the indicated endpoints. All nine are at most
$6328125/16777216<2/5$.

\subsection{Small fields and the Tits group}
We complete the analysis of the exceptional groups using the local data in \cite{Atlas,CTbl,Schulte}.
The bounds on normalizer orders suffice even when an exact order
is unavailable.

If $\mathbf C$ is a torus, $p\nmid |W_d|$ and
\eqref{eq:exc-containment} applies, then $\widetilde R$ is
the unique Sylow $p$-subgroup of $\mathbf C^F$, since the
right side of \eqref{eq:exc-containment} contains $\widetilde R$.
Consequently the inclusion is an equality.
For $G_2(3)$, at seven and thirteen the indices $d=6,3$
give torus orders $7,13$ and Weyl quotients of order six.
Thus the normalizer orders are $42,78$, giving the bound
$12096/54432=2/9$. For $G_2(4)$, at $5,7,13$ we have $d=2,3,6$
and obtain $25\cdot12$, $21\cdot6$, $13\cdot6$, respectively.
At three the exceptional calculation above gives $432$.
All maximal orders except
$J_2$ are at most $184320$, and $|J_2|_{p'}\le86400$ at
$p=3,5,7$, whereas every odd Sylow number is at least $582400$.
Since $13\nmid |J_2|$, we also have $\nu_{13}(J_2)=1$.

For $S={}^3D_4(2)$ at three we have $d=2$. By
\eqref{eq:exc-containment} and \cite[Table 4 and proof of
Proposition 5.22]{Schulte},
\[
 R\le N_S(R)\le B_2=N_{\mathbf G}(\mathbf T_2)^F,\qquad
 |T|=27,\qquad B_2/T\cong D_{12},
\]
where $T=\mathbf C^F$ has order $(2+1)(2^3+1)$ and the
dihedral group has order twelve. Its unique Sylow
three-subgroup lifts to a normal Sylow three-subgroup of
$B_2$ because $T$ is a three-group. Thus $R\lhd B_2$ and
$|N_S(R)|=|B_2|=324$. Since $|S|=211341312$, the Sylow
number is $652288$. At seven and thirteen we have $d=3,12$, respectively.
The same equality criterion and the triality table give
normalizer orders $7^2\cdot24=1176$ and $13\cdot4=52$. We obtain
\[
\begin{array}{c|rrr}
 p&3&7&13\\\hline
 |M|_{p'}\text{ bound}&28672&36864&258048\\
 \nu_p(S)&652288&179712&4064256
\end{array}
\]
These give ratios below $2/5$, also with outer triality at three.

For $F_4(2)$ we have $|S|=3311126603366400$. The fourteen
maximal classes in \cite{CTbl} give $|M|\le D_0=47563407360$.
In class order, the $3'$-parts, with consecutive repetitions
suppressed, are
\[
 587202560,\ 194969600,\ 117440512,\ 1433600,\
 2609152,\ 1331200,\ 16640,\ 128,\ 6272 .
\]
The cross-characteristic torus bound for $F_4$ also applies at $q=2$
by \cite[Theorem 5.14]{MalleHeight}.
Thus at three we obtain
\[
 \rho_3(H,G)\le\frac{587202560\cdot1152\cdot3^4}{|S|}
 =\frac{128}{7735}<\frac25 .
\]
This estimate is independent of the following exact calculation.
At $p=3$ we have $d=2$ and $-I\in W=W(F_4)$, so $\mathbf T_2$
is a maximal torus with $|T|=|\mathbf T_2^F|=3^4$ and
$B_2=N_{\mathbf G}(\mathbf T_2)^F$ satisfies $B_2/T\cong W$.
By \eqref{eq:exc-containment}, $R\le N_S(R)\le B_2$.
Since $T$ is a normal three-subgroup, $R$ is the full preimage
of $V=R/T\in\Syl_3(W)$ and $|N_S(R)|=3^4|N_W(V)|$.

The long roots give $Y=W(D_4)\lhd W$. The action of $W$ on
these roots is faithful and $[W:Y]=1152/192=6$, giving the
full diagram group $W/Y\cong S_3$. Up to conjugacy in $Y$,
$Z_0=V\cap Y\in\Syl_3(Y)$ is generated by $(123)$ in the
even signed permutation group $Y=2^3:S_4$. To normalize $Z_0$,
the permutation part must normalize $\langle(123)\rangle$
and the sign vector must be fixed by $(123)$. Even parity
then forces all four signs to agree, whence $|N_Y(Z_0)|=2\cdot6$.
By the Frattini argument $N_W(Z_0)/N_Y(Z_0)\cong S_3$.

In $N_W(Z_0)/Z_0$, the normal subgroup $A=N_Y(Z_0)/Z_0$
has order four. Conjugation fixes both its identity and
the distinct element $(-I)Z_0$, so $V/Z_0$ of order three
centralizes $A$. The preimage of $A_3\lhd S_3$ is therefore
$A\times(V/Z_0)$, in which $V/Z_0$ is the unique Sylow
three-subgroup. Hence $V\lhd N_W(Z_0)$, while $N_W(V)$
normalizes $V\cap Y=Z_0$. Thus $N_W(V)=N_W(Z_0)$ has order
$72$, giving $|N_S(R)|=5832$ and the sharper bound $8/7735$.

For $p\ge5$, if $p\mid|K|$, retain $|M|_{p'}\le D_0/5$
and use $|N_S(R)|\le1152\cdot3^4$, obtaining $10368/38675$.
If $p\nmid|K|$, there is no odd outer part and the Sylow
number of $K$ is one.

For $E_6^\pm(3)$ a nondefining odd prime has $m\ne1,2$.
The remaining regular Weyl orders are at most $648$, giving
$65536/531441$. At $m=5$ one has $p\ge11$, with no outer
$p$-part. If $p\nmid|K|$ the Sylow number is one. Otherwise
the additional factor $1/p$ gives $40960/649539$.

We give the details for the three remaining groups over $\mathbb F_2$.
Their minimum indices are respectively $139503,3968055,277347807$
by the parabolic orders and \cite{KW62,Wilson2E6,BBR72}.
The corresponding Levi subsystems are $D_5,{}^2A_5,E_6$.
The indices are obtained, in order, from
\[
 \frac{(2^9-1)(2^{12}-1)}{2^4-1},\quad
 \frac{(2^8-1)(2^9+1)(2^{12}-1)}{(2^3+1)(2^4-1)},\quad
 (2^5+1)(2^9+1)(2^{14}-1).
\]
Except at $({}^2E_6(2),3)$, we have $X=S$, so $p\mid|K|$ and
$p^2\mid|S|$. The order formulas leave only $3,5,7$.
The entries are upper bounds for $|N_S(R)|$.
\begin{center}\small
\begin{tabular}{@{}lccc@{}}\toprule
$S$ & $3$ & $5$ & $7$\\\midrule
$E_6(2)$ & $1152\cdot3^4$ & $96\cdot3^6$ & $648\cdot7^3$\\
$ {}^2E_6(2)$ & $324\cdot3^6$ & $96\cdot3^6$ & $72\cdot3^6$\\
$E_7(2)$ & $648\cdot3^7$ & $96\cdot2^{12}\cdot5^2\cdot3^3$ & $1296\cdot3^7$\\\bottomrule
\end{tabular}
\end{center}
At $p=3,5,7$ we have $d=2,4,3$, respectively.
Thus $m=2,4,3$ in the split cases and $m=1,4,6$ in
$ {}^2E_6(2)$. In $E_6(2)$ at three the longest Weyl element
acts as minus the diagram involution, with $(-1)$-eigenspace
of dimension four, equal to $a_2$. Thus $|\mathbf C^F|$ is
$(2+1)^4(2-1)^2$ and $|W_2|=2\cdot6\cdot8\cdot12$.
At seven we get $|\mathbf C^F|=\Phi_3(2)^3$ and
$|W_3|=6\cdot9\cdot12$. At five both $E_6$ groups have
$|W_4|=96$, and at seven the twisted $E_6$ and split $E_7$
have $|W_3|=72,1296$, respectively. In these four cases
$|\mathbf C^F|\le3^\ell$ by regularity.

For $E_7(2)$ at five, $\mathbf T_4$ has dimension four and
order on fixed points $\Phi_4(2)^2=5^2$. The reductive group
$\mathbf C/\mathbf T_4$ has rank three and at most twelve roots.
By Lang's theorem and the order estimate in
\eqref{eq:exc-centralizer},
\[
 |\mathbf C^F|=|\mathbf T_4^F|\,|(\mathbf C/\mathbf T_4)^F|
 \le 5^2\cdot2^{12}\cdot3^3 .
\]
Here $|W_4|=96$.

At three for $ {}^2E_6(2)$ and $E_7(2)$, we may take
$\gamma=-I$. The torus has order $3^\ell$ on fixed points
and the quotient is the full Weyl group $W$. As for $F_4(2)$,
the Sylow subgroup is the full preimage of $V\in\Syl_3(W)$.
Hence $|N_{\widetilde S}(\widetilde R)|=3^\ell |N_W(V)|$.
The Weyl groups are $O_6^-(2)$ and $C_2\times\Sp_6(2)$,
respectively \cite{CarterLT,Wilson}. The two six-dimensional
isometry groups have three-part $3^4$. Decompose into three
mutually orthogonal planes, anisotropic in the orthogonal
case and nondegenerate in the symplectic case. Each plane
has isometry group $S_3$. In the resulting $S_3\wr S_3$
a Sylow three-subgroup $C_3^3:C_3$ has characteristic
base $C_3^3$, since an abelian subgroup mapping onto the
top $C_3$ intersects the base in a group of order at most
three. The three pairwise inequivalent irreducible base
constituents recover the planes, so any normalizer permutes
them. All top permutations normalize the subgroup. A base
element of $S_3^3$ does so exactly when its coordinates
agree modulo $C_3$, by conjugating the top three-cycle.
The normalizer order is therefore $3^3\cdot2\cdot6=324$,
doubled in $W(E_7)$. For $ {}^2E_6(2)$ the central kernel
has order three, so the tabulated bound can even be divided
by three.

Dividing by $p\mu(S)$, or just $\mu(S)$ at $({}^2E_6(2),3)$,
gives at most $222264/(7\cdot139503)$ in the first row,
$324\cdot3^6/3968055$ in the second and
$96\cdot2^{12}\cdot25\cdot27/(5\cdot277347807)$ in the third.
Each is below $2/5$.

Finally ${}^2F_4(2)'$ has order $17971200$ and maximal orders
$11232,\allowbreak10240,\allowbreak7800,\allowbreak6144,\allowbreak1440,\allowbreak1200$, with two classes at
$11232,1440$. Here $X=S$ and $p\mid|K|$, so only covers of
order divisible by $p$ need be considered. The simple group
has Sylow normalizer orders $216,1200,78$ at $3,5,13$,
respectively \cite{CTbl}. Thus $\nu_3(S)=83200$. At five use $\max_{5\mid |M|}|M|_{5'}=2048$
and $\nu_5(S)=14976$, giving $16/117$.
At thirteen $\nu_{13}(S)=230400$ and the maximal-order
bound suffices.
Since its outer group has order two, this covers all extensions.
Every bound is below $2/5$, as required.

\section{Classical groups in defining characteristic}\label{app:def}
Here $q=p^a$ with $p$ odd, $S\le X=G\le\Aut(S)$, $G=SQ$ and
$H=L=KQ$, with $Q\in\Syl_p(L)$ and $K=L\cap S<S$. In particular
$X/S$ is a $p$-group. We do not require $L$ to be maximal.
In the formulas below $r$ is the absolute rank and $N$ the number
of positive roots.

\begin{theorem}\label{thm:nonlarge-classical}
Let $p\mid q$ and suppose $S$ is $\PSL_n(q)$ or $\PSU_n(q)$
with $n\ge4$, $\PSp_{2m}(q)$ with $m\ge2$, $\Omega_{2m+1}(q)$
with $m\ge3$ and $q$ odd, or $P\Omega_{2m}^\epsilon(q)$ with
$m\ge4$. If $|K|^3\le |S|$, then
\begin{equation}\label{eq:nonlarge-gap}
                         \rho_p(H,G)<\frac1{p+1}.
\end{equation}
For $p\mid q$ and $S=\PSp_{2m}(q)$, $m\ge3$, the bound in
\eqref{eq:nonlarge-gap} improves to $1/(2q)$.
\end{theorem}
\begin{proof}
For $P\in\Syl_p(S)$ and $|K|^3\le |S|$, \eqref{eq:transfer} gives
\begin{equation}\label{eq:nonlarge-transfer}
 \rho_p(H,G)\le\frac{|K|_{p'}}{\nu_p(S)}
 \le |N_S(P)|\,|S|^{-2/3}.
\end{equation}
By the defining order formulas, $|S|<q^{2N+r}$, and
$\nu_p(S)>q^N$ by the big Bruhat cell \cite{CarterLT,MT}.
Indeed the cell has $q^N$ points on the flag variety and does
not contain the base point. The order bound follows by pairing
$(1-q^{-2j})(1+q^{-2j-1})<1$ in the unitary case and
$(1-q^{-2})(1+q^{-m})<1$ in minus type. Thus
$|S|^{1/3}/\nu_p(S)<q^{-\Delta}$, where $\Delta=(N-r)/3$ is
$(n-1)(n-2)/6$ for types $A,{}^2A$, $m(m-1)/3$ for $B_m,C_m$
and $m(m-2)/3$ for $D_m^\epsilon$. In particular $\Delta\ge2/3$.
For $C_m$, $m\ge3$, one has $\Delta\ge2$ and $q^{-2}<1/(2q)$.

If $p\mid |K|$, use $|K|_{p'}\le |K|/p$,
so $\rho_p(H,G)<p^{-5/3}<1/(p+1)$. If $p\nmid |K|$ and $X=S$,
then $\nu_p(L)=1$ and $N\ge4$. For $X>S$ the diagonal group is
of $p'$-order. A nontrivial field projection forces $p\mid a$,
so $q^{-\Delta}\le p^{-2}$. The only other possibility is
triality in $D_4^+$ at three, with $\Delta=8/3$.
\end{proof}
\subsection{Estimates for large maximal subgroups}

\begin{theorem}\label{thm:classical-defining}
Under the hypotheses at the start of Section~\ref{app:def},
for linear and unitary socles of
dimension $n\ge4$, symplectic and odd orthogonal socles of rank
$m\ge3$, and even orthogonal socles of rank $m\ge4$, every strict
ratio is at most $2/5$ for $p\ge5$ and at most $1/2$ for $p=3$.
In the orthogonal cases with $p\ge5$ the bound is $1/(p+1)$.
For $S=\PSp_4(q)$ and $X>S$ the bound is $2/5$.
\end{theorem}
\begin{proof}
By Theorem~\ref{thm:nonlarge-classical}, we may assume that
$|K|^3>|S|$. Let $M$ be a maximal subgroup of $S$
containing $K$. We use the large maximal subgroups in
\cite[Propositions 4.7, 4.17, 4.22, 4.23, 4.28 and Table 6]{AB}
and the orders in \cite[Chapter 4]{KL}. Indeed $|M|^3>|S|$,
so it is the list for the simple group $S$ that is required.
Even if $Q$ does not normalize $M$, we have
\[
 \rho_p(L,X)\le
 \begin{cases}
   \nu_p(M)/\nu_p(S)&X=S,\\
   |M|_{p'}/\nu_p(X)&X>S.
 \end{cases}
\]

The first bound follows from Lemma~\ref{lem:incidence}.
For the second, $\nu_p(L)=[K:N_K(Q)]$ divides $|K|_{p'}$
since $Q\cap K\in\Syl_p(K)$.
In particular, there is no assumption that $L\cap S$ is maximal in
$S$, even for a subgroup extended by triality.

\emph{Sylow normalizers.}
Let $\widehat S$ be the simply connected group with centre $Z$
and put $\Phi=|\widehat S|_{p'}$. For a Borel subgroup $UT$
with unipotent radical $U$, the split $BN$-pair gives
$U\in\Syl_p(\widehat S)$ and $N_{\widehat S}(U)=UT$
\cite{CarterLT,MT}. Since $Z\le T$ and $p\nmid |Z|$, the
image $\bar U$ in $S$ has normalizer $UT/Z$. Thus
$\nu_p(S)=\Phi/|T|>q^N$. Put $h=\lfloor n/2\rfloor$ and
$F_m=\prod_{i=1}^m(q^{2i}-1)$. The parameters are
\begin{center}\small
\begin{tabular}{@{}llll@{}}\toprule
Type&$N$&$\Phi$&$|T|$\\\midrule
$\PSL_n$&$n(n-1)/2$&$\prod_{i=2}^n(q^i-1)$&$(q-1)^{n-1}$\\
$\PSU_n$&$n(n-1)/2$&$\prod_{i=2}^n(q^i-(-1)^i)$&$(q-1)^h(q+1)^{n-1-h}$\\
$B_m,C_m$&$m^2$&$F_m$&$(q-1)^m$\\
$D_m^\epsilon$&$m(m-1)$&$(q^m-\epsilon)F_{m-1}$&$(q-1)^{m-1}(q-\epsilon)$\\\bottomrule
\end{tabular}
\end{center}
If $X=S\rtimes A$ with $A$ a group of standard field or graph
automorphisms of $p$-power order preserving $UT$, then
Lemma~\ref{lem:fixed-normalizer} and coprime lifting modulo $Z$ give
\begin{equation}\label{eq:common-borel-field}
 \nu_p(X)=\frac{\Phi}{|C_T(A)|}\frac{|C_Z(A)|}{|Z|},
 \qquad
 \frac{\nu_p(S)}{\nu_p(X)}\le
 \frac{|Z|\,|C_T(A)|}{(q-1)^r}.
\end{equation}
Indeed $\bar U A\in\Syl_p(X)$ and
$N_S(\bar U A)/\bar U=C_{T/Z}(A)$. Each $A$-stable coset
of $Z$ contains an $A$-fixed point since it has $p'$-size.
Thus $|N_S(\bar U A)|_{p'}=|C_T(A)|/|C_Z(A)|$. Now use
$|S|_{p'}=\Phi/|Z|$ and $|T|\ge(q-1)^r$.

\emph{Scope of the lists.}
We first specify which parts of the classification in \cite{AB} we use.
We may enlarge a parameter range when the same estimate
holds throughout. We allow all subspace stabilizers ($\mathcal C_1$). For $\mathcal C_2,\mathcal C_3$ the following
lists contain the possible block numbers and extension degrees,
apart from the monomial groups treated below. Write $A$ for
either the linear or the unitary type.
\begin{center}\small
\begin{tabular}{@{}lll@{}}\toprule
Type&Equal nondegenerate or linear blocks&Extension degree\\\midrule
$A$&$2,3$&$2,3$\\
$C_m$&$2,3$, also $(m,t)=(4,4),(5,5)$&$2,3$\\
$B_m$&---&---\\
$D_m^\epsilon$&$2$&$2$\\\bottomrule
\end{tabular}
\end{center}
Here $t$ is the number of blocks. For $t=3$ the odd parameters
in the linear and unitary lists are confined to $\{5,9\}$ and
$\{3,5,7,9,13\}$, respectively, and for cubic extensions to
$\{3,5\}$ and $\{3\}$, respectively. The case $(m,t)=(5,5)$ in
type $C_m$ requires $q=3$. We can discard any additional
restrictions in these ranges. Also include complementary
isotropic spaces of type $\GL_{n/2}(q^2)$ in the unitary group,
and the $\GL_m(q),\GU_m(q)$ constructions in types $C_m,D_m$.
In $\mathcal C_4$ only $\Sp_m(q)\otimes\Sp_2(q)$ in $D_m^+$
for $m=4,6$ occurs. In $\mathcal C_5$ allow subfields of
degrees two or three in type $A$, and degree two otherwise.
The form subgroups in $\mathcal C_5,\mathcal C_8$ are covered
by symplectic and orthogonal groups and a unitary group
of parameter $\sqrt q$ in the linear case. The $\mathcal C_6$
entries occur in the finite checks below, and no
$\mathcal C_7$ entry occurs in odd characteristic. For $C_2$
we only need $X>S$, so $q\ge p^p$ excludes all prime-field
exceptions of rank two. Finally, the almost simple entries in
\cite[Table 6]{AB} are accounted for in the additional families,
finite table and alternating cases below.

\emph{Geometric subgroups when $X=S$.}
For a defining factor of rank $r_i$ over $z_i=q^{u_i}$ with $N_i$ positive roots,
\[
 \nu_p\le z_i^{N_i+r_i}/(z_i-1)^{r_i}
          \le z_i^{N_i+r_i/2}.
\]
Here $z_i\ge3$ gives $z_i-1\ge\sqrt{z_i}$, and the order
corrections are bounded as in Theorem~\ref{thm:nonlarge-classical}.
Central quotients and passage to normal subgroups of $p'$-index
preserve the count. Thus for products of such factors, allowing
central quotients, tori and $p'$-extensions, the ratio is at most
$q^{-d}$, where
\[
 d=N-\sum_i u_i(N_i+r_i/2).
\]
A parabolic gives the reciprocal of its index since it contains
the normalizer of a Sylow subgroup. This index is at least $q+1$
by the Bruhat decomposition, using the identity cell and a simple
reflection outside the parabolic Weyl subgroup. For the other geometric types
the following table gives lower bounds on $d$. We take $t$
for the block number or extension degree as appropriate.
\begin{center}\small
\begin{tabular}{@{}lll@{}}\toprule
Type&Factors or construction&Lower bound on $d$\\\midrule
$A$&Nondegenerate $k+(n-k)$&$k(n-k)-(n-2)/2$\\
$A$&$t$ blocks or extension of degree $t$&
$N-t((n/t)^2-1)/2$\\
$A$&Symplectic or orthogonal form&$N-h^2-h/2$\\
$C_m,D_m$&Even summands of ranks $i,m-i$&$2i(m-i)-m/2$\\
$B_m$&$D_i B_{m-i}$, $1\le i\le m$&$2i(m-i)+i-m/2$\\
$D_m$&$B_iB_j$, $i+j=m-1$&$2ij+(m-1)/2$\\
$C_m$&$t$ factors or extension of degree $t$&$m^2(1-1/t)-m/2$\\
$C_m,D_m$&$\GL_m$ or $\GU_m$&$N-(m^2-1)/2$\\
$D_m$&Two equal factors or $O_m(q^2)$&$N/2$\\
$D_m$&$\Sp_m\otimes\Sp_2$, $m=4,6$&$N-m(m+1)/4-3/2$\\
All&Proper subfield, possibly twisted&$(N-r/2)/2$\\\bottomrule
\end{tabular}
\end{center}
For instance the group of type $A_{b-1}$ contributes $(b^2-1)/2$ over $q$,
and a pair of complementary totally isotropic spaces in the unitary
case gives the same exponent as two equal blocks, using
$\GL_{n/2}(q^2)$. A one-dimensional space contributes zero,
and a two-dimensional orthogonal factor is a torus up to index
two. For $O_m(q^2)$, odd $m$ contributes $(m^2-m)/2$ and even
$m$ contributes the same amount. The summand expressions are
concave, so it suffices to take endpoints. In the $B_m$ row
the endpoints are $3m/2-1,m/2$ and in the $B_iB_j$ row the
minimum is $(m-1)/2$. In the block and extension rows the
minimum is at $t=2$. Thus $d\ge1$ throughout, with
$d\ge3/2$ for orthogonal socles. This gives $q^{-d}\le1/3$,
and $q^{-d}<1/(p+1)$ in the orthogonal cases.

In applying this table, determinant, scalar and form corrections
have $p'$-order. For subfield groups the scalar and diagonal
corrections also have $p'$-order. The possible exceptions from
permuting blocks or from an extension-field normalizer are handled
directly. Excluding the monomial cases below, in type $A$ only
$t=p=3$ needs attention. Put $n=3b$, $b\ge2$. The orders of
$\GL_b(q),\GU_b(q)$ have $p'$-parts below $2q^{b(b+1)/2}$,
so the ratio for three blocks or a cubic extension is below
$48q^{-3b(b-1)}\le48/729$. In type $C_m$ the analogous bound
is $(t!/2)q^{-m^2(1-1/t)+m}$, since the scalar involution is
factored out. Indeed the $p'$-degree of the base is
$t(m/t)(m/t+1)$ in both constructions, and the extension-field
quotient has order $t\le t!$. For $t=3$ and for $(m,t)=(4,4),(5,5)$ this gives at most
$3q^{-3},12q^{-8},60q^{-15}$, respectively. These cover the
extra permutation and extension-field factors of order divisible
by $p$ in the symplectic list. The orthogonal list in odd
characteristic has, apart from monomial groups, only two equal
blocks and quadratic extensions.

\emph{Additional families.}
For $G_2(q)<B_3(q)$ with $q=p^a$ allow the full automorphism
group. Its $p'$-order is at most $ca(q^2-1)(q^6-1)$, so
the ratio for $X=S$ is at most $ca(q-1)^3/(q^4-1)$, where $c=2$ for $p=3$ and $c=1$ otherwise.
At $a=1$ this is $1/5$ for $p=3$ and less than $1/(p+1)$
otherwise, since $(q-1)^2<q^2+1$. For $a\ge2$ the bound is
less than $ca/q\le 2c/p^2$, sufficient in both cases.
For any embedding $B_3(q)<D_4^+(q)$, the Sylow number of the
automorphism group of $B_3(q)$ is $F_3/(s-1)^3$ with
$s=p^{a/a_p}$ by \eqref{eq:common-borel-field} applied to the
field $p$-part. The diagonal group has order two, and the field
$p$-subgroup acts trivially on it, so the extension of the socle
by the field $p$-part is normal of $p'$-index in the automorphism
group. For $X=S$ the numerator is at most this Sylow number, giving
$(q-1)^4/((s-1)^3(q^4-1))<(p-1)^{-3}$.
For $P\Omega_8^-(v)$ and $ {}^3D_4(v)$ in $D_4^+(q)$ with
$q=v^2,v^3$ respectively, even the automorphism groups have
$p'$-orders below $16v^{17}\le q^{10}$. Indeed both simple
groups have $p'$-order below $v^{16}$ and the outer factors
are at most $8\log_p v$ \cite{Wilson}.

\emph{Finite entries.}
The following are bounds on $\nu_p(L)$ for the remaining
cases over prime fields. We use $|M|_{p'}$ unless specified,
with group orders from \cite{Atlas}. Entries separated by commas
correspond to successive values of $q$.
\begin{center}\small
\begin{tabular}{@{}llll@{}}\toprule
Socle&$q$&Subgroup types&Numerator bound\\\midrule
$\PSL_4$&$5,7$&$2^4.A_6$, $\PSU_4(2)$&$1152,25920$\\
$\PSL_5$&$3$&$M_{11}$&$880$\\
$\PSU_4$&$3$&$A_7,\PSL_3(4),2^4.A_6$&$280$\\
$\PSU_4$&$5,7$&$A_7$ or $\PSU_4(2)$, $2^4.\Sp_4(2)$&$5184,11520$\\
$C_4,C_3$&$3,5$&$2^6.\Omega^-_6(2)$, $J_2$&$20480,24192$\\
$B_3$&$3,5,7$&$\Sp_6(2)$, also $S_9$ at $3$&$17920,290304,207360$\\
$D_4^+$&$3,5,7$&$\Omega_8^+(2)$&$716800,41803776,149299200$\\\bottomrule
\end{tabular}
\end{center}
For $\PSU_4(3)$ use $|A_7|_{3'}=280$,
$\nu_3(\PSL_3(4))=20160/72=280$ \cite{CTL34}
and $\nu_3(2^4.A_6)\le16\nu_3(A_6)=160$ by
\eqref{eq:hall}. Here $\nu_3(A_6)=10$ counts partitions into
two triples.
For $D_4^+(3)$ the $27$ classes in \cite{AtlasO83,CTbl}
give, in the order of record \texttt{O8+(3)} and suppressing
consecutive repetitions, the following $3'$-parts of $|M|$.
\[
 232960,\quad8320,\quad716800,\quad256,\quad35840,\quad
 2560,\quad6400,\quad4096 .
\]
Thus $|M|_{3'}\le716800$ for every maximal subgroup, whereas
$\nu_3(S)=2329600$, giving $4/13$ even for $X>S$.
At $q=5,7$ we allow the full outer factor six in the last row.
Dividing by $\Phi/|T|$ gives at most $4/13$ throughout and
at most $32/403,243/40850$ for the orthogonal entries at $5,7$.

For unitary monomial groups use
$(n!)_{p'}(q+1)^{n-1}/(n,q+1)$ for $(n,q)=(4,3),(4,5),(5,3),(6,3)$,
giving ratios at most $64/427$. For orthogonal monomial groups
at $(n,q)=(7,3),(7,5)$ use $2^6\nu_p(S_7)$,
by lifting to signed permutations and factoring out the central
involution. The two bounds are $4480$ and $8064$, since
$\nu_3(S_7)=70$ and $\nu_5(S_7)=126$. Dividing by
$F_3/(q-1)^3$ gives less than $1/(p+1)$ in both cases.
For $9\le n\le13$, $q=3$, both $2^{n-1}(n!)_{3'}$ and
$((n+2)!)_{3'}$ are below $q^N/30$ by substitution. This includes
the alternating socles $A_{10},A_{12}$ in dimensions nine and ten.
The equal-line decomposition in dimension eight has plus type.
At $q=3$ both this group and the $\mathcal C_6$ group
$2^6.\Omega_6^+(2)$ in $D_4^+$ are nonmaximal
\cite[Remark 4.24]{AB}. The check of all $27$ classes above
covers their maximal overgroups.

\emph{Outer images.}
Suppose $X>S$. As $p\mid q$, the diagonal group has $p'$-order.
By the structure of $\mathrm{Out}(S)$ \cite[Chapter 2]{KL},
modulo the diagonal group the odd part comes from field
automorphisms and possibly triality. The projected $p$-subgroup
lifts to a standard group $A$ preserving $UT$ (take the odd-order
field subgroup also for a twisted type, and the pinned graph
automorphisms in split $D_4$). In the preimage of this projection
in $\mathrm{Out}(S)$, Schur--Zassenhaus conjugates $X/S$ to
the image of $A$ by a diagonal element. Thus we may take
$X=S\rtimes A$. Outside split $D_4$ the group $A$ is a field group, so $p\mid a$ and
$q\ge p^p$. For split $D_4$ we have disposed of $q=3$.
For the remaining parameters we record the common order estimate
\[
 |M|_{p'}\le
 \begin{cases}
  8q^4 & C_2,\\
  \max\{4,a\}q^{12} & D_4^+,\\
  16q^N & \text{otherwise}.
 \end{cases}
\]
Here are the degree checks. The $p'$-degrees for $\GL_b,\GU_b$,
$\Sp_{2b}$ and $O_{2b+1}$, and $O_{2b}$ are $b(b+1)/2$, $b(b+1)$
and $b^2$, respectively. In type $A$ a linear parabolic or a
unitary nondegenerate subspace gives $N+n-1-k(n-k)$, and a unitary
parabolic gives $N+n-1-k(2n-3k)$ after removing the determinant.
For the unitary parabolic the Levi factor is obtained
from $\GL_k(q^2)\times\GU_{n-2k}(q)$ by the single norm-one
determinant condition. Blocks, extensions and symplectic or
orthogonal forms give at most $n(n+2)/4\le N$.
In $B,C,D$ put $j=m-i$. For the subspace stabilizers, the
following are upper bounds on the $p'$-degrees, ignoring
determinant and spinor restrictions.
\[
\begin{array}{c|c|c}
 &\text{nondegenerate decomposition}&\text{parabolic}\\\hline
 C_m&i(i+1)+j(j+1)&i(i+1)/2+j(j+1)\\
 B_m&i^2+j(j+1)&i(i+1)/2+j(j+1)\\
 D_m^\epsilon&i^2+j^2\ \text{or }i(i+1)+(j-1)j&i(i+1)/2+j^2
\end{array}
\]
Here $1\le i\le m$ in the parabolic column, subject to the Witt
index. In the middle row $1\le i\le m$ is the half-dimension of the
even summand. The second possibility in the last row corresponds
to summands of dimensions $2i+1,2j-1$. The maxima are at most $N$
by convexity, excluding the trivial decompositions. The remaining block or
extension degrees are at most $m(m+2)/2$, and the tensor degrees
are $8,14$. For a subfield of degree $e$ use the subgroup of
projective similitudes, of $p'$-degree at most $(N+r)/e\le N$
relative to $q$. In particular the scalar factor has already
been removed for $\PGL$ and $\mathrm{PGU}$.

For the constants, $q\ge9$. Over a field of parameter $z$
the normalized $p'$-orders of $\GL$ and $\Sp$ are at most one,
of $\GU$ at most $1+1/z$, and of full orthogonal groups at
most $2(1+1/z)$. For subfields take $z=q^{1/e}$.
In the subfield case the normalized projective linear or
unitary order is at most one. For symplectic and orthogonal
forms a projective similitude group costs at most twice the
full isometry bound, since scalar multipliers contain the squares.
For the groups over $q$ the factors from a determinant condition
cost at most $(1-1/q)^{-1}$ after removing one degree.
Two full orthogonal factors, even allowing interchange,
cost at most $8(1+1/q)^2<10$. For a tensor product of symplectic
spaces the projective image lies in the product of the two
projective similitude groups, so the cost is at most four.

Outside split $D_4$ we have $q\ge p^p$. Thus the large type $A$
block numbers and extension degrees are at most two by the
parameter restrictions above. For the remaining
symplectic cases with $t\ge3$ the bound
$(t!/2)q^{m^2/t+m}$ is at most $16q^N$ by the previous
three estimates. The extra family $G_2(q)<B_3(q)$ contributes
less than $ca q^8\le16q^9$. In rank two the two-plane
decomposition and the quadratic extension give $(q^2-1)^2$
and $q^4-1$, respectively, after taking account of the centre.
The parabolics, $\GL_2,\GU_2$ types and quadratic subfield
group give at most $(q+1)(q^2-1)$
\cite[Tables 8.12--8.13]{BHR}.
In split $D_4$ all geometric degrees except the line case are
at most ten, so a constant $16$ is absorbed by $q^2$. A line
stabilizer contributes at most $2F_3$, and even the automorphism
group of $B_3(q)$ gives at most $a F_3$. The twisted subfield
families were bounded above by $q^{10}$.

For pure field images put $t=q^{1/p}$ and
$b=(t+1)/(q-1)\le(p+1)/(p^3-1)$. An element of order $p$
fixes at most $(t+1)^r$ elements of $T$. Indeed the odd
extension preserves the twist, so the fixed torus has the
tabulated order with $q$ replaced by $t$. In the unitary
case use the $t^2$-power map on the natural field.
By \eqref{eq:common-borel-field} we have
\[
 \rho_p(L,X)<\frac{|M|_{p'}}{q^N}\,|Z|b^r .
\]
In rank at least three, outside split $D_4$, use $|Z|\le r+1$
and $(r+1)b^r\le4b^3$. In split $D_4$ use $|Z|=4$ and
$ab\le tb<1$, since $a=pj\le p^j=t$ for $j\ge1$.
In either case
\[
 (p+1)\rho_p(L,X)<64(p+1)b^3
 \le64(p+1)^4/(p^3-1)^3\le 2048/2197<1,
\]
where the last expression in $p$ decreases for $p\ge3$.
For $C_2$ the bound is $16b^2\le64/169<2/5$.

Finally let $X/S$ have nontrivial triality projection in split
$D_4$, so $p=3$ and $q=3^a\ge9$. Take any element of order
three in $A$. In simple-coroot coordinates triality permutes
three coordinates and fixes one. The fixed orders for triality,
field and mixed elements are therefore $(q-1)^2$,
$(q^{1/3}-1)^4$ and $(q-1)(q^{1/3}-1)$, respectively.
In the mixed case one freely chosen coordinate determines
the other two on the three-cycle. All three orders are at most
$(q-1)^2$. Thus
\[
 \rho_3(L,X)<4\max\{4,a\}/(q-1)^2\le1/4,
\]
the maximum occurring at $a=2$. This proves the theorem.
\end{proof}

\section{Linear and unitary groups in cross characteristic}\label{app:linear}
Throughout this section $p\nmid q$ and $G,H,K,Q$ are as in
Proposition~\ref{reduce}. Since $G/S$ has odd order, $G$ acts
by projective semilinear transformations in the natural model
\cite[Chapter 2]{KL}.
\begin{lemma}\label{lem:uniform-semilinear}
Let $S=S_n^\eta(q)$, $n\ge4$, with $L=KQ$ and $K=L\cap S<S$
as above. Then $|K|<q^{n^2/2}$,
$K$ has an irreducible cover, or $L$ stabilizes a proper nonzero
subspace, which in the unitary case may be taken nondegenerate
or totally isotropic.
\end{lemma}
\begin{proof}
In the unitary case an invariant degenerate subspace has invariant
radical. We may therefore suppose that $L$ is irreducible and $K$ is reducible. We lift $K$
and take a Sylow subgroup of the semilinear preimage of $Q$, which maps
onto $Q$ even with a scalar $p$-kernel. The preimage of $K$ in the special group is normal
in the lift of $L$. A semilinear normalizing element sends
irreducible submodules to irreducible submodules and preserves
equivalence of modules, by conjugating intertwiners. Hence
the sum of the irreducible submodules is $L$-invariant and
is all of $V$. The $t$ isotypic components are permuted
transitively by $Q$, since $L=KQ$ is irreducible. In particular
$t$ is a power of $p$. If $t=1$, write $V=W^{\oplus r}$ with $r\ge2$. Faithfulness on $W$
gives $|K|<q^{2(n/r)^2}\le q^{n^2/2}$.
For $t>1$ each component has dimension $n/t$ and the
lift of $K$ embeds in the product of their linear groups.
This gives $|K|<q^{n^2/t}$ in the linear case.
In the unitary case, Hermitian duality pairs the isotypic
components and commutes with the transitive action of $Q$.
This involutive permutation of an odd set has a fixed point,
hence fixes every component. Thus each is nondegenerate and
$|K|\le|\GU_{n/t}(q)|^t\le(3/2)^tq^{n^2/t}<q^{n^2/2}$.
The last inequality uses $n\ge6$ for $t=3$, and
$n\ge t$, $2^{t/2-1}>3/2$ for $t\ge5$.
\end{proof}

\subsection{Split primes in linear and unitary groups}
For $S=S_n^\eta(q)$ we call an odd prime $p\mid q-\eta$ split.
For the base-$p$ expansion $a=\sum_i a_ip^i$ put
$B(a)=\sum_i a_i$ and $\Gamma(a)=(p-1)^{\sum_i ia_i}\prod_i a_i!$.

\begin{lemma}\label{lem:u10-normalizer}
Let $n\ge4$, $p\mid q-\eta$, $P\in\Syl_p(S)$,
$s=(q-\eta)_{p'}$ and $d=(n,q-\eta)$. Then
\begin{equation}\label{eq:split-normalizer}
 |N_S(P)|_{p'}=\frac{s^{B(n)-1}\Gamma(n)}{d_{p'}},
 \qquad \nu_p(S)=\nu_p(\mathcal L_n^\eta(q)).
\end{equation}
For $a\ge p$ we have $B(a)\le(a+1)/2$ and
$\Gamma(a)\le(p-1)^{a/2}$.
\end{lemma}
\begin{proof}
Put $I=\mathcal L_n^\eta(q)$, let $J$ be the special group,
and write $r=(q-\eta)_p=p^\alpha$. Choose an orthonormal basis in the
unitary case. Take $U=C_r^n\rtimes W\in\Syl_p(I)$ with
$W\in\Syl_p(S_n)$. Since $p$ is odd, $W$ consists of even
permutations. Thus $R=U\cap J=D_0\rtimes W$ where $D_0$
is the determinant-one subgroup of $C_r^n$.
We prove directly the normalizer identity used here
(cf.~\cite{V20}).

We first show that $D_0$ is characteristic in $R$. If an abelian subgroup
has nontrivial image $Y$ in $W$, let $c$ be the number of
$Y$-orbits of lengths $l_1,\ldots,l_c$. Its order is at most
\[
 |C_{D_0}(Y)|\,|Y|
 \le r^{c-1}\gcd(r,l_1,\ldots,l_c)\,p^{(n-c)/(p-1)} .
\]
Indeed invariant diagonal entries are constant on each orbit,
and the product condition has exponents $l_i$. The permutation
bound follows as in Lemma~\ref{lem:wreath-normalizer}.
If $Y$ has a fixed point the gcd is one, giving a strict
bound below $r^{n-1}$. Otherwise $n-c\ge4$, since all
$l_i$ are divisible by $p$ and $n\ge4$. Then
$(n-c)(\alpha-1/(p-1))>\alpha$, giving the same conclusion.
Thus $D_0$ is the unique abelian subgroup of maximum order.

Its coordinate characters are pairwise distinct, as one
can vary two entries inversely while leaving a third fixed.
Consequently $N_I(R)$ is monomial. Such an element normalizes
$R$ precisely when its permutation part normalizes $W$ and
the ratios of its diagonal entries on each $W$-orbit belong
to $C_r$. Indeed, conjugating a permutation introduces a
diagonal factor of determinant one. These are also the
conditions for normalizing $U$. Conversely $N_I(U)$ normalizes
$U\cap J$, so $N_I(R)=N_I(U)$.

By \eqref{eq:uniform-block-normalizer}, $|N_I(U)|_{p'}=
s^{B(n)}\Gamma(n)$. The determinant on $N_I(U)$ is onto.
Single-coordinate $p$-elements give its $p$-part, and a
constant scalar on one $W$-orbit of $p$-power length gives
all its $p'$-part. Thus $[J:N_J(R)]=[I:N_I(U)]$ and passage
to $J$ divides the $p'$-part of the normalizer by $s$.
The preimage of $P$ in $J$ may be taken to be $RZ(J)$, whose
unique Sylow $p$-subgroup is $R$. Central projection therefore
divides the $p'$-part by $d_{p'}$, even when $p\mid d$.

Write $a=pu+a_0$, $u\ge1$. Then $B(a)\le u+a_0\le(a+1)/2$
since $a_0\le p-1$. For $p=3$, the $i$th digit contributes
$ia_i+\mathbf1_{\{a_i=2\}}\le3^ia_i/2$ to $\log_2\Gamma(a)$.
For $p\ge5$ put $m=p-1$. Since $j!\le m^{j-1}$ for $1\le j\le m$,
each nonzero digit contributes at most $(i+1)a_i-1$ to
$\log_m\Gamma(a)$. Relative to $p^ia_i/2$, the units digit has
excess at most $(p-3)/2$, while each nonzero higher digit saves
at least $p/2-1$, since $p^i/2-i-1\ge p/2-2$.
\end{proof}

The full normalizer is monomial and hence has order at
most $n!(q-\eta)^n$.
By \eqref{eq:linear-order}, this gives
\begin{equation}\label{eq:split-count}
 \nu_p(S)>
 \frac{q^{n(n-1)}}{n!}
 \begin{cases}
  1,&\eta=1,\\
  (1+1/q)^{-n},&\eta=-1.
 \end{cases}
\end{equation}
In the linear case use $q^i-1\ge q^{i-1}(q-1)$,
strictly for $i>1$. In the unitary case pair factors $2j-1,2j$
of $\prod_{i=1}^n(1-(-q)^{-i})$ to get the lower bound one.
Pairing $2j,2j+1$ instead gives the upper bound $1+1/q$.

\begin{lemma}\label{lem:split-reduction}
Suppose $n\ge4$ and $p\mid q-\eta$. In a minimal counterexample
$K$ is irreducible if $\eta=1$, and $H$ stabilizes no proper
nonzero subspace if $\eta=-1$ and $p\ge5$.
\end{lemma}
\begin{proof}
We begin with the linear case. If $K$ stabilizes a $k$-space with $0<k<n$, we use its full
stabilizer in $S$ in \eqref{eq:transfer}. Its index $I$ is a Gaussian binomial coefficient and exceeds $q^{k(n-k)}\ge q^{n-1}$.
Lifting the exponent gives $I_p=\binom nk_p\le n$, since
the number of carries in $k+(n-k)$ in base $p$ is at most
$\lfloor\log_p n\rfloor$. For $n<p$ we have $I_p=1$ and
\eqref{num}--\eqref{eq:transfer} give
$\rho_p(H,G)<n!/p^{n-1}\le24/125$ since $p\ge n+1$ and
$n!/(n+1)^{n-1}$ decreases with $n$.
For $n\ge p$, use $s\le(q-1)/p$, $B(n)-1\le(n-1)/2$
and $I_{p'}=I/I_p$ in \eqref{eq:split-normalizer} to get
\[
 \rho_p(H,G)<\frac{n(p-1)^{n/2}}{(pq)^{(n-1)/2}}
 \le \frac{n\sqrt{p-1}}{(p+1)^{(n-1)/2}}.
\]
At three the first expression is at most
$4\sqrt{2}/6^{3/2}<2/5$ since $q\ge4$ and it decreases
with $n$. For $p\ge5$ use the last bound, decreasing in $n$
and $p$ for $n,p\ge5$, to get at most $10/36$.

Let $S=\PSU_n(q)$, $p\ge5$. For a nondegenerate stabilizer the
index $I$ is at least $(1+1/q)^{-2}q^{2k(n-k)}$ and has
$I_p=\binom nk_p$. This follows from the order products, since
$1\le|\GU_j(q)|/q^{j^2}\le1+1/q$. Here $q\ge p-1$. Directly, for $n<p$ use
$(5/4)^2(5/16)^{n-1}n!/p^{n-1}$, and for $n\ge p$ use
$(5/4)^2 n\sqrt{p-1}\big((q+1)(p-1)/(p q^4)\big)^{(n-1)/2}$.
Both are below $1/4$ since $q\ge4$ and the second is bounded by
$(5/4)^2 n^{3/2}(5/256)^{(n-1)/2}$.

Suppose $H$ stabilizes a totally isotropic $k$-space $W$.
We embed $Q$ in a Sylow subgroup of the stabilizer of $W$
in the full projective semilinear unitary group. Write $q=r^f$,
$r$ prime, and $q_0=r^{f/f_p}$. In a hyperbolic basis for
$W\oplus W^*$ with an orthonormal basis on its complement,
the Levi factors before projectivizing are $\GL_k(q^2)$ and
$\GU_{n-2k}(q)$. Their Sylow subgroups are generated by
diagonal $p$-elements and Sylow subgroups of the permutation
groups on the respective coordinates. This follows from
$p\mid q+1$ and the order products. The unipotent radical
is $p'$. Projecting these Sylow subgroups and adjoining the
$q_0^2$-power field automorphism gives a Sylow subgroup of
the full stabilizer, since this automorphism preserves the chosen
Sylow subgroups and has order $f_p$, the full field $p$-part.

On a hyperbolic pair each diagonal element of $p$-power
order acts by $(\lambda,\lambda^{-q})=(\lambda,\lambda)$.
Thus the copy of $\SU_2(q_0)$ acting by the same matrix on
each of the $k$ pairs and trivially on the complement centralizes this
Sylow subgroup. The map to $S$ has kernel of order at most
two. Hence the image has nonnormal Sylow $p$-subgroups since $q_0\equiv q\pmod p$,
$p\mid q_0+1$ and $q_0\ge4$. The full stabilizer normalizes $S$.
By Sylow conjugacy in that stabilizer a conjugate of this image
therefore lies in $C_S(Q)$, contradicting Lemma~\ref{lem:incidence}. The argument applies to every outer image
of $G$. A degenerate subspace reduces to its radical.
\end{proof}
\begin{theorem}\label{thm:split-large}
Suppose $p\mid q-\eta$. The counterexample of Proposition~\ref{reduce} is impossible
for $\PSL_n(q)$ with $n\ge7$, and for $\PSU_n(q)$
with $n\ge6$ and $p\ge5$.
\end{theorem}
\begin{proof}
By \eqref{eq:transfer} and Lemmas~\ref{lem:uniform-semilinear}
and~\ref{lem:split-reduction}, it remains to consider
$|K|<q^{n^2/2}$ or $K$ in an irreducible maximal subgroup.
In both cases we combine Lemma~\ref{lem:linear-orders} with
\eqref{eq:split-count}. For the linear groups $p+1\le q$ and
$q\ge4$, so $(p+1)\rho_p(H,G)<4nn!q^{1-n(n-3)/2}
\le141120/4^{13}<1$ by monotonicity for $n\ge7$.
In the unitary case $q\ge4$ and
$\rho_p(H,G)<A_n=2n!(5/4)^n4^{-n(n-3)/2}$.
Here $A_6=703125/33554432<1/4$ and
$A_{n+1}/A_n=(5/4)(n+1)4^{-(n-1)}<1$.
\end{proof}

\subsection{The unitary groups at three}
We now treat the unitary case left open by Theorem~\ref{thm:split-large}. Suppose that $3\mid q+1$ and $n\ge6$. Starting with the full Sylow order,
we impose the determinant-one condition and factor out the centre. Then
\eqref{eq:split-normalizer} gives
\[
 |N_S(R)|=\frac{(q+1)_3^{n-1}s^{B(n)-1}(n!)_3\Gamma(n)}{d}
 \le(q+1)^{n-1}3^{(n-1)/2}2^{n/2},
 \qquad s=(q+1)_{3'},\quad d=(n,q+1).
\]
For a totally isotropic $k$-space the stabilizer index is
\begin{equation}\label{eq:unitary-par-index}
 I=\frac{|\GU_n(q)|}
 {q^{k(2n-3k)}|\GL_k(q^2)||\GU_{n-2k}(q)|}
 >q^{k(2n-3k)}\ge q^{2n-3}.
\end{equation}
Indeed the determinant on the full stabilizer is onto.
The first inequality follows on cancelling the powers of $q$.
The last $2k$ unitary factors include $k$ odd factors greater
than one after normalization, and their $k$ even factors
dominate $\prod_{j=1}^k(1-q^{-2j})$. The last inequality
follows by concavity at $k=1,n/2$, since $n\ge6$.

Suppose $q\ge5$. A nondegenerate stabilizer has index at least
$(1+1/q)^{-2}q^{2n-2}>q^{2n-3}$. An irreducible maximal
subgroup has index greater than $q^{n(n-1)/2}/(2n(q+1))$
by Lemma~\ref{lem:linear-orders} and
$|S|\ge q^{n^2}/(n(q+1))$. This exceeds $q^{2n-3}$, since
$q^{(n-2)(n-3)/2}>2n(q+1)$ from $n=6$ onwards.
These cases exhaust the maximal subgroups, by taking the
radical in the degenerate case. Hence \eqref{eq:transfer}
bounds the ratio by
\[
 \frac{(q+1)^{n-1}3^{(n-1)/2}2^{n/2}}{q^{2n-3}}
 \le\frac{6^5\,3^{5/2}\,2^3}{5^9}<\frac12 .
\]
The expression decreases with $q$ and its successive ratio
in $n$ is $\sqrt6(q+1)/q^2<1$.

Let $q=2$. For an irreducible cover and $n\ge7$,
Lemma~\ref{lem:linear-orders} bounds the ratio by
$2\cdot3^n(n!)_3\Gamma(n)2^{-n(n-1)/2}$.
At seven use $(7!)_3\Gamma(7)=72$, giving less than $1/6$.
For $n\ge8$ replace this product by $3^{(n-1)/2}2^{n/2}$,
giving a decreasing bound below $1/10$. For $n=6$ we give the complete order check below.

For nondegenerate and totally isotropic $k$-spaces respectively
the index $I=[S:M]$ satisfies
\[
 \begin{cases}
 I_3=\binom nk_3,\quad I\ge(4/9)2^{2k(n-k)},\\
 I_3=3^k(n!)_3/((k!)_3((n-2k)!)_3),\quad
 I>2^{k(2n-3k)} .
 \end{cases}
\]
We use \eqref{eq:unitary-par-index} and the Levi factors $\GU_k(2)\times\GU_{n-k}(2)$
and $\GL_k(4)\times\GU_{n-2k}(2)$, respectively, with common
determinant and central factors cancelled. Now
$\rho_3(H,G)\le\Gamma(n)I_3/I$. For nondegenerate subspaces this
is at most $(9/4)n2^{2-3n/2}<1/4$.
For parabolics it is at most
$6^{n/2}3^k2^{-k(2n-3k)}$, using $\Gamma(n)\le2^{n/2}$
and $(n!)_3\le3^{n/2}$. For $n\ge10$ convexity of its
logarithm reduces to $k=1,n/2$, giving
$24(3/8)^{n/2}$ and $18^{n/2}2^{-n^2/4}$, both decreasing
and below $1/3$.
For $7\le n\le9$ the exact indices in
\eqref{eq:unitary-par-index} give maxima of $\Gamma(n)I_3/I$
equal to $8/301,16/473,4/1615$ respectively.

For $S=\PSU_6(2)$, \eqref{eq:split-normalizer} gives
$|N_S(R)|=5832$ and $V=\nu_3(S)=1576960$.
In the order of the sixteen maximal classes in
\cite[record \texttt{U6(2)}]{CTbl}, the $3'$-parts are
\[
\begin{array}{c|rrrrrr}
\text{Class}&1&2&3&4\text{--}6&7&8\text{--}10\\
 |M|_{3'}&56320&163840&1146880&8960&163840&17920\\ \hline
\text{Class}&11\text{--}13&14&15&16&&\\
 |M|_{3'}&49280&640&128&4480&&
\end{array}
\]
Only $M=P_3$ gives $|M|_{3'}/V>4/7$. Write
$M=U:\PSL_3(4)$, $U\cong C_2^9$. Then $|M|_{3'}=(8/11)V$.
If $|K|_{3'}<|M|_{3'}$, divisibility improves the bound to
$4/11$. Otherwise $[M:K]$ is a power of three, so $[U:U\cap K]$ divides this index and $U\le K$. Since $\PSL_3(4)$ has $3$-part nine and minimum
proper index twenty-one \cite{CTL34}, it has no proper
subgroup of $3$-power index. Hence $K=M$.
Now $Q$ normalizes $U=O_2(M)$. In the Hermitian model the
elements of $U$
are $\left(\begin{smallmatrix}I_3&B\\0&I_3\end{smallmatrix}\right)$,
$B=B^{(2)\mathsf T}$, and $B=I_3$ shows that their common
fixed space is exactly the isotropic three-space $W$.
Thus $Q$ stabilizes $W$, also projectively since unipotent
lifting is unique. The outer $3$-part is diagonal,
so $X=S$ or $\operatorname{PGU}_6(2)$. For $Y=X_W$, $Y\cap S=M$ and $Y/U=\PSL_3(4)$ or $\PGL_3(4)$.
In fact the full Levi group is $\GL_3(4)$, acting on $W$ by $g$
and on its paired space by the inverse Hermitian transpose.
The resulting determinant is $(\det g)^{-1}$. Thus the special
condition imposes $\det g=1$, and projectivizing removes
the scalar subgroup of order three in either case.

We compute both counts. Let $T\in\Syl_3(Y)$, and take
$\bar T=TU/U$ generated by the diagonal three-part and a
three-cycle in the relevant projective group. A lift of
an element normalizing $\bar T$ sends $T$ to a Sylow subgroup of
$UT$. Conjugacy by an element of $U$ therefore gives a
surjection $N_Y(T)\to N_{Y/U}(\bar T)$ with kernel
$N_U(T)=C_U(T)$, since $U\cap T=1$.
Writing $g^*=g^{(2)\mathsf T}$, the action on $U$ is
$B\mapsto gBg^*$. Already the determinant-one diagonal group
forces all off-diagonal entries of a fixed $B$ to vanish.
The three-cycle makes its diagonal constant, so the fixed
matrices are $0,I_3$. Consequently
\[
 \nu_3(Y)=2^8\nu_3(Y/U).
\]
In $\PSL_3(4)$ the normalizer has order $72$ \cite{CTL34},
also proved directly in Proposition~\ref{thm:dim-three}.
In $\PGL_3(4)$ its order is $3^3\cdot6/3=54$ by
\eqref{eq:uniform-block-normalizer} in $\GL_3(4)$ and central
projection. In particular a transposition survives in each
normalizer. Since $H\le Y<X$, maximality gives $H=Y$.
Both possible ambient groups have Sylow number $V$ by
\eqref{eq:split-normalizer} and central projection. Thus
\[
\begin{array}{c|rrr}
 X&\nu_3(Y/U)&\nu_3(Y)&\rho_3(Y,X)\\\hline
 \PSU_6(2)&280&71680&1/22\\
 \operatorname{PGU}_6(2)&1120&286720&2/11
\end{array}
\]
and both values are below $4/7$.

\subsection{Nonsplit primes in linear and unitary groups}
Let $p\nmid q$, $e=\ord_p(\eta q)>1$, $n=em+c$ and $0\le c<e$.
Since the diagonal and graph quotients have $p'$-order, after
diagonal conjugation we may write $X=S\rtimes A$, where $A$ is
a field group and $q=q_0^{|A|}$. We allow $A=1$.

\begin{lemma}\label{lem:nonsplit-reduction}
Let $S=S_n^\eta(q)$ with $n\ge4$, $m\ge2$ and $S\ne\PSL_4(2)$.
If $L$ stabilizes a proper nonzero subspace, then
$\rho_p(H,G)\le1/(p+1)$.
\end{lemma}
\begin{proof}
By Lemma~\ref{lem:incidence} it suffices to bound $\rho_p(Y,X)$
for a full subspace stabilizer $Y$ containing $L$.
Indeed $X=SL=SY$ since $X=SQ$. Thus $[X:Y]=[S:Y\cap S]$
and every $T\in\Syl_p(Y)$ maps onto $X/S$. Consequently
$X=ST$ and $Y=(Y\cap S)T$, as required for
Proposition~\ref{prop:transfer}. Theorem~\ref{thm:uniform-subspace} leaves linear dimension four
and the exceptional linear case below. In dimension four $e=m=2$.
A two-space stabilizer contains a Sylow subgroup of $X$, so
the stronger bound of Theorem~\ref{thm:full} applies since
$X$ is generated by $p$-elements and its only possible nonabelian
simple quotient is $\PSL_4(q)$ with $q>2$. For a line or hyperplane the two
residual lines support a copy of $\SL_2(q_0)$ centralizing a
standard Sylow subgroup of $Y$, including its field part. Since
$p\mid q_0+1$, Lemma~\ref{lem:incidence} applies unless $q_0=2$.

We are left with the linear case in which $p=3$, $e=q_0=2$
and both Levi dimensions are odd. Write $n=2m$ and denote the Levi dimensions by
$j=2m_1+1$ and
$n-j=2m_2+1$, with $m_1+m_2=m-1$.
Write $m=\sum b_i3^i$, $h=\sum b_i$, and put $D_m=2^{h+\sum ib_i}\prod_i b_i!,\qquad \tau=v_3(m!)-v_3(m_1!)-v_3(m_2!)$. We have $3^\tau\le m$. Indeed,
$\tau=v_3(m)+v_3\binom{m-1}{m_1}$, and the trailing $v_3(m)$
digits of $m-1$ are all two. Subtraction of $m_1$ from $m-1$
therefore requires at most $\lfloor\log_3m\rfloor-v_3(m)$ borrows. By Lemma~\ref{lem:u10-normalizer} at $p=3$,
$D_m=2^{B(m)}\Gamma(m)\le 2^{m+1/2}\le2^{5m/4}$ for $m\ge3$.

Suppose $A\ne1$, so $q\ge8$, and first take $m\ge3$.
Put $r=(q+1)_3$. For the standard
field-compatible Sylow subgroup $U$ of $X$, \eqref{eq:uniform-field-normalizer}
with $t_0=2^2-1=3$ gives
$|N_S(U)|\le r^m(m!)_3D_m$. Since
$|Y\cap S|_3=r^{m-1}(m_1!)_3(m_2!)_3$ and $[X:Y]>q^{2m-1}$, the bound in
\eqref{eq:transfer} with $[S:Y\cap S]$ in place of $\mu(S)$ gives
\[
 \rho_3(Y,X)<\frac{r3^\tau D_m}{q^{2m-1}}
 \le\frac98m2^{5m/4}8^{-2m+2}=72m2^{-19m/4}<\frac14.
\]
The last bound holds for $m\ge3$. At $m=2$ use
$D_2=8$, $\tau=0$ and $[X:Y]=(q+1)(q^2+1)$, giving
$8r/[(q+1)(q^2+1)]\le8/65<1/4$.
If $A=1$, then $q=2$ and $m\ge3$, since $\PSL_4(2)$ was
excluded. At $m=3$, the Levi Sylow subgroup has
two occupied torus blocks and one free two-space. An ambient
three-cycle merges the three blocks. The Weyl involution on the free block centralizes the chosen
Levi Sylow subgroup and changes the ambient Sylow extension
because its conjugate acquires nontrivial coordinates modulo
the three tori, exactly as in Lemma~\ref{lem:uniform-block-mixing}.
Hence Lemma~\ref{lem:incidence} gives $1/4$.
For $m\ge4$, \eqref{eq:transfer} with the actual subspace index
in place of the minimum index gives $\rho_3(Y,S)\le\frac{3^{1+\tau}D_m}{4^m-1}$. At $m=4,5$, line indices give $8/85,32/341$. The other odd
$j$ have index greater than $2^{3(2m-3)}$ and give
$72/2^{15},288/2^{21}$. For $6\le m\le9$, substitution with
$\tau\le\lfloor\log_3m\rfloor$ gives at most $32/455$.
For $m\ge10$, the bound is at most
$3m2^{-3m/4}/(1-4^{-m})<1/4$, decreasing from $m=10$.
\end{proof}

\subsection{Irreducible covers in the nonsplit case}
Let $n\ge6$. By Lemma~\ref{thm:cyclic-AS}, $m\ge2$,
since a single block would give a cyclic Sylow subgroup. Put $t=em$.
Then $t\ge6$, since $t=4$ forces $e=2$ and $n\le5$.
By \eqref{eq:transfer} and Lemmas~\ref{lem:nonsplit-reduction}
and~\ref{lem:uniform-semilinear}, we may assume
$|K|<q^{n^2/2}$ or $K$ lies in an irreducible maximal subgroup.
Lemma~\ref{lem:linear-orders} gives
$|K|<4nq^{n(n+1)/2}$ in the linear case and
$|K|<2q^{n(n+1)/2}$ in the unitary case. In the unitary exception $(n,q)=(6,2)$ we would need
$e=2$ or $3$, both impossible as checked below.

By Lemma~\ref{lem:uniform-block-normalizer}, the normalizer
in the full group has order at most
$|\mathcal L_c^\eta(q)|m!e^m(q^e-\eta^e)^m$.
Indeed $(m!)_p\Gamma(m)\le m!$ by the permutation normalizer,
and the determinant and scalar
factors cancel in the Sylow index. Put $\delta=1$ if $\eta^e=1$
and $\delta=1+2^{-e}$ otherwise. Since
$q^{j^2}/4<|\GL_j(q)|\le q^{j^2}$ and
$q^{j^2}\le|\GU_j(q)|\le(3/2)q^{j^2}$, we obtain
\begin{equation}\label{eq:linear-low-count}
 \rho_p(H,G)<m!e^m\delta^m q^{-n(n-1)/2+c^2+t}
 \begin{cases}16n,&\eta=1,\\3,&\eta=-1.\end{cases}
\end{equation}
For fixed $e,m$ the bound decreases with $c$, since the
successive ratio is at most $(n+1)q^{c-t+1}/n<1$.

Suppose $t\ge8$. By induction, $m!\le m^m/2^{m-1}$, since
$(1+1/m)^m\ge2$. Hence $m!e^m\delta^m\le2(t/2)^{t/2}$.
Indeed $m\le t/2$, and when $\delta>1$ we have $m\le t/3$
and $\delta^2\le(9/8)^2<t/2$.
Now $p+1\le q^e$ if $\eta^e=1$ and
$p+1\le q^e+2\le5q^e/4$ otherwise. Using $c=0$ and $e\le t/2$
in \eqref{eq:linear-low-count} gives
\[
 (p+1)\rho_p(H,G)<32t(t/2)^{t/2}2^{-t(t-4)/2}
 \le32t\,2^{-t(t-4)/4}\le1.
\]
Here $t/2\le2^{(t-4)/2}$, and the last sequence starts at one
and has successive ratio $(t+1)2^{-(2t-3)/4}/t<1$.

The only remaining value is $t=6$, since $t=em$ is composite.
Then $(e,m)=(2,3)$ or $(3,2)$.
If $q\ge3$, \eqref{eq:linear-low-count} gives at most
$4608/3^9<1/4$ for either sign. This suffices also when
$m\ge p$, since then $p=3$. For $q=2$ only the linear case
occurs, since order two for $-2$ would require $-2\equiv-1\pmod p$,
and order three would require $p\mid9$, whereas $\ord_3(-2)=1$. If $c>0$, put $c=1$
and use $m!e^m\le48$ to get $\rho_p(H,G)<16\cdot7\cdot48/2^{14}=21/64$.
At $(n,q)=(6,2)$ the five parabolic classes are reducible
and the other four classes have orders $1451520,362880,56448,10584$
\cite[record \texttt{L6(2)}]{CTbl}. The normalizer orders at three and seven are
$3^3\cdot 3\cdot 2^2=324$ and $2(3\cdot7)^2=882$
by \eqref{eq:uniform-block-normalizer}. Thus $\nu_3(S)=62218240$
and $\nu_7(S)=22855680$, so both ratios are below $1/8$. The alternative $|K|<2^{18}$ is smaller.

\section{Symplectic and orthogonal groups in cross characteristic}\label{app:formed}
Let $S$ have type $B_m,C_m$ with $m\ge3$ or $D_m^\epsilon$
with $m\ge4$. In type $B$ we take $q$ odd. We leave $D_4^\epsilon$
at three and five to Section~\ref{sec:small}. Suppose $p\nmid q$.
In the notation of Lemma~\ref{lem:uniform-block-normalizer}
write $m=k\ell+s$ with $k$ active blocks. By
Lemma~\ref{thm:cyclic-AS} we may assume $k\ge2$.
Since $X/S$ is a $p$-group, its image modulo diagonal
automorphisms is a field group. Indeed, the only odd graph
possibility is triality at three, already set aside. The diagonal
group has $2$-power order. As in the proof of
Lemma~\ref{thm:cyclic-AS}, Schur--Zassenhaus permits
inner-diagonal conjugation so that $X=S\rtimes A$ with $A$
the standard field group of order $[X:S]$. In the minus type
we take the same twist over the fixed field, since $|A|$ is odd.

Suppose $p\nmid|K|$. Then $\nu_p(H)=1$ if $X=S$,
so $X>S$ and $Q$ is a complement to $S$. By
Lemma~\ref{lem:finite-lang-descent} in the adjoint group, we
may conjugate $Q$ to $A$.
If $q=t^{|X:S|}$, the same-type group over $t$ has order
divisible by $p$, since $q\equiv t\pmod p$ and the diagonal
indices are powers of two. The extension degree is odd, so
the orthogonal sign is unchanged. In these ranks the corresponding
simple group embeds in $C_S(Q)$ and has nonnormal Sylow
$p$-subgroups. This contradicts
Lemma~\ref{lem:incidence}. Thus $|K|_p\ge p$.

\subsection{The case \texorpdfstring{$p=3$ and $q>2$}{p = 3 and q > 2}}
Here $\ell=1$. Put $r=(q-\delta)_3$, $D=2(q-\delta)/r$,
$k=\sum b_i3^i$ and
\[
 f_i=(r/q^2)^{3^i}D\,2^i3^{(3^i-1)/2},\qquad
 F(k)=\prod_i f_i^{b_i}b_i! .
\]
The active part of the full normalizer has order $q^{2k}F(k)$
by Lemma~\ref{lem:uniform-block-normalizer} and
$(k!)_3=3^{(k-\sum b_i)/2}$. For $q\ge4$ the minimum indices
\cite[Theorem 2]{Maz}, \cite{VM,BBEJ} are
\[
 \begin{array}{ll}
 (q^{2m}-1)/(q-1)>q^{2m-1}&(B,C),\\
 (q^m-\epsilon)(q^{m-1}+\epsilon)/(q-1)>q^{2m-2}&(D^\epsilon).
 \end{array}
\]
For the second inequality the smaller numerator exceeds
$(q-1)q^{2m-2}$ by $q^{2m-2}-(q-1)q^{m-1}-1>0$.
Passing from
the full orthogonal group to the socle divides the normalizer by
at least two, by the Frattini argument and central projection.
This absorbs the inactive line in type $B$. In type $D$ a
possible inactive plane contributes at most $2(q+1)\le q^2$.
Hence \eqref{eq:transfer} gives
\[
 \rho_3(H,G)\le qF(k)/3\quad(B,C),\qquad
 \rho_3(H,G)\le q^2F(k)/6\quad(D).
\]
We have $k\ge3$, $f_0\le2(q+1)/q^2$, $2f_0^2<1$ and
$f_1=12r^2(q-\delta)/q^6<1/2$. Since
$f_{i+1}/f_i^3=6/(4^iD^2)<1$ for $i\ge1$, each nonzero higher
digit contributes at most $f_1$ and $F(k)\le f_1$.
For $q=4,5,7$ we have $r=3$, and the larger estimate
$q^2f_1/6$ is $27/128$, $108/625$ or $108/2401$, respectively.
For $q\ge8$ both are at most
$2(q+1)^3/q^4\le1458/4096<4/7$. This argument uses
$N_S(U)\le N_S(R)$, so it also covers the field extensions.

\subsection{The case \texorpdfstring{$p=3$ and $q=2$}{p = 3 and q = 2}}
Over the binary field we have $G=S$, since the outer automorphism groups of the
socles under consideration have $2$-power order. We work in the full symplectic
or orthogonal group, of order $W_m^\epsilon$ with $\epsilon=0$
in symplectic type. Passage to the socle preserves Sylow numbers, also for the
intersection of a stabilizer with the socle. Put
\[
 \begin{aligned}
 W_m^0&=2^{m^2}\prod_{i=1}^{m}(4^i-1),&
 W_m^\pm&=2^{m(m-1)+1}(2^m\mp1)\prod_{i=1}^{m-1}(4^i-1),\\
 A(j)&=3^j(j!)_3\,2^{\sum_i(i+1)b_i}\prod_i b_i!
       &&(j=\textstyle\sum_i b_i3^i).
 \end{aligned}
\]
Set $W_0^0=W_0^+=N_0^0=N_0^+=A(0)=1$. By Lemma~\ref{lem:uniform-block-normalizer}
the normalizer order $N_m^\epsilon$ is $A(m)$ for $\epsilon=0$
or $(-1)^m$, and $2A(m-1)$ otherwise. In $\GL_j(2)$ it is
$A(\lfloor j/2\rfloor)$. For $j\ge1$, let $v=v_3(j)$, so $j-1$
ends in $v$ ternary twos, preceded by a digit $b\in\{0,1\}$
(allowing leading zeros). Incrementing that digit and clearing
the trailing twos gives
\[
 A(j)/A(j-1)=6(b+1)3^v/2^{v^2+v}\le12 .
\]
In particular $N_m^\epsilon\le12^m$ and
$N_m^\epsilon/N_{m-j}^\alpha\le6\cdot12^j$ for $1\le j\le m$
and any allowed remainder of the same family. Indeed, if the
denominator is $2A(m-j-1)$, the largest bound needed is
$12^{j+1}/2$. Otherwise $12^j$ suffices, in particular in
symplectic type.

For the stabilizer of a totally isotropic $j$-space in symplectic
type or a totally singular $j$-space in orthogonal type put
$u=j(4m-3j\pm1)/2$, with the plus sign for symplectic groups.
For the stabilized space $V_j$, the action of the full
stabilizer on $V_j$ and $V_j^\perp/V_j$ has a kernel of
order $2^u$ and image $\GL_j(2)\times I_{m-j}^\epsilon$
\cite[Section 4.1]{KL}, where $I_{m-j}^\epsilon$ has order
$W_{m-j}^\epsilon$. This includes $j=m$ in plus type. The
normalizer of a Sylow three-subgroup maps onto the corresponding
normalizer in the Levi quotient. Indeed a lift of a normalizing
element carries the Sylow subgroup into the preimage of its
image, where the two Sylow subgroups are conjugate by an
element of the kernel. Thus the ratio
is at most
\begin{equation}\label{binpar}
 \frac{2^u|\GL_j(2)|W_{m-j}^\epsilon N_m^\epsilon}
      {A(\lfloor j/2\rfloor)N_{m-j}^\epsilon W_m^\epsilon}
 \le18\cdot12^j2^{-u}.
\end{equation}
Indeed the normalized orders $W_m^\epsilon/2^{2m^2\pm m}$ lie
between $2/3$ and $1$ in symplectic type and between $1$ and $3$
in orthogonal type for $m\ge5$, with upper bound three also in
smaller orthogonal ranks. These bounds follow by using
$\prod_{i=1}^m(1-4^{-i})\ge1-\sum_{i=1}^m4^{-i}>2/3$.
The identity $2u+j^2+2(m-j)^2\pm(m-j)=2m^2\pm m$ then
gives the last inequality in \eqref{binpar}.
For $m\ge10$ the right hand side has
convex logarithm in $j$ and is below $1/4$ at $1,m$, using the
smaller exponent $j(4m-3j-1)/2$. At $m=10$ the two
bounds are $216/2^{18}$ and $18\cdot12^{10}/2^{45}$, and
both decrease thereafter. For smaller ranks direct
substitution on $1\le j\le m$ (omit $j=m$ for minus type) gives
\[
\begin{array}{c|ccc}
 \epsilon &0&+&-\\\hline
 m&3,\ldots,9&5,\ldots,9&5,\ldots,9\\
 \max\text{ of the fraction in \eqref{binpar}}&2/5&2/77&4/55\\
 (m,j)&(3,3)&(6,1)&(5,1).
\end{array}
\]
For a nondegenerate $2j$-space, $j\le m/2$, multiply the Sylow
counts of the two factors. An interchange leaves the count
unchanged. The same estimates give $(3/2)12^j2^{-4j(m-j)}$
in symplectic type and $54\cdot12^j2^{-4j(m-j)}$ in orthogonal
type. Both have convex logarithm in $j$. At $j=1$ and $j=m/2$
the estimates decrease with $m$ and are below $1/4$ already at
$m=3$ in symplectic type and $m=5$ in orthogonal type.
For a nonsingular line in orthogonal type we may bound the
Sylow number of its stabilizer by that of $\Sp_{2m-2}(2)$,
as in the argument preceding Lemma~\ref{lem:uniform-missing-plane}.
Since $W_m^\epsilon/W_{m-1}^0=
2^m(2^m-\epsilon)$, its ratio is at most
$12/[2^m(2^m-1)]$ by the increment bound.
Other degenerate spaces reduce to the polar radical or its
singular hyperplane. Conversely, an orthogonal subgroup of
$\Sp_{2m}(2)$ has full Sylow order if $\epsilon=(-1)^m$, in which
case Theorem~\ref{thm:full} applies. For the other sign its ratio
is
\[
 \frac{A(m)}{2A(m-1)\,2^{m-1}(2^m+\epsilon)}
 \le\frac6{2^{m-1}(2^m-1)} .
\]

For $m\ge4$ in symplectic type and $m\ge5$ in orthogonal
type the remaining maximal subgroups satisfy
$|H|\le16\cdot2^{m^2+m}$ and $|H|\le16\cdot2^{m^2}$,
respectively. The order checks are given in
Section~\ref{sec:formed-large} below. As $3\mid |H|$, we have
$\nu_3(H)\le |H|/3$. Dividing by $W_m^\epsilon/N_m^\epsilon$
gives the respective upper bounds
\[
 8N_m^0/2^{m^2},\qquad
 16N_m^\epsilon/(3\cdot2^{m^2-m}).
\]
For $m\ge6$ substitute $12^m$ for $N_m^\epsilon$. Both
estimates then decrease and are below $1/50$ at six.
For $m=4,5$ use $A(4)=1944$ and $A(5)=23328$.
The largest symplectic bound is $243/1024$ at $m=4$ and
the largest orthogonal bound is $243/2048$ at $m=5$ of minus type.

For $\Sp_6(2)$, a nonlarge subgroup has order below $114$.
By \cite[Propositions 4.22, 4.28 and Table 6]{AB}, the
remaining large candidates are $G_2(2)\cong\PSU_3(3).2$,
$\Sp_2(8).3$, $\Sp_2(2)\wr S_3$, and the linear or unitary
decomposition types. Their $3'$-parts are bounded by
$448,56,16,112,16$, respectively, using the full linear or
unitary order times two for the last two. Since
$\nu_3(S)=1451520/324=4480$, this proves the binary case.

\subsection{Primes at least five}
Let $p\ge5$ and suppose first that $X>S$. By the field
reduction at the beginning of this section,
\[
 X=S\rtimes\langle\sigma\rangle,\qquad |\sigma|=a=p^b>1,\qquad q=t^a.
\]
We choose a convenient Sylow subgroup of $X$. There is no need
for the subgroup $Q$ to split over $K\cap Q$.

Since $q\equiv t\pmod p$, use the same $\ell,\delta$ and
$m=k\ell+s$ over both fields as in
Lemma~\ref{lem:uniform-block-normalizer}, writing $k$ for the
number of active blocks.
Odd extension degree preserves the orthogonal sign.
Let $r_0=(t^\ell-\delta)_p$, $u_0=(t^\ell-\delta)_{p'}$.
Lifting the exponent gives $r=(q^\ell-\delta)_p=ar_0$.
We choose the standard $\sigma$-stable Sylow subgroup
$P=C_r^k\rtimes W$ of $S$, where $W\in\Syl_p(S_k)$, and put
$U=P\rtimes\langle\sigma\rangle$. Write $k=\sum b_ip^i$ and
$h=\sum b_i$. Lemma~\ref{lem:uniform-block-normalizer} gives
\begin{equation}\label{eq:formed-field-normalizer}
 |N_S(U)|\le r^k p^{(k-h)/(p-1)}(2\ell u_0)^h
       \prod_i(p-1)^{ib_i}b_i!\,|\mathcal I(F_0)|,
\end{equation}
where $F_0$ is the inactive space over $t$. For the symplectic,
odd orthogonal and even orthogonal rows, respectively, one may use $|\mathcal I(F_0)|\le c\,t^d,\qquad (c,d)=(1,2s^2+s),\ (3,2s^2+s),\ (3,2s^2-s)$. This includes an inactive $2\ell$-space of sign $-\delta$. For $s=0$ the
inactive factor is one, except for the full orthogonal line group.

We have $\sum ib_i\le(k-h)/(p-1)$ since $p^i-1\ge i(p-1)$,
and $\prod b_i!\le(p-1)^h$. Using also $u_0^h\le u_0^k$, we get
\begin{equation}\label{eq:sp-outer-digit}
 |N_S(U)|\le c t^d[a(t^\ell+1)]^k
 [2\ell(p-1)]^h[p(p-1)]^{(k-h)/(p-1)}.
\end{equation}
Now $p(p-1)\le(p-1)^{p-1}$ and $2\ell\mid p-1$ by the
definition of $\ell$. Hence the last two factors in
\eqref{eq:sp-outer-digit} have product at most $(p-1)^{2k}$.
Since $p\mid t^\ell-\delta$, we have $t^\ell\ge p-1\ge4$.
For every $a\ge5$,
\[
 \tfrac54 a(a-1)^2\le4^{a-1},
\]
as $100<256$ at five and successive left-hand ratios are
at most $15/8$. Thus
\[
 a(p-1)^2(t^\ell+1)\le
 \tfrac54 a(a-1)^2t^\ell\le t^{a\ell}.
\]
Also $d\le s(2\ell+1)\le as$, including $s=\ell$ in even
orthogonal type. This proves $|N_S(U)|\le c q^m$.

Since $q\ge2^p$, the same minimum-index formulas as for
$q\ge4$ above give
\begin{equation}\label{o11:indices}
 \mu(S)>q^{2m-1}\quad\text{in types }B,C,\qquad
 \mu(S)>q^{2m-2}\quad\text{in type }D.
\end{equation}
By Proposition~\ref{prop:transfer},
\begin{equation}\label{o11:filter}
 \rho_p(H,G)\le\frac{|N_S(U)|}{\mu(S)|K|_p}.
\end{equation}
We obtain
\[
 \rho_p(H,G)\le\begin{cases}q^{1-m},&C_m,\\
 3q^{1-m},&B_m,\\3q^{2-m},&D_m,\end{cases}
 \qquad \rho_p(H,G)\le3\cdot2^{-2p}<\frac1{p+1}.
\]
Indeed, $q\ge2^p$, with $m\ge3$ in $B,C$ and $m\ge4$ in $D$.
The inequality $3(p+1)<2^{2p}$ holds at five and persists as $p$ increases.

We may therefore assume $G=S$, so $H=K$ is maximal.
Put $B_\ell=2\ell(q^\ell+1)$. By the block formula,
\begin{equation}\label{eq:nonlarge-block-bound}
 |N_S(R)|\le|\mathcal I(V_0)| B_\ell^k k!,
\end{equation}
since $(k!)_p\Gamma_p(k)$ is the order of a subgroup of
$S_k$ and $h(k)\le k$.
\begin{lemma}\label{lem:s12-small}
Let $S=\PSp_{2m}(q)$ with $m\ge3$, $p\ge5$, $p\nmid q$ and $k\ge2$.
If $H\le M<S$ and $|M|\le16q^{m^2+m}$,
then $\rho_p(H,S)\le1/(p+1)$.
\end{lemma}
\begin{proof}
If $p\nmid|M|$, then $\nu_p(H)=1$ and $\nu_p(S)\ge p+1$.
Otherwise
$|M|_{p'}\le |M|/p$. For $d=(2,q-1)$ and $P\in\Syl_p(S)$,
we have $|S|>q^{2m^2+m}/(2d)$ by the order product and
$|N_S(P)|\le d^{-1}q^{2s^2+s}B_\ell^k k!$ by
Lemma~\ref{lem:uniform-block-normalizer}. Thus \eqref{eq:transfer}
and $(p+1)/p\le6/5$ give
\begin{equation}\label{eq:sp-bound}
 (p+1)\rho_p(H,S)<40 B_\ell^k k!\,q^{-m^2+2s^2+s}.
\end{equation}
The bound decreases with $q$, since extracting $q^{k\ell}$
leaves exponent $-m^2+m+2s^2<0$ as $s\le m/3$.
Increasing $s$ by one multiplies it by $q^{-2k\ell+2s+2}<1$.
Increasing $k$ by one multiplies it by
$(k+1)B_\ell q^{-\ell(2m+\ell)}<1$ since $m\ge k\ell$
and $B_\ell\le3\ell q^\ell$.

For $\ell=1$, take $q\ge4$ and $(k,s)=(3,0)$. The upper bound
is at most $40\cdot10^3\cdot6/4^9<1$. For $\ell\ge2$, the bound at $(k,s,q)=(2,0,2)$ is at most
$720\ell^2 2^{-4\ell^2+2\ell}$, decreasing from $45/64$ at $\ell=2$.
\end{proof}

\begin{lemma}\label{lem:orth-order}
Let $S$ have type $B_m$ ($m\ge3$, $q$ odd) or $D_m^\epsilon$ ($m\ge4$),
with $p\ge5$, $p\nmid q$ and $k\ge2$.
Exclude even dimension
eight when $p=5$. If $H\le M<S$, $p\mid|M|$, and
$|M|\le16q^{m^2}$ in even dimension or $|M|\le16q^{m^2+m/2}$
in odd dimension, then $\rho_p(H,S)<1/(p+1)$.
\end{lemma}
\begin{proof}
We use the signed block parameters of Lemma~\ref{lem:uniform-block-normalizer},
writing $m=k\ell+s$ with $0\le s\le\ell$ in even dimension
and $0\le s<\ell$ in odd dimension. A single block gives a cyclic
Sylow subgroup, so $k\ge2$. If $F$ is the inactive space, put
$B_\ell=2\ell(q^\ell+1)$. As in \eqref{eq:sp-bound}, use $|M|_{p'}\le|M|/p$ in
\eqref{eq:transfer}. The normalizer estimate
\eqref{eq:nonlarge-block-bound} gives
\begin{equation}\label{eq:orth-scale}
 (p+1)\rho_p(H,S)\le
 \frac{p+1}{p}\frac{|M|}{|S|}|O(F)| B_\ell^k k!.
\end{equation}
The order formulas \cite{KL} give $|S|>q^{2m^2-m}/8$ and
$|O(F)|\le3q^{2s^2-s}$ in even dimension, with $|O(0)|=1$.
In odd dimension they give $|S|>q^{2m^2+m}/4$ and
$|O(F)|\le2q^{2s^2+s}$. Since $(p+1)/p\le6/5$, it suffices to
show $E,D\le1$, where
\begin{equation}\label{eq:orth-orders}
 E=480B_\ell^k k!\,q^{-m^2+m+2s^2-s},\qquad
 D=160B_\ell^k k!\,q^{-m^2+2s^2+s}.
\end{equation}
Here $E$ is for even dimension and $D$ for odd dimension.
The constants round up $(6/5)\cdot16\cdot8\cdot3$ and
$(6/5)\cdot16\cdot4\cdot2$, respectively. In $D$ we also
discarded $q^{-m/2}$.

Both expressions in \eqref{eq:orth-orders} decrease with $q$. After extracting $q^{k\ell}$ from
$B_\ell^k$ the exponent is negative since $s\le m/3$ and $m\ge3$.
Increasing $s$ by one at fixed $k$ multiplies either expression by
at most $q^{-2k\ell+2s+2}<1$ when $s<\ell$. Increasing $k$ by one
at fixed $s$ gives a factor at most
$(k+1)B_\ell q^{-\ell(2m+\ell-1)}<1$, using $B_\ell\le3\ell q^\ell$,
$m\ge k\ell$ and $m\ge3$.

In even dimension $\ell=1$ requires $q\ge4$, or $q\ge8$ for
$m=4$, since $p\mid q^2-1$ and then $p\ge7$ at rank four.
For $\ell=2$ we have $p\mid q^2+1$, hence $q\ge4$ at rank four.
The minimal pairs for each range and the maximum of $E$ at the
indicated endpoints are
\begin{center}\small
\begin{tabular}{@{}cccll@{}}\toprule
$\ell$&$m$&$q\ge$&$(k,s)$&Maximum\\\midrule
1&4&8&$(3,1),(4,0)$&$295245/16777216$\\
1&$\ge5$&4&$(4,1),(5,0)$&$703125/134217728$\\
2&4&4&$(2,0)$&$4335/16384$\\
2&$\ge5$&2&$(2,1),(3,0)$&$375/512$\\\bottomrule
\end{tabular}
\end{center}
For $\ell\ge3$ we may take $(k,s)=(2,0)$ and $q=2$, giving
$E\le8640\ell^2 2^{-4\ell^2+4\ell}<1$.
In odd dimension $\ell=1$ requires $q\ge9$, so
$D\le160\cdot20^3\cdot6/9^9<1$ at $(k,s)=(3,0)$.
For $\ell\ge2$, take $(k,s)=(2,0)$ and $q=3$, giving
$D\le2880\ell^2 3^{-4\ell^2+2\ell}<1$.
Both bounds in $\ell$ decrease from their first values.
\end{proof}

\subsection{The remaining maximal subgroups}\label{sec:formed-large}
We now check the maximal subgroups that remain for $p\ge5$ with $G=S$ and
for the remaining binary cases at three. Only maximal subgroups
of the simple group occur at this stage. For $p\ge5$,
Theorem~\ref{thm:uniform-subspace} covers all reducible subgroups,
and the two preceding lemmas suffice up to the indicated order
thresholds. At three the reducible cases and the orthogonal
groups inside the symplectic groups were handled above.
The relevant thresholds exceed $|S|^{1/3}$, since $|S|$
is at most $q^{2m^2+m}$ in types $B,C$ and $q^{2m^2-m}$
in type $D$.

Consequently we need only the large maximal subgroups of $S$.
We use \cite[Propositions 4.22, 4.23, 4.28, Remark 4.24 and
Table 6]{AB} with the orders in \cite[Chapter 4]{KL}.
We retain types even when some parameters do not give maximal
subgroups. The same order bounds apply to all automorphic
images. For the binary calculation at three only $C_m$ with
$m\ge4$ and $D_m^\epsilon$ with $m\ge5$ remain.

\emph{Symplectic groups.}
The following geometric orders satisfy the size condition of
Lemma~\ref{lem:s12-small}.
\begin{center}\small
\begin{tabular}{@{}lll@{}}\toprule
Type&Parameters&Upper bound\\\midrule
$\Sp_{2m/t}(q)\wr S_t$&$t=2,3$&$t!\,q^{2m^2/t+m}$\\
$\Sp_2(q)\wr S_t$&$m=t=4$, or $m=t=5,\ q=3$&$t!\,q^{3m}$\\
$\Sp_{2m/b}(q^b).b$&$b=2,3$&$bq^{2m^2/b+m}$\\
$\GL_m(q).2$ or $\GU_m(q).2$&&$4q^{m^2}$\\
Quadratic subfield&$q=q_0^2$&$2q^{m^2+m/2}$\\
Symplectic type&$(m,q)=(4,3)$&$2^6\cdot25920$\\\bottomrule
\end{tabular}
\end{center}

The first two rows use independent isometries and a
permutation of the summands. The extension-field row has a
field factor of order at most $b$, and the two complementary
spaces in the linear case may be exchanged. We use
$|\GU_m(q)|<2q^{m^2}$ and include a factor two also in
the unitary case. For $t=4,5$ the factor
$q^{m^2(1-2/t)}$ exceeds $t!$.
The alternating or symmetric entries at $q=2$ have orders at
most $(2m+2)!<16\cdot2^{m^2+m}$ for $m=4,6,8,10$.
The extra $J_2$ in $\PSp_6(5)$ cannot occur here. Indeed,
$k\ge2$ at rank three forces $\ell=1$, and no $p\ge5$ divides
$5^2-1$. The group $\PSU_3(3).2$ at $q=2$ is covered by the
binary calculation at three, and $p\ge5$ again precludes
$\ell=1$ at $q=2$.

For $p\ge5$ in even characteristic, the additional orthogonal
covers $O_{2m}^\epsilon(q)$ have index
$q^m(q^m+\epsilon)/2$. This index is prime to $p$ unless
$m=k\ell$ and $\epsilon=-\delta^k$, so Theorem~\ref{thm:full}
applies outside that case. Indeed $q^m\equiv-\epsilon\bmod p$
implies $\ell\mid m$ and then $q^m\equiv\delta^{m/\ell}\bmod p$. In the exceptional case the block
formula gives a Sylow subgroup
$T=C_r^{k-1}\rtimes W$ of the cover, $r=(q^\ell-\delta)_p$, where $W\in\Syl_p(S_{k-1})$. It fixes a
nondegenerate $2\ell$-space pointwise. Thus $C_S(T)$ contains
$\Sp_{2\ell}(q)$, whose Sylow $p$-subgroups are nonnormal.
At $\ell=1$ we have $q\ge4$, and the other small case
$\Sp_4(2)\cong S_6$ has nonnormal Sylow five-subgroups.
Lemma~\ref{lem:incidence} gives the bound for the cover and
hence for $H$.

\emph{Orthogonal groups.}
In even dimension the following upper
bounds include the possible interchange or field involution.
\begin{center}\small
\begin{tabular}{@{}ll@{}}\toprule
Type&Order bound\\\midrule
Two orthogonal $m$-spaces&$32q^{m^2-m}$\\
$\GL_m(q)$ or $\GU_m(q)$&$4q^{m^2}$\\
$O_m^\pm(q^2)$ for even $m$ or $O_m(q^2)$ for odd $m,q$&$4q^{m^2-m}$\\
$\Sp_m(q)\otimes\Sp_2(q)$, $m=4,6$&$2q^{13},\,2q^{24}$ respectively\\
Quadratic subfield&$16q^{m^2-m/2}$\\\bottomrule
\end{tabular}
\end{center}
For the first row use $2|O_m^\alpha(q)||O_m^\beta(q)|$
(omitting signs for odd $m$) and
$|O_m^\alpha(q)|\le3q^{m(m-1)/2}$. For the next two use the
full linear, unitary or isometry order times two. For even
$m\ge4$, the normalized orthogonal order over $q^2$ is at
most $2(1+q^{-m})(1-q^{-4})\le2$. In particular the quadratic extension
row includes the odd-dimensional orthogonal group over the larger
field \cite[Theorem 1.4(c) and proof of Lemma 3.26]{YLLC}.
Indeed, for $m=2u+1$ and odd $q$ the upper bound is
\[
 2|O_m(q^2)|=4q^{2u^2}\prod_{i=1}^u(q^{4i}-1)
             <4q^{m^2-m}.
\]
In the tensor case the preimage in $\Omega$ is bounded by
$2|\Sp_m(q)||\Sp_2(q)|$ by the central product description
\cite[proof of Lemma 3.27]{YLLC}, giving exponents $13,24$. A subfield cover over
$v=\sqrt q$ has order at most $16v^{n(n-1)/2}$ in dimension $n$
\cite[Propositions 4.5.8 and 4.5.10]{KL}, \cite[Lemma 4.26]{AB}.
This includes the minus-type embedding in $P\Omega_8^+(v^2)$
and gives $16q^{m^2+m/2}$ for $n=2m+1$. The $C_6$ group $2^6.\Omega_6^+(2)$ in $P\Omega_8^+(3)$
and the $C_7$ tensor decomposition groups in $\Omega_8^+(q)$
for even $q$ in that list are nonmaximal in the simple group
\cite[Remark 4.24]{AB}.

The binary decompositions of dimensions $12,10,8$ give at most
$120^3\cdot3!$, $6^5\cdot5!$, $6^4\cdot4!$, respectively,
all below $16\cdot2^{m^2}$. Monomial covers have order at most
$2^nn!$. For $q=3$ and $9\le n\le13$ this is below $16q^{m^2}$
by substitution. For $n=8,q=3$ and $p\ge7$ noncyclicity
would force $p\mid(q^2-1)(q^2+1)=80$, which is impossible.
In dimension seven over $q=3,5$ we would need
$\ell=1$ since $k\ge2$, impossible for $p\ge5$.

\emph{Almost simple covers.} For $q=v^3$ the twisted group
$ {}^3D_4(v)$ has order $v^{12}(v^8+v^4+1)(v^6-1)(v^2-1)
<2v^{28}<16q^{16}$. Apart from dimension eight, the binary alternating covers $A_d$ occur
at the following parameters.

\begin{equation}\label{o13:binary-list}
\begin{array}{c|rrrrrrr}
 m&11&10&9&8&7&6&5\\
 \epsilon&+&-&-&+&+&-&-\\
 d&24&21&20&17&16&13&12.
\end{array}
\end{equation}
In each column $d!<16\cdot2^{m^2}$. The ternary covers of degrees
$12,10$ in dimensions $10,9$ satisfy the same test with $q=3$.
In dimension eight over $q=2,3$, noncyclicity would require
$\ell\le2$, impossible for $p\ge7$. This disposes of
$A_9$ at $q=2$ and $\Omega_8^+(2)$ at $q=3$.
For $q=5,7$ we have
$6|\Omega_8^+(2)|=6\cdot174182400<16q^{16}$.
The dimension-seven entries $\Sp_6(2)$ over $q=3,5,7$ and
$S_9$ over $q=3$ have $\ell>1$ for every relevant prime
and hence cyclic ambient Sylow subgroups.

\emph{The rank-three subgroups in dimension eight.}
Suppose $S=P\Omega_8^+(q)$ and $H$ has type $\Omega_7(q)$
for odd $q$, or $\Sp_6(q)$ for even $q$. These particular subgroups in
\cite[Table 6]{AB} have index at least $q^3(q^4-1)/2$.
This also treats every triality image without choosing a
representative. Here $p\ge7$, so $k\ge2$ forces either
$\ell=1$ with $q\ge8$ or $\ell=2$ with $q\ge4$.
In both cases the inactive space is zero. From
\eqref{eq:nonlarge-block-bound}, $|N_S(R)|$ is at most
$384(q+1)^4$ or $32(q^2+1)^2$, respectively. By
\eqref{eq:transfer} and $|H|_p\ge7$, the two bounds are
\[
 \rho_p(H,S)\le
 \frac{768(q+1)^4}{7q^3(q^4-1)}\le\frac{2187}{6370},
 \qquad
 \rho_p(H,S)\le
 \frac{64(q^2+1)^2}{7q^3(q^4-1)}\le\frac{17}{105},
\]
respectively. Both decrease from the indicated lower field
sizes and are below $2/5$.

\emph{The remaining rank-three embedding.}
For $G_2(q)$ in $\Omega_7(q)$ with $q$ odd, or in $\Sp_6(q)$
with $q$ even, noncyclicity forces $\ell=1$, so $q\ge4$.
The indices are respectively $q^3(q^4-1)/2$ and $q^3(q^4-1)$.
By \eqref{eq:nonlarge-block-bound} the normalizer order is
at most $2(2(q+1))^3\,3!$, including the inactive line.
Since $p\mid|H|$, \eqref{eq:transfer} yields
\[
 \rho_p(H,S)\le \frac{192(q+1)^3}{5q^3(q^4-1)}<2/5 .
\]
The bound decreases from $5/17$ at $q=4$. This completes the list.

\section{The remaining low-rank cases}\label{sec:small}
We now consider the low ranks left open in Sections~\ref{app:def}--\ref{app:formed}. We retain the hypotheses of Proposition~\ref{reduce}. In particular
$G=SQ$, $H=KQ$ is maximal, $p\mid[S:K]$ and $f(p)<\rho_p(H,G)<1$.
Put $V=\nu_p(S)$, $D=|N_S(R)|_{p'}$ and $k=|K|_p$. If $G=S$
then $k\ge p$, since otherwise $\nu_p(H)=1$.
We use the minimum indices in \cite{Maz,VM,BBEJ} and the
following consequence of \eqref{eq:transfer}.
\[
 \rho_p(H,G)\le
 \min\left\{\frac{|K|_{p'}}{V},
             \frac{|N_S(R)|}{k[S:K]}\right\}.
\]
If $G=S$ then $K=H$ is maximal. Otherwise we use maximal
subgroups of $S$ as covers, without assuming they are $Q$-stable.
Except in dimension two we may assume $R$ noncyclic by
Lemma~\ref{thm:cyclic-AS}, omitting alternating socles.

\subsection{Dimensions two and three}
\begin{proposition}\label{thm:psl2-complete}
The socle cannot be $\PSL_2(q)$.
\end{proposition}
\begin{proof}
Write $q=r^e$ and $d=(2,q-1)$. We have already excluded the alternating socles $A_5$ and $A_6$.
Up to diagonal conjugation $G=S\rtimes A$ with $A$ a field
group of order $p^i$ and $q=t^{p^i}$, allowing $i=0$.
The diagonal group has order $d$, so the same coprime conjugacy
argument as in Lemma~\ref{thm:cyclic-AS} applies. By Dickson's list
\cite[Theorem A.1]{GZ}, $K$ lies in a point stabilizer $B$,
a torus normalizer, a proper subfield group
$\PSL_2(q_0)$ or $\PGL_2(q_0)$ with $q_0\le\sqrt q$,
or a group of type $A_4,S_4,A_5$.
If $K\le B$ and $r\mid |K|$, then $O_r(K)\ne1$ fixes a unique
point. Therefore $H$ fixes it and by maximality equals its
stabilizer, which we may take to be $B\rtimes A$ after
conjugating the point to infinity. Its index is $q+1$, so
$p\mid q+1$ and $B$ is a $p'$-group. In the affine action of
$B$, the translations and the multipliers fixed by $A$ have
orders $t$ and $(t-1)/d$, respectively, since the field degree is
odd. Thus $N_B(A)=C_B(A)$ has order $t(t-1)/d$ and
$\nu_p(H)=q(q-1)/(t(t-1))$ divides $V=q(q-1)/2$, hence
$\nu_p(G)$ by \eqref{normal-div} with $N=S$.
The integer $\nu_p(G)/\nu_p(H)$ is congruent to $1$
modulo $p$ by Sylow's theorem. If it exceeds one, it is at
least $p+1$.
If $K\le B$ is $r'$, then $|K|\le(q-1)/d$.

For $p\ne r$ an element of order $p$ has two distinct eigenlines
over the algebraic closure. Its centralizer is the torus fixing
both, since interchanging them acts by inversion. This torus
contains a cyclic Sylow subgroup by the order formula. The normalizer in $S$ of this Sylow
subgroup is the stabilizer of the unordered pair,
of order $2(q\pm1)/d$. Thus $V\ge q(q-1)/2$.
For $q\ge25$ the remaining orders give
$|K|\le\max\{2(q+1),q_0(q_0^2-1),60\}\le q^{3/2}$, omitting
the subfield term when absent. Thus $\rho_p(H,G)\le 2\sqrt q/(q-1)\le5/12$.
For $q<25$, either $p^2\mid |S|$ or $p\mid e$, since $k\ge p$
when $G=S$. With $p\mid |S|$ this leaves $q=8,17,19$ at three,
all with $D=2$, excluded by \eqref{num} and \eqref{target}. Indeed, after omitting $q=4,5,9$, the remaining
values to test in $q(q^2-1)/d$ are
$7,8,11,13,16,17,19,23$.

Let $p=r$. If $G=S$, then $q\ge p^2$, $q\ge25$ and
$V=q+1$. Torus, subfield and exceptional covers have Sylow
numbers at most $1,\sqrt q+1,10$, respectively, which suffice.
Otherwise $q\ge p^p$. Choose the ambient Sylow subgroup $WA$
using the upper unitriangular group $W$. By
Lemma~\ref{lem:fixed-normalizer},
$N_S(WA)/W$ is the fixed subgroup of the Borel torus, of
order $(t-1)/2$. Hence $\nu_p(G)=(q^2-1)/(t-1)$.
The remaining covers give $|K|_{p'}\le q+1$ (subfields give
at most $q-1$), so $\rho_p(H,G)\le(t-1)/(q-1)\le1/(p+1)$.
\end{proof}

\begin{proposition}\label{thm:dim-three}
The socle cannot be $S_3^\eta(q)$. At three the pairs given by
a point stabilizer in $\PSL_3(4)$ and a triangle stabilizer in
$\PSU_3(3)$ both attain $4/7$.
\end{proposition}
\begin{proof}
We may take $q\ge3$ since $\PSL_3(2)\cong\PSL_2(7)$ is covered
by Proposition~\ref{thm:psl2-complete} and $\PSU_3(2)$ is soluble.
Write $d=(3,q-\eta)$. First let $p\nmid q$. By cyclicity we
need only $p\mid q-\eta$, since outside this case a single
cyclic block suffices by Lemma~\ref{lem:uniform-block-normalizer}. At $p=3$ put $r=(q-\eta)_3$.
In the special group the diagonal $C_r^2$ and a three-cycle
$w$ generate a Sylow subgroup by the order formula.
Modulo the scalar $C_3$ the diagonal group $T$ has order
$r^2/3$ and $|C_T(w)|=3$. Indeed a fixed tuple modulo scalars
has the form $(u,u\lambda,u\lambda^2)$ with $u^3=\lambda^3=1$.
If $r\ge9$, an abelian subgroup of $R$ not contained in $T$
meets $T$ in a subgroup of $C_T(w)$ and has image of order three
in $R/T$. Its order is therefore at most nine, whereas $|T|\ge27$.
Thus $T$ is characteristic in $R$. Its full preimage
determines the three lines. A diagonal element normalizing $R$
is fixed modulo $T$ by $w$, and the $3'$-part of the
determinant-one diagonal group has no nonidentity fixed point.
The permutation image is contained in $S_3$, so $D\mid2$.
In fact $D=2$, since a transposition, multiplied by the
scalar $-1$ to correct its determinant, normalizes the Sylow group.
This excludes $r\ge9$ by \eqref{num} and \eqref{target}.

If $r=3$, the special Sylow group is extraspecial of order $27$
and exponent three. Indeed the commutator of $w$ with
$\operatorname{diag}(1,\lambda,\lambda^2)$ for $\lambda$
of order three generates the scalar centre, and every
diagonal element of determinant one times $w$ or $w^2$
has cube one. Its linear centralizer is scalar by its
distinct diagonal weights and the action of $w$. An element
centralizing its projective image induces a scalar character,
realized by an inner automorphism by the nondegenerate commutator
pairing. Hence $C_S(R)=R$. Since the normalizer preserves the
commutator pairing with values in the scalar centre of the special
group, $N_S(R)/R$ embeds in $\Sp_2(3)=\SL_2(3)$. This quotient
has $3'$-order, so $D\mid8$.

In fact $D=8$. Index the basis by $0,1,2$ so that
$w e_i=e_{i+1}$, with indices taken modulo three, and put
$x=\operatorname{diag}(1,\lambda,\lambda^2)$. Write
$\Delta=\lambda^2-\lambda$ and set
\[
 F=(\Delta/3)(\lambda^{ij})_{0\le i,j\le2},\qquad
 h=\operatorname{diag}(1,1,\lambda).
\]
The unscaled matrix has determinant $3\Delta$, and
$\Delta^2=-3$, so $\det F=1$. In the unitary case its unscaled
columns are orthogonal of norm three and
$(\Delta/3)^{q+1}=1/3$, so $F$ also preserves the form.
Conjugation by $F$ sends $(x,w)$ to $(w^{-1},x)$,
and conjugation by $h$ sends them to $(x,wx)$. Both normalize
the special Sylow subgroup. Although $h$ need not be special,
$F$ and $hFh^{-1}$ are special. On the basis of $R$ given by
the images of $x,w$ they induce
\[
 A=\begin{pmatrix}0&1\\-1&0\end{pmatrix},\qquad
 BAB^{-1},\qquad B=\begin{pmatrix}1&1\\0&1\end{pmatrix}
 \quad\text{over }\mathbb F_3.
\]
These elements of order four generate distinct cyclic subgroups,
since $BAB^{-1}$ has nonzero diagonal entries and is not $\pm A$.
Thus $D\mid8$ forces $D=8$, giving $|N_S(R)|=9\cdot8=72$.

For $q\ge11$ the minimum index is at least
$q^2+q+1$, and $72/133<4/7$. For $q<11$ the remaining simple groups
have $q=4,5,7$ and $11\nmid|S|$, contradicting
the test following \eqref{divisor}.

For a split prime $p\ge5$ the Sylow subgroup determines the three coordinate
lines. Conversely the entire determinant-one monomial group
normalizes the diagonal Sylow group, giving
$|N_S(R)|=6(q-\eta)^2/d$. In the unitary case
$\mu(S)=q^3+1$ since $q=5$ is excluded. Thus
$\rho_p(H,G)\le 6(q+1)^2/[k(q^3+1)]$.
If $G=S$, this is at most $6/13$ at $q=4,p=5$ and smaller
for $q>4$. Otherwise $q\ge2^p$ and $k\ge1$ suffices.
In the linear case $V=q^3(q+1)(q^2+q+1)/6$. A parabolic
gives $|K|_{p'}/V\le6(q-1)_{p'}^2/[d(q^2+q+1)]<6/p^2$.
An irreducible cover has order below $q^4$ for $q>4$ by
\cite[Propositions 4.7, 4.28 and Table 6]{AB}. Indeed, the
monomial, Singer and orthogonal orders are bounded by
$6(q-1)^2,3(q^2+q+1),q(q^2-1)$, quadratic subfield and unitary
orders are below $(\sqrt q)^8$ (use $\PGL_3(\sqrt q)$
and $\operatorname{PGU}_3(\sqrt q)$), and other subfields give
at most $3q^{8/3}$. The exceptional large types
$3^2.Q_8$ and $A_6$ in these lists both require $q=4$.
The nonlarge case follows from
$|S|^{1/3}<q^{8/3}$. Hence for an irreducible cover the
ratio is below $6/q^2$.

Now suppose $p\mid q$. Then $V=(q+1)(q^2+q+1)$ or $q^3+1$,
respectively. If $G>S$ then $q\ge p^p$. For $\eta=1$,
$H$ cannot fix a line or plane. Indeed $G$ acts semilinearly
as the graph automorphism has order two, and the stabilizer
would equal $H$ by maximality but have $p'$-index.
If the lift of $K$ is reducible, its module socle is $H$-invariant,
so the lift is completely reducible. The isotypic components are
transitively permuted by $H$, hence there are one or three.
In the homogeneous reducible case the lift acts by scalars.
Otherwise it preserves each of three lines. Thus $|K|\le(q-1)^2$.
For irreducible $K$ a nonlarge cover gives
$|K|_{p'}/V<q^{-1/3}/k\le1/3$, since $k\ge p$ or $q\ge27$.
For the large covers in the same list ($q$ now odd),
monomial and Singer covers give at most $2(q-1)^2/V$ and $1/(q+1)$
at three. At $p\ge5$ they are $p'$, so only $G>S$ is relevant,
giving at most $6/q$. The orthogonal bound is $(q^2-1)/V$.
For $q=q_0^j$ the projective subfield group is contained
in $\PGL_3(q_0)$, with $p'$-order
$(q_0^3-1)(q_0^2-1)<q_0^5$. The unitary cover gives at most
$(q_0^3+1)(q_0^2-1)<q_0^5$ for $j=2$. Thus the subfield and
unitary ratios are below $1/\sqrt q\le1/3$ and all the
ratios are below $2/5$.

For $\eta=-1$ use the lists in \cite[Section 2 and Theorem 2.1]{MZunitary}
and \cite{BHR}. When $G=S$, a parabolic has a normal Sylow
subgroup. A nonisotropic point stabilizer and a conic
stabilizer each give $q+1$, by their normal groups of type
$\SL_2(q)$ up to a central quotient and $p'$-index.
Subfield covers give $q_0^3+1\le q+1$, since the extension degree
is odd and an index-three enlargement requires $3\mid q+1$,
so has $p'$-index. Triangle and Singer covers are $p'$ for
$p\ge5$. At three the triangle stabilizer has a normal
diagonal group of order $(q+1)^2$ and quotient $S_3$ with
a unique Sylow three-subgroup, so its count is at most $(q+1)^2$.
The Singer normalizer similarly gives at most $q^2-q+1$.
The finite exceptions are the Hessian groups (orders at most $216$),
$\PSL_2(7), A_6$, an extension of $A_6$ of order $720$, and $A_7$.
It suffices to include these even where they are not maximal.
For $q\ge9$ their counts are at most $280$ at three by their
$3'$-orders and at most $2520/5$ otherwise (then $q\ge11$).
At $q=7$ the maximal orders are $16464,2688,384,336,129$
\cite[record \texttt{U3(7)}]{CTbl}. The orders divisible by
seven correspond to the parabolic, point and conic stabilizers.
At $q=3,5$ we have
$D=(q^2-1)/d=8$, and $V=28,126$ respectively. The former is
excluded by the test following \eqref{divisor}. The latter would require
$a=8$, $b=13$, impossible since $b\mid126$.

For $G>S$, the diagonal outer group has order prime to $p$,
so after diagonal conjugation the outer image is a field group.
Put $q=t^{[G:S]}$. On the special Borel torus the
field generator acts by raising to $t^2$. The fixed torus has
order $t^2-1$ and contains the centre, since $q=t^{p^i}$
with $p$ odd. Fixed points lift across this central $p'$-kernel
by the orbit congruence. By Lemma~\ref{lem:fixed-normalizer},
$\nu_p(G)=(q^3+1)(q^2-1)/(t^2-1)$.
The same list gives $|K|_{p'}\le2q^3$ since $q\ge27$.
Parabolic, nonisotropic point and conic stabilizers
give at most $(q+1)^2(q-1)$, subfields give $3q^{5/3}$, and
the remaining bounds are $6(q+1)^2,3(q^2-q+1),2520$.
Thus $\rho_p(H,G)<2(t^2-1)/(q^2-1)<1/4$.

Finally the calculation for $r=3$ gives
$\nu_3(\PSL_3(4))=20160/72=280$, in agreement with \cite{CTL34}.
An element of order three in the Levi $A_5\cong\SL_2(4)$
has the two primitive cube roots as eigenvalues on the natural
module, so it fixes no nonzero vector of the radical $2^4$. The point
stabilizer has $16\cdot10=160$ Sylow three-subgroups.
In $\PSU_3(3)$ a three-cycle acts fixed-point-freely on
the nonidentity elements of the determinant-one torus $C_4^2$.
The triangle stabilizer $C_4^2:S_3$ therefore has a Sylow
three-normalizer of order $6$, giving $96/6=16$ against the ambient
$6048/216=28$. Both stabilizers are maximal
\cite{Atlas,CTL34,CTU33}.
\end{proof}

\subsection{Linear and unitary groups in dimensions four to six}
For these groups put $e=\ord_p(\eta q)$, $p\nmid q$ and
$d=(n,q-\eta)$. If $e>1$, noncyclicity forces
$\lfloor n/e\rfloor\ge2$, since a single occupied block gives
a cyclic Sylow subgroup by Lemma~\ref{lem:uniform-block-normalizer}.
In the linear cases, by
Lemmas~\ref{lem:uniform-semilinear}, \ref{lem:split-reduction}
and~\ref{lem:nonsplit-reduction} we may take $|K|<q^{n^2/2}$
or an irreducible cover. Thus Lemma~\ref{lem:linear-orders} gives
\begin{equation}\label{eq:short-linear}
 |K|<2q^{10}\quad(n=4,\ q\ge4),\qquad
 |K|<4nq^{n(n+1)/2}\quad(n\ge5).
\end{equation}
For the unitary groups we use
$\mu(\PSU_4(q))=(q+1)(q^3+1)$ and
$\mu(\PSU_5(q))=(q^5+1)(q^2+1)$.

\begin{proposition}\label{thm:split-small}
For $e=1$ the linear groups of dimensions $4,5,6$ and the unitary
groups of dimensions $4,5$ are excluded.
\end{proposition}
\begin{proof}
We first consider the linear groups. The split normalizer formula
\eqref{eq:split-normalizer} gives $V>q^{n(n-1)}/c$ with
\[
\begin{array}{c|ccc}
 n&4&5&6\\\hline
 c\ (p=3)&6&12&72\\
 c\ (p\ge5)&24&120&720 .
\end{array}
\]
Indeed $\prod_{i=2}^n(q^i-1)/(q-1)^{n-1}>q^{n(n-1)/2}$,
and at three the permutation normalizers have orders $6,12,72$.
Consequently \eqref{eq:short-linear} gives the respective bounds
$2c/(kq^2),20c/(kq^5),24c/(kq^9)$.
For $p=3$ use $q\ge4$, and for $p\ge5$ use $q\ge8$.
In dimension four use also $k\ge p$ when $G=S$ and
$q\ge2^p$ otherwise, since no odd diagonal factor occurs
in dimension four. At three the bounds in order are at most
$1/4,15/64,27/4096$. At larger primes they are at most
$48/(5\cdot8^2),2400/8^5,17280/8^9$, respectively.
All are below $2/5$.

For unitary groups at three and $n=4,5$, put $r=(q+1)_3$ and
$s=(q+1)_{3'}$. By \eqref{eq:split-normalizer},
\[
\begin{array}{c|cc}
 n&D&|N_S(R)|\\\hline
 4&2s/d&6r^2(q+1)/d\\
 5&4s^2/d&12r^2(q+1)^2/d
\end{array}
\]
In particular we may replace $r$ by $q+1$ for an upper bound.
If $n=5,q\ge5$, the ratio is at most $12(q+1)^4/q^7<1/4$.
If $n=4,q\ge14$, it is at most $6(q+1)^2/(q^3+1)<4/7$.
At $n=4$ and $q=2,5,8,11$ we have
$D=2(q+1)_{3'}/d=2$ and at $(n,q)=(5,2)$ we have $D=4$.

At $n=p=5$, \eqref{eq:split-normalizer} gives $D=4$.
For $p>n$, the normalizer has order $n!(q+1)^{n-1}/d$.
Thus in dimension five the bound is $120(q+1)^4/(kq^7)$
with $q\ge6$, and in dimension four it is
$24(q+1)^2/[dk(q^3+1)]$. If $G>S$, then $q\ge2^p$,
and in dimension four $p\mid q+1$ implies $q\ge(p-1)^p$.
Indeed if $q=t^{[G:S]}$ then $p\mid t+1$. These estimates
give bounds below $2/5$ for $G>S$. For $G=S$, use $k\ge p$.
This suffices at $n=5$, and at $n=4$ for $q\ge13$
(where the bound is below $6/13$) and $q=9$ (where $d=2$).
The only remaining case is $n=q=4,p=5$.
Here $G=S$, $|N_S(R)|=3000$, $V=339456$ and $K$ is
irreducible by
Lemma~\ref{lem:split-reduction}. By \cite[Propositions 4.17,
4.28 and Table 6]{AB} every such maximal subgroup has order
below $4q^8$ except $\Sp_4(4)$.
Indeed the block, monomial and isotropic-pair orders are at most
$2|\GU_2(4)|^2/5=36000$, $24\cdot5^3=3000$ and
$6|\SL_2(16)|=24480$. In the last case the determinant of
the action on one isotropic plane belongs to $\mathbb F_4^\times$
and interchange contributes at most two.
An orthogonal group over $\mathbb F_4$ preserves the nondegenerate
alternating polar form. Even its projective similitudes lie in
the symplectic subgroup since all nonzero scalars are squares.
There is no unitary subfield of odd extension degree greater than one,
the large extension-field type requires $q=3$, and there is
no additional large almost simple or extraspecial type at
$(n,q)=(4,4)$. A nonlarge subgroup has order below $q^5$.
The symplectic order is $979200$ with $5$-part $25$.
Both $4q^8/5$ and $979200/25$ are below $V/2$.
\end{proof}

\begin{proposition}\label{thm:nonsplit-small}
The cases $e>1$, $n=4,5$ are excluded.
\end{proposition}
\begin{proof}
We may exclude $\PSL_4(2)\cong A_8$. Since the Sylow subgroup is noncyclic, we must have $e=2$.
The two active blocks give full-group normalizer order
$8(q^2-1)^2(q-\eta)^{n-4}$ by
Lemma~\ref{lem:uniform-block-normalizer}. Hence
\[
 V=\begin{cases}
 q^6(q-\eta)(q^3-\eta)(q^2+1)/8,&n=4,\\
 q^{10}(q^3-\eta)(q^2+1)(q^5-\eta)/8,&n=5 .
 \end{cases}
\]
Here $|N_S(R)|$ is obtained from the full-group order by
division by $(q-\eta)d$, and $p\mid q+\eta$.
In the linear case $q=2$ leaves $\PSL_5(2)$ at three,
where $D=8$ and $11\nmid|S|$. Otherwise $q\ge4$ and
$V>q^{n(n-1)}/16$, since
$(1-q^{-1})(1-q^{-3})>1/2$. Thus \eqref{eq:short-linear} gives
$32/(kq^2)$ and $320/(kq^5)$. At $q=4$ use $k\ge p=5$,
at $q=5$ use $k\ge3$ (neither group has an outer $p$-part
in these cases), and at $q\ge8$ use $k\ge1$.
There is no odd divisor of $q+1$ at $q=7$.
At $q=4$ the first bound is $2/5$, and at $q=5$ it is at
most $32/75$. The second bound is at most $320/(5\cdot 4^5)=1/16$.
At $q=8$ we have $p=3$ and $32/8^2=1/2<4/7$.
For $q\ge9$ even $32/q^2$ is below $6/13$.

In the unitary case $q\ge4$. Dividing the normalizer by
$(q+1)d$ and using the minimum indices gives the bounds
$8(q-1)^2/[k(q^3+1)]$ and $8/q^3$.
The former is at most $72/195$ for $k\ge3$, since the
function decreases from $q=4$. If $k=1$ then $G>S$ and
$q\ge2^p$ with $p\mid q-1$, so $q\ge32$. This suffices.
\end{proof}

\subsection{Symplectic rank two}
\begin{proposition}\label{thm:sp4-complete}
The socle cannot be $\PSp_4(q)$.
\end{proposition}
\begin{proof}
We begin with the defining characteristic. Theorem~\ref{thm:classical-defining}
allows us to assume $G=S$. In this case
$V=(q+1)^2(q^2+1)$ and $D=(q-1)^2/2$, excluding $q=3$.
By Theorem~\ref{thm:nonlarge-classical} we need only consider
large maximal subgroups for $q\ge5$. We use
\cite[Propositions 4.22, 4.28 and Table 6]{AB} and
\cite[Tables 8.12--8.13]{BHR}. The two parabolics have $p'$-index.
The two-plane decomposition and quadratic extension-field groups
have Sylow counts $(q+1)^2$ and $q^2+1$, respectively, by their
normal subgroups of index two of types $\SL_2(q)\circ\SL_2(q)$
and $\PSL_2(q^2)$. The $\GL_2$ and $\GU_2$ types have an extension
factor at most two, cancelled by the scalar centre of order
two on passage to the projective group. Their $p'$-orders
are bounded by $(q-1)^2(q+1)$ and $(q+1)^2(q-1)$, respectively.
For a quadratic subfield subgroup even the projective similitude
group has $p'$-order $(q-1)(q^2-1)$. The above ratios are
at most $\max\{1/(q^2+1),(q-1)/(q^2+1)\}<2/5$.

The remaining large subgroups at $q=5$ have types $2^4.A_5$
and $A_6$, with $5'$-orders $192$ and $72$ against $V=936$.
For reference, the eight maximal subgroup orders at $q=5$ are
$30000,30000,15600,14400,960,720,480,360$ \cite{CTS45}.
At $q=7$ the additional types $2^4.O_4^-(2)$ and $A_7$ have
orders $1920$ and $2520$, respectively. Only the latter
is divisible by seven and $2520/(7V)=9/80$.
The Suzuki type listed in \cite[Table 6]{AB} occurs only in
characteristic two.

In cross characteristic noncyclicity gives $p\mid q-\delta$,
$\delta=\pm1$. Here $q\ge4$ since $\Sp_4(2)$ is not simple
and neither $3-1$ nor $3+1$ has an odd prime divisor.
Lemma~\ref{lem:uniform-block-normalizer} on two planes gives
$|N_S(R)|=8(q-\delta)^2/(2,q-1)$. Since
$\mu(S)=(q+1)(q^2+1)$ for $q\ge4$,
\[
 \rho_p(H,G)\le
 \frac{8(q-\delta)^2}{(2,q-1)k(q+1)(q^2+1)} .
\]
For $k\ge p$ this is at most $4/13$ for odd $q\ge5$
and $24/65$ for even $q\ge8$. At $q=4$ it gives $24/85$
at three and $8/17<6/11$ at five. For $k=1$ we have $G>S$.
The diagonal and graph parts contribute no odd factor, so
after diagonal conjugation
$G/S$ is the standard field subgroup of order $[G:S]$ and
$q=t^{[G:S]}$.
Since $Q$ maps isomorphically to $G/S$, an element over the
$t$-power map has order $[G:S]$. Apply
Lemma~\ref{lem:finite-lang-descent} in the adjoint symplectic
group to conjugate $Q$ to the field group by an inner-diagonal
element.
Then $C_S(Q)$ contains $\PSp_4(t)$, with $p\mid t-\delta$.
Even for $t=2$ its Sylow $p$-subgroups are nonnormal, since
$\Sp_4(2)'=A_6$. This contradicts Lemma~\ref{lem:incidence}.
\end{proof}

\subsection{Orthogonal groups in dimension eight}
\begin{proposition}\label{thm:d4-three}
Neither sign of $P\Omega_8^\epsilon(q)$ gives a counterexample
at $p=3,5$ in cross characteristic.
\end{proposition}
\begin{proof}
Write $N=|N_S(R)|$. For $q\ge4$ the minimum indices are
$(q+1)(q^2+1)(q^3+1)$ and $(q^4+1)(q^2+q+1)$,
respectively, both exceeding $q^6$. When $p\mid q-\delta$ with
$\delta=\pm1$, put $t=q-\delta$ and $r=t_p$.
Lemma~\ref{lem:uniform-block-normalizer} yields the following
orders for $N$.
\[
\begin{array}{c|cc}
 (\epsilon,p)&q\text{ odd}&q\text{ even}\\\hline
 (+,3)&3r^2t^2&12r^2t^2\\
 (-,3)&6r^2t(q+\delta)&12r^2t(q+\delta)\\
 (+,5)&48t^4&192t^4\\
 (-,5)&24t^3(q+\delta)&48t^3(q+\delta)
\end{array}
\]
Indeed the numbers of active planes are four and three in plus and minus type, respectively.
At three a Sylow subgroup of the permutation group has one
orbit of length three.
Thus the full normalizer orders in plus and minus type are
$r^4(2t_{3'})^2\cdot6$ and
$2(q+\delta)r^3(2t_{3'})\cdot6$, respectively.
At five they are $(2t)^4\cdot24$ and
$2(q+\delta)(2t)^3\cdot6$.
By the Frattini argument we divide the full-isometry normalizer
by $[O:\Omega]$, equal to four or two in odd or even characteristic,
and by $|Z(\Omega)|$, equal to two only in odd plus type.
These divisors are prime to $p$, and the table entries are exact
by the block formula. At five with $\ord_5(q)=4$ only plus type
is noncyclic. The two four-spaces give full normalizer
order $2(4(q^2+1))^2$ and thus $N=4(q^2+1)^2$ or
$16(q^2+1)^2$ for odd or even $q$, respectively.

At three and $q=2$ either sign gives $D=4$, even in the
presence of triality, since $D$ is computed in $S$. At $q=4$ the two bounds for $N$ are
$972,1620$, below $4q^6/7$. For odd $q\ge5$ use $r\le t/2$,
so $N/q^6\le3(q+1)^4/(2q^6)<4/7$. For even $q\ge8$ use
$12(q+1)^4/q^6<4/7$.

At five with $\ord_5(q)=4$, the field sizes below eight are
$2,3,7$. At $q=3$ the bound $N/\mu(S)$ is $400/1080$ by
\cite{AtlasO83,CTbl}. At $q=7$ the odd-field formula gives
$N=4(7^2+1)^2=10000$, so $N/\mu(S)<10000/7^6<6/11$.
For $q\ge8$ we have $N/\mu(S)<16(q^2+1)^2/q^6<1/2$.
For $q=2$ we have $G=S$, $k=5$, $N=400$, $\mu(S)=120$
\cite{CTO82}.
By \eqref{num}, $\rho_5(H,G)=16/j$ with $j\mid |S|_{5'}$,
$j\ge[S:K]_{5'}\ge24$ and $j\equiv1\pmod5$. Indeed
$j=[S:K]_{5'}|N_K(Q)|_{5'}$ and $[S:K]_5=5$.
Then $j<16\cdot11/6$ forces $j=26$, whereas $13\nmid|S|$.
For $5\mid q-\delta$ and $q\ne4$, we have odd $q\ge9$ or
even $q\ge16$. At $k\ge5$ the bounds are respectively
$48(q+1)^4/(5q^6)$ and $192(q+1)^4/(5q^6)$, both below $1/2$.
At $k=1$ write $q=t_0^{[G:S]}$. The nontrivial field image
and $5\mid t_0-\delta$ force $q\ge4^5$, which suffices even
without the factor five.

Finally let $q=4,p=5$. Then $G=S$, and since $k\ge5$,
\eqref{eq:transfer} gives
\[
 [S:K]<11N/30=
 \begin{cases}44000&(\epsilon=+),\\6600&(\epsilon=-).\end{cases}
\]
In particular $K$ is large, since $|S|>4^{28}/2$.
Theorem~\ref{thm:uniform-subspace} excludes all proper subspace
stabilizers, including nonsingular line stabilizers and parabolics,
and their automorphic images by invariance of $\rho_5$.
For every copy of $\Sp_6(4)$, including triality images in plus
type, the order formulas give index $4^3(4^4-\epsilon)$ and
$5$-part $125$. Thus $N/(125\cdot4^3(4^4-\epsilon))<1/2$
by direct substitution.

The remaining large types at $q=4$ have the following order bounds
\cite[Propositions 4.23, 4.28, Remark 4.24 and Table 6]{AB}.
\[
\begin{array}{l|l}
 \text{Type}&\text{Order bound}\\\hline
 O_4^\pm(q)\wr S_2 & 8q^{12}\\
 \GL_4(q),\,\GU_4(q) & 4q^{16}\\
 O_4^\pm(q^2)&4q^{12}\\
 \Sp_4(q)\otimes\Sp_2(q)& 2q^{13}\\
 O_8^\pm(2)&4\cdot2^{28}
\end{array}
\]
Here we use $|O_4^\pm(x)|=2x^2(x^2-1)(x^2\mp1)<2x^6$ and
the linear, unitary and tensor bounds of Section~\ref{sec:formed-large}.
The subfield row includes $\Omega_8^-(2)$ in plus type.
The nonmaximal $\Sp_2(q)\wr S_3$ has order below $6q^9$.
Thus $|K|\le8q^{16}<|S|/44000$, a contradiction.
\end{proof}

\clearpage
\section{Proof of the main theorem}\label{finish}

\begin{proof}[Proof of Theorem~\ref{main}]
Suppose that $f(p)<\rho_p(H,G)<1$. By Proposition~\ref{reduce}
we may take $G$ almost simple with socle $S$, $p\mid|S|$, and
$H$ core-free and maximal. For $Q\in\Syl_p(H)$ and $K=H\cap S$
we have $G=SQ$, $H=KQ$, $G/S\cong Q/(Q\cap S)$ and
$p\mid[G:H]=[S:K]$. Theorems~\ref{alt:summary} and~\ref{a:sporadic}
exclude alternating and sporadic socles. Thus $S$ is of Lie type.

We use the isomorphisms $G_2(2)'\cong\PSU_3(3)$,
$ {}^2G_2(3)'\cong\PSL_2(8)$ and $\PSL_3(2)\cong\PSL_2(7)$.
We identify $B_m$ with $C_m$ in even characteristic, $B_2$ with
$C_2$, and $D_3^+,D_3^-$ with $A_3,{}^2A_3$, respectively.
The isomorphisms $\PSL_4(2)\cong A_8$ and $\PSp_4(2)'\cong A_6$
have already been accounted for. Section~\ref{app:exceptional}
excludes the exceptional groups, including the Tits group.
For the classical groups we apply the estimates of
Section~\ref{app:tools} as indicated below.

\begin{center}\small
\begin{tabular}{@{}lll@{}}\toprule
Socle & $p\mid q$ & $p\nmid q$\\\midrule
$\PSL_2(q),\,S_3^\eta(q)$ & \S\ref{sec:small} & \S\ref{sec:small}\\
$S_n^\eta(q)$, $n\ge4$ & \S\ref{app:def} & \S\S\ref{app:linear}, \ref{sec:small}\\
$\PSp_4(q)$ & \S\S\ref{app:def}, \ref{sec:small} & \S\ref{sec:small}\\
$B_m,C_m$, $m\ge3$ & \S\ref{app:def} & \S\ref{app:formed}\\
$D_m^\pm$, $m\ge4$ & \S\ref{app:def} & \S\S\ref{app:formed}, \ref{sec:small}\\\bottomrule
\end{tabular}
\end{center}
In defining characteristic Theorem~\ref{thm:classical-defining}
bounds the strict ratios in its range by $1/2$ at three and
$2/5$ for $p\ge5$. For $\PSp_4(q)$ it covers $G>S$, leaving
$G=S$ to Proposition~\ref{thm:sp4-complete}. Both bounds
suffice since $1/2<4/7$ and $(p-1)/(2p-1)>2/5$ for $p\ge5$.

Propositions~\ref{thm:psl2-complete} and~\ref{thm:dim-three}
cover the first row for all $p$. In the remaining rows with
$p\nmid q$, Lemma~\ref{thm:cyclic-AS} allows us to assume that
$R$ is noncyclic. For type $A$, Section~\ref{app:linear} covers
split primes in linear dimension at least seven and unitary
dimension at least six, and nonsplit primes in dimension at least
six. Propositions~\ref{thm:split-small} and~\ref{thm:nonsplit-small}
cover the smaller dimensions. Section~\ref{app:formed} treats
types $B,C,D$ in the last two rows except for $D_4^\pm$ at
$p=3,5$, which we settled in Proposition~\ref{thm:d4-three}.
Since $1/(p+1)<f(p)$ and $(p-1)/(2p-1)\le f(p)$, these bounds
exclude every counterexample.

We turn to sharpness. For $p=3,5$, Proposition~\ref{thm:dim-three}
and Theorem~\ref{a:sporadic} give the following examples.
\begin{center}\small
\begin{tabular}{@{}cllrrc@{}}\toprule
$p$ & $G$ & $H$ & $\nu_p(H)$ & $\nu_p(G)$ & $\rho_p(H,G)$\\\midrule
$3$ & $\PSU_3(3)$ & Triangle stabilizer & $16$ & $28$ & $4/7$\\
$3$ & $\PSL_3(4)$ & Point stabilizer & $160$ & $280$ & $4/7$\\
$5$ & $\mathrm{McL}$ & $\PSU_4(3)$ & $163296$ & $299376$ & $6/11$\\\bottomrule
\end{tabular}
\end{center}
The subgroup indices in the three rows are $63,21,275$,
respectively. The triangle stabilizer has type $4^2:S_3$ (class $4$
of \texttt{U3(3)}), the point and line stabilizers of
\texttt{L3(4)} give the two classes of index $21$, and
$\PSU_4(3)$ is class $1$ of \texttt{McL} \cite{CTbl}.

For $p\ge7$ we take $A_{2p-2}<A_{2p-1}$ as in \cite[Theorem C
and the example following it]{GMMMR}. The natural action is
doubly transitive, so its point stabilizer is maximal.
For $n=2p-2,2p-1$ we have $p\le n<2p$, hence $|A_n|_p=p$.
Every $p$-cycle is even. On a given $p$-set the $(p-1)!$
cycles fall into sets of $p-1$ generators, one per subgroup.
Distinct supports give distinct subgroups, so
$\nu_p(A_n)=\binom np(p-2)!$. Hence
\[
 \rho_p(A_{2p-2},A_{2p-1})
 =\binom{2p-2}{p}\bigg/\binom{2p-1}{p}
 =\frac{p-1}{2p-1}.
\]
Each example has simple ambient group and maximal subgroup,
so none of the three bounds can be decreased.
\end{proof}

\medskip
\noindent\textbf{Acknowledgements.}
The authors were supported by the National Natural Science Foundation
of China (Grant No.~12161035).

\smallskip
\noindent\textbf{Declaration of AI use.}
OpenAI's ChatGPT was used for mathematical exploration and editorial
assistance. The authors have checked the final arguments and are
responsible for the contents of the paper.

\end{document}